\documentclass[a4paper,11pt]{article}

\newcommand{\PaperTitle}{Complete K\"ahler Steady Solitons on Complex Surfaces with Nonnegative Bisectional Curvature}
\newcommand{\PaperAuthors}{Wenjia Zhang}

\usepackage[
  a4paper,
  top=1.05in,bottom=1.05in,
  left=1.00in,right=1.00in
]{geometry}
\usepackage[T1]{fontenc}
\usepackage{amsmath,amsthm,mathtools,etoolbox}
\usepackage{newtxtext,newtxmath} 
\usepackage{microtype}
\microtypesetup{protrusion=true,expansion=true}
\allowdisplaybreaks[4]

\usepackage{enumitem}
\setlist[enumerate]{leftmargin=2.5em,itemsep=0.25em,topsep=0.35em}
\setlist[itemize]{leftmargin=2.2em,itemsep=0.25em,topsep=0.35em}
\usepackage{booktabs,array,longtable,multicol,graphicx}
\PassOptionsToPackage{dvipsnames}{xcolor}
\usepackage{tikz}
\usetikzlibrary{arrows.meta,positioning}

\usepackage{titlesec}
\titleformat{\section}{\normalfont\Large\bfseries}{\thesection}{0.75em}{}
\titleformat{\subsection}{\normalfont\large\bfseries}{\thesubsection}{0.75em}{}
\titlespacing*{\section}{0pt}{2.6ex plus 0.8ex minus 0.2ex}{1.2ex plus 0.2ex}
\titlespacing*{\subsection}{0pt}{2.0ex plus 0.6ex minus 0.2ex}{0.9ex plus 0.2ex}
\usepackage{fancyhdr}
\fancypagestyle{plain}{%
  \fancyhf{}%
  \fancyfoot[C]{\thepage}%
}

\usepackage[dvipsnames]{xcolor}
\definecolor{linkblue}{RGB}{20,67,128}
\definecolor{citegreen}{RGB}{25,105,80}
\definecolor{urlpurple}{RGB}{100,55,125}
\usepackage[
  colorlinks=true,
  linkcolor=linkblue,citecolor=citegreen,urlcolor=urlpurple,
  plainpages=false
]{hyperref}
\usepackage{bookmark}
\hypersetup{
  pdftitle={\PaperTitle},
  pdfauthor={\PaperAuthors}
}

\numberwithin{equation}{section}
\theoremstyle{plain}
\newtheorem{theorem}{Theorem}[section]
\newtheorem{proposition}[theorem]{Proposition}
\newtheorem{lemma}[theorem]{Lemma}
\newtheorem{corollary}[theorem]{Corollary}
\newtheorem{claim}{Claim}[theorem]
\theoremstyle{definition}
\newtheorem{definition}[theorem]{Definition}
\theoremstyle{remark}

\newcommand{\dd}{\mathrm{d}}
\newcommand{\DD}{\mathrm{D}}
\newcommand{\sola}{\boldsymbol{a}}
\newcommand{\merq}{\boldsymbol{q}}
\newcommand{\sheld}{\boldsymbol{d}}
\newcommand{\Scal}{\mathrm{R}}
\newcommand{\eps}{\epsilon}
\DeclareMathOperator{\Ric}{Ric}
\DeclareMathOperator{\Rm}{Rm}
\DeclareMathOperator{\Vol}{Vol}
\DeclareMathOperator{\Sec}{sec}

\DeclareMathOperator{\tr}{tr}

\DeclareMathOperator{\Id}{Id}

\DeclarePairedDelimiterX{\ip}[2]{\langle}{\rangle}{#1,#2}

\let\originalthebibliography\thebibliography
\renewcommand{\thebibliography}[1]{\originalthebibliography{#1}%
  \setlength{\itemsep}{0pt}\setlength{\parsep}{0pt}}
\newcommand{\notationentry}[2]{%
  \par\noindent\hangindent=1em\hangafter=1 #1, \pageref{#2}\par}

\title{\PaperTitle}
\author{\PaperAuthors}
\date{}

\begin{document}
\maketitle

\begin{abstract}
We classify complete gradient K\"ahler steady solitons on complex surfaces with
nonnegative holomorphic bisectional curvature. If the Ricci tensor has a
nontrivial kernel, the soliton is a quotient of flat $\mathbb C^2$ or of the
product of Hamilton's cigar with $\mathbb C$. If the Ricci curvature is
positive, the soliton is determined, up to scaling and biholomorphic
isometry, by the ratio $\varrho\ge1$ of the Ricci eigenvalues at the tip
and the aperture $\beta$ of its tangent cone at infinity. Every pair
$(\beta,\varrho)\in[0,\pi/2]\times[1,\infty)$ occurs.
Without a curvature sign assumption, we also construct complete toric
gradient K\"ahler steady solitons on $\mathbb C^2$, including examples
whose holomorphic bisectional curvature takes both signs.
\end{abstract}

\begingroup
\small\linespread{0.86}\selectfont
\let\mainnumberline\numberline
\renewcommand{\numberline}[1]{%
  \ifstrequal{#1}{A}
    {Appendix~#1.\enspace}{\mainnumberline{#1}}}
\tableofcontents
\endgroup

\section{Introduction}\label{sec:introduction}
\phantomsection\label{def:steadysurface}A gradient steady Ricci soliton is a
Riemannian manifold with a smooth real potential $F$ satisfying
$\Ric=\nabla^2 F$. Its Ricci flow evolves by
diffeomorphisms. Every complete Ricci-flat metric, with $F$ constant,
gives a stationary example. Nonflat steady solitons arise as models for
Type~II singularities of Ricci flow. In the degenerate neckpinches
constructed by Angenent, Isenberg and Knopf \cite{AIK}, rescaling at
the tip gives Bryant's soliton. In
K\"ahler--Ricci flow, Cao \cite[Proposition~3.1]{CaoDimension} proved that
a Type~II singularity model with nonnegative holomorphic bisectional
curvature and positive Ricci curvature is a K\"ahler steady soliton and
is gradient on its simply connected cover. Among the known examples of
steady solitons are the Riemannian flying wings of Lai and of Chan--Lai--Lee
\cite{LaiFlyingWings,ChanLaiLee}, and the K\"ahler solitons constructed by
Cao, Apostolov--Cifarelli, Conlon--Deruelle, and Chan--Conlon--Lai
\cite{Cao,AC,ConlonDeruelle,CCL}.

Which complete metrics occur as gradient steady Ricci solitons? In real
dimension two, the only nonflat example up to scaling is Hamilton's cigar
\cite{HamiltonCigar,CLN}. In dimension three, Brendle
\cite[Theorem~1.1]{BrendleSteady} showed that every nonflat
$\kappa$-noncollapsed example is Bryant's soliton up to scaling. Deng \cite{DengFour} and Fang \cite{FangUniqueness}
independently classified four-dimensional $\kappa$-noncollapsed
steady solitons with positive curvature operator. Up to scaling, these
are the four-dimensional Bryant soliton and the members of Lai's family.
Using Fang's earlier $O(3)$-symmetry theorem \cite{FangSymmetry},
Deng \cite{DengFour} extended the classification to nonnegative
sectional curvature. Without a curvature sign assumption, rigidity is also known
under hypotheses on the end. For example, Chan and Lai \cite{ChanLaiBryant} characterized Bryant's
soliton in dimensions at least four by its round cylindrical asymptotics.

Complete noncompact Ricci-flat K\"ahler surfaces with Euclidean volume
growth have been classified. Strong $\kappa$-noncollapsing on all scales
(cf.~\cite[Theorem~3.3.3]{CaoZhu}) implies Euclidean volume growth,
since $\Scal\equiv0$ and hence $\Vol(B_g(p,r))\ge\kappa r^4$ for every
$p\in M$ and $r>0$. Cheeger and Naber \cite[Corollary~8.85]{CheegerNaber}
proved that a complete noncompact Ricci-flat four-manifold with Euclidean
volume growth is asymptotically locally Euclidean (ALE). Kronheimer
classified the simply connected ALE hyperk\"ahler spaces
\cite{KronheimerALE,KronheimerTorelli}, and the finite quotients arising
as Ricci-flat K\"ahler surfaces were classified by \c{S}uvaina and
Wright \cite{Suvaina,Wright}. Under the finite-energy assumption, Sun and R.~Zhang
classified the asymptotic geometries of complete noncompact nonflat
hyperk\"ahler four-manifolds \cite[Theorem~1.2]{SunZhang}. More recently,
M.~Li and R.~Zhang proved that every complete Ricci-flat metric on $\mathbb C^2$
is, up to isometry and scaling, either the Euclidean metric or the
Taub--NUT metric \cite[Corollary~1.2]{LiZhangInstantons}.
A general classification of complete K\"ahler steady solitons on complex
surfaces remains open.

We consider solitons with nonnegative holomorphic bisectional curvature.
By the rigidity theorem of Deng and Zhu \cite{DengZhuRigidity}, every
complete $\kappa$-noncollapsed gradient K\"ahler steady soliton with this
curvature condition is isometric to the standard $\mathbb C^n$. Their
earlier theorem treated nonnegative sectional curvature \cite{DengZhuNoncollapse}.

Our aim is to classify the solitons in complex dimension two when
collapse is allowed. We take the K\"ahler surface $(M^4,g,J)$ to be
connected and complete. We call the soliton \emph{toric} if it admits
an effective holomorphic isometric $T^2$-action.
The noncollapsed compactness argument for
extracting a smooth four-dimensional tangent flow as $t\to-\infty$ is
then unavailable. We instead study the metric tangent cone at spatial
infinity. On the associated eternal K\"ahler--Ricci flow, nonnegative
holomorphic bisectional curvature implies that the real curvature
operator is nonnegative, by Proposition~\ref{prop:basiccurvature}. In particular, $\Sec\ge0$.
By Toponogov comparison, a complete noncompact manifold
with nonnegative sectional curvature has a unique metric tangent cone
at infinity (see \cite[Section~8.2.2 and Theorem~10.3.1]{BBI} for the
metric background). For solitons with $\Ric>0$ we show that this cone
is a ray or a Euclidean sector. Theorem~\ref{thm:toricends} treats the
case $\Sec>0$, and Appendix~\ref{sec:cigar} treats the product of two
cigars. The aperture of the cone and the ratio of the Ricci eigenvalues
at the tip give the classification parameters.

\phantomsection\label{def:tipdata}A critical point $o$ of $F$ is called
a \emph{tip}. Write $\Scal$ for the real scalar curvature. By
Lemma~\ref{prop:solitonidentities}, $c=\Scal+|\nabla F|^2$ is constant.
Whenever $\Scal>0$, we rescale $g$ so that $c=1$. At a tip of a
soliton with $\Ric>0$, we then have $\Scal(o)=1$. We order the eigenvalues
of the complex-linear endomorphism $\Ric^\sharp(o)$ as
$0<\lambda_1\le\lambda_2$ and set
\phantomsection\label{def:tipweightratio}$\varrho=\lambda_2/\lambda_1\ge1$.
The \hypertarget{def:ordinarycone}{\emph{tangent cone at infinity}}, or \emph{asymptotic cone}, is the pointed Gromov--Hausdorff limit of $(M,r^{-2}g,o)$ as $r\to\infty$, when this limit exists and is a metric cone. We write $\beta$ for the opening angle of a Euclidean sector and set $\beta=0$ for a ray.

\begin{theorem}[Classification]\label{thm:classification}\label{thm:fullclassification}
Let $(M^4,g,J,F)$ be a complete gradient K\"ahler steady soliton on a connected complex surface with nonnegative holomorphic bisectional curvature. The complex rank of $\Ric$ is constant. When $\Scal>0$, we take $c=1$ by rescaling. Up to biholomorphic isometry and addition of a constant to $F$, the solitons are as follows.
\begin{enumerate}[label=\textup{(\roman*)}]
\item \emph{Rank zero.} The surface is flat and has the form $\mathbb C^2/\Gamma$, where $\Gamma$ is a discrete group of unitary affine isometries acting freely. The lifted potential is any $\Gamma$-invariant real affine function.
\item \emph{Rank one.} The universal cover is the product of Hamilton's cigar $(\mathbb C,g_\sigma)$ \textup{\cite{HamiltonCigar}} and the Euclidean complex line. In the coordinates of Appendix~\ref{sec:cigar}, the quotient is given by
\[
 (w,z)\sim(\chi(a)w,z+a),\qquad a\in\Lambda,
\]
where $\Lambda\subset\mathbb C$ is a discrete additive subgroup and $\chi:\Lambda\to S^1$ is a homomorphism. The lifted potential is $F_\sigma(w)+\ell(z)$ up to a constant, where $\ell$ is real linear, $\ell|_\Lambda=0$ and $4/\sigma+|\dd\ell|^2=1$.
\item \emph{Rank two.} The surface is biholomorphic to $\mathbb C^2$. The potential is proper and has a unique critical point $o$, its minimum. An effective holomorphic isometric two-torus preserves $F$. We have $\Scal(o)=1$ and take $F(o)=0$. Then the asymptotic cone exists and is a ray or a Euclidean sector, and the map
\[
 [g]\longmapsto(\beta,\varrho)
\]
is a bijection from the normalized biholomorphic isometry classes onto $[0,\pi/2]\times[1,\infty)$. For $\beta<\pi/2$ the sectional curvature is positive. For $\beta=\pi/2$ the surface is a product of two scaled Hamilton cigars.
\end{enumerate}
\end{theorem}

Figure~\ref{fig:parameters} shows the parameter space $(\beta,\varrho)$
in part~\textup{(iii)}.
\begin{center}
\begin{minipage}{\linewidth}
\makeatletter\def\@captype{figure}\makeatother
\centering
\begin{tikzpicture}[x=1.35cm,y=1cm,font=\small,
 arrow/.style={-{Latex[length=2mm]},thick}]
\fill[blue!7] (0,0) rectangle (5,3.2);
\draw[arrow] (-.25,0) -- (5.8,0) node[right] {$\beta$};
\draw[arrow] (0,-.25) -- (0,3.8) node[above] {$\varrho$};
\draw[very thick,blue!60!black] (0,0) -- (0,3.2);
\draw[very thick,blue!60!black] (0,0) -- (5,0);
\draw[very thick,blue!60!black] (5,0) -- (5,3.2);
\draw[dotted] (.15,3.2) -- (4.85,3.2);
\node[align=center] at (2.6,2) {Acute sector models $g_P$\\$0<\beta<\pi/2$, $\varrho\ge1$};
\node[anchor=east,align=right] at (-.15,1.9) {Ray ends with\\unequal weights\\Apostolov--Cifarelli};
\node[anchor=west,align=left] at (5.15,1.65) {Products of\\two cigars};
\fill (0,0) circle (2pt);
\node[anchor=north east] at (-.08,-.08) {Cao $(0,1)$};
\fill (5,0) circle (2pt);
\node[anchor=north west,align=left] at (5.05,-.08) {Product of\\equal cigars};
\node[anchor=north,align=center] at (2.5,-.08)
  {Equal weights $\varrho=1$\\Chan--Conlon--Lai flying wings};
\node[anchor=north east,inner sep=1.5pt,yshift=-2pt] at (5,0) {$\pi/2$};
\end{tikzpicture}
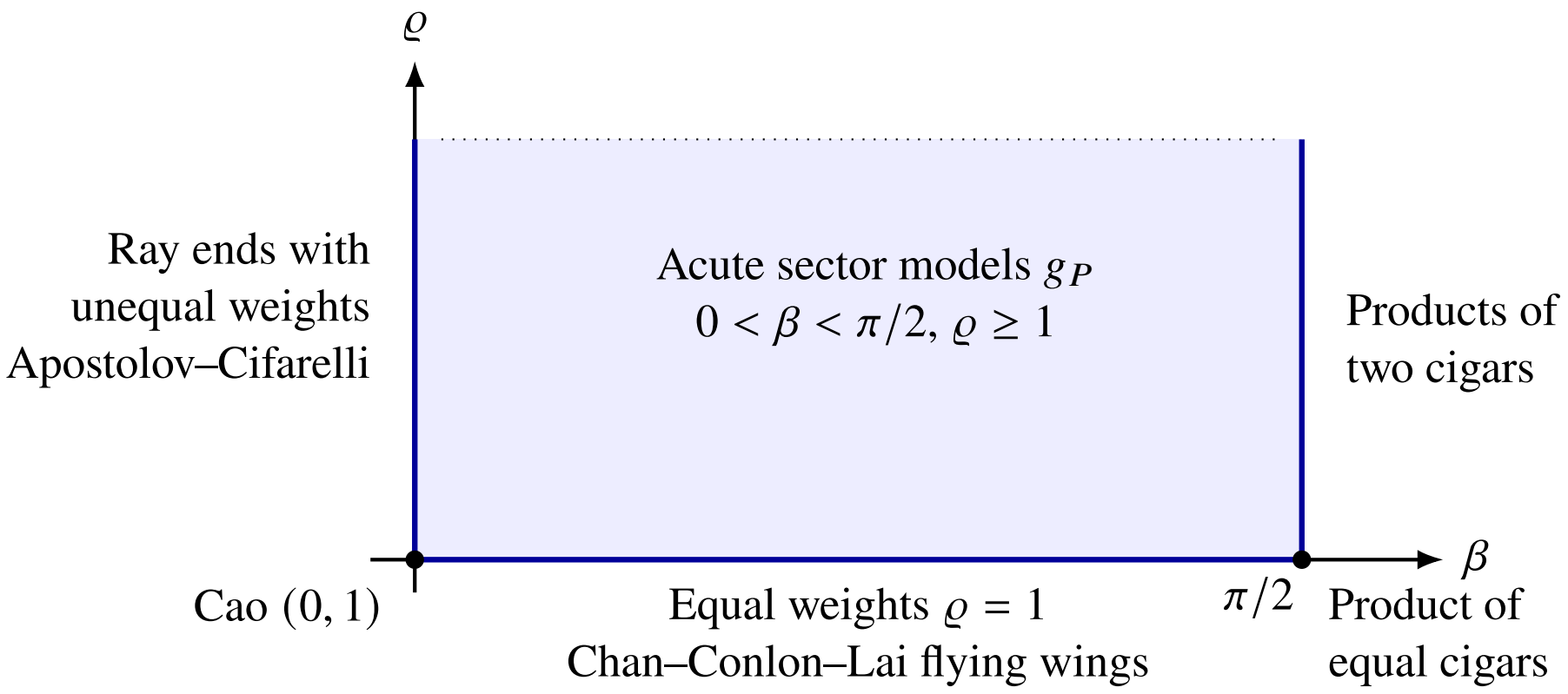
\caption{The parameter space of the rank-two solitons in
Theorem~\ref{thm:classification}\textup{(iii)}. The left and right edges
represent ray ends and products of two cigars, respectively.
The intermediate examples of Chan--Conlon--Lai~\cite{CCL} lie on the
bottom edge ($\varrho=1$, $0<\beta<\pi/2$), between Cao's soliton and
the product of two equal cigars.}
\label{fig:parameters}
\end{minipage}
\end{center}

In Section~\ref{sec:construction} we construct complete toric gradient
K\"ahler steady solitons on $\mathbb C^2$ without a curvature sign
assumption. The construction applies to every normalized positive-definite
symmetric matrix $P$ in Theorem~\ref{thm:sectorexistence}. When $P_{12}>0$,
the asymptotic cone is an obtuse Euclidean sector and the holomorphic
bisectional curvature takes both signs. This occurs even when
both Ricci eigenvalues at the origin are positive.
The family also includes solitons with one zero weight and solitons
with weights of opposite signs. For earlier examples with weights of
opposite signs, see Apostolov--Cifarelli \cite[Section~6.2, Remark~6.2]{AC}.

Under the hypotheses of Theorem~\ref{thm:classification},
Lemma~\ref{lem:curvaturesplitting} shows that either the soliton has positive sectional curvature or its universal cover splits.
If the universal cover splits, each factor is a flat complex line or a
scaled Hamilton cigar. When a flat factor occurs, the deck transformations
and the potentials invariant under them give precisely the quotient data
in Theorem~\ref{thm:classification}\textup{(i)--(ii)}. All the listed quotient data occur, and Subsection~\ref{sec:classificationproof} determines
when two sets of quotient data yield biholomorphically isometric
solitons with potentials agreeing up to a constant. A product of two cigars has a
unique tip and admits no nontrivial free isometric quotient. It has
positive Ricci curvature and aperture $\pi/2$. It remains to treat
the solitons with positive sectional curvature.

We prove that these solitons admit a holomorphic isometric $T^2$-action
(Theorem~\ref{thm:automatictoricity}). Using symmetry at infinity to
produce global Killing fields goes back to Brendle's rotational symmetry
theorems \cite{BrendleSteady,BrendleHigher}. Lai obtained $O(2)$-symmetry
in dimension three \cite{LaiSymmetry}, and Fang obtained $O(3)$-symmetry
for noncollapsed four-dimensional steady solitons with positive curvature
operator \cite{FangSymmetry}. In the K\"ahler setting, we already have
one symmetry. On any gradient K\"ahler soliton, $J\nabla F$ generates
holomorphic isometries \cite[Section~2.3.1]{Bryant},
\cite[Section~2.5]{ConlonDeruelleSun}.
In Bryant's global Poincar\'e coordinates \cite{Bryant}, its flow rotates
the two complex coordinates with weights $\lambda_1,\lambda_2$.
If $\varrho$ is irrational, the closure of this flow is the full
diagonal torus. If $\varrho=q/p$ in lowest terms, the flow generates
a circle and the quotients of the regular levels
$\Sigma_s=\{F=s\}$ have a common complex orbifold base
$B=\mathbb P(p,q)$ (Proposition~\ref{thm:rationalquotient}\textup{(1)}).
Following Tran's reduction \cite[Theorem~1.1]{TranStructure}, we study
the quotient metric $g_s$ on $B$. The inverse conformal factor of
$|\nabla F|^2g_s$ relative to a fixed reference metric decreases to a
limit. If the limit is positive somewhere, its positivity set carries
a complete flat cylinder metric. If it vanishes identically, we prove
uniform scalar curvature decay, and Tran's asymptotic base theorem
\cite[Theorem~1.3(i)]{TranStructure} gives convergence of $s^{-1}g_s$,
after pullback, to a compact shrinking orbifold. In both cases the
limiting metric supplies a circle of rotations on the base. We lift
this circle holomorphically and apply a drift-Laplacian estimate to
the variation of the canonical K\"ahler potential. The variation vanishes,
so the lifted circle acts isometrically and provides the second symmetry.

The torus action reduces the steady equation to a scalar equation for a
convex symplectic potential $U$ on the moment quadrant
$\{x_1,x_2\ge0\}$, where $F=\lambda_1x_1+\lambda_2x_2$
(Subsection~\ref{sec:globalmoments}). For shrinkers, Cifarelli
\cite[Theorem~A]{CifarelliShrinker} proved uniqueness up to biholomorphism
of a complete torus-invariant gradient K\"ahler shrinker on a fixed
noncompact complex toric manifold with finitely many torus fixed points.
In the steady case, even on $\mathbb C^2$ we need to determine the
asymptotic behavior of $U$. After rescaling so that $c=1$, we have
$2(\lambda_1+\lambda_2)=\Scal(o)=1$, whence
\[
 \lambda_1=\frac{1}{2(1+\varrho)},\qquad
 \lambda_2=\frac{\varrho}{2(1+\varrho)}.
\]
Theorem~\ref{thm:toricends} distinguishes ray and sector ends by the
growth of the transverse metric density on the levels of $F$.

On a ray end, the moment segment $F=s$ has metric
$\dd x_1^2/\merq(s,x_1)$. With $v=x_1/s$, the rescaled coefficient
$\merq(s,sv)/s$ converges to a profile $f_*(v)$ determined by the two
weights, with relative error $O(s^{-1})$ on the interior of the
segment (Lemma~\ref{lem:rayprofile}). The leading terms therefore agree
for two solitons with the same weights. After affine normalization,
comparison on compact sublevels shows that the difference of the potentials
is bounded and that its level oscillation is nondecreasing
(Lemma~\ref{lem:raybounds}). A blow-down limit solves the angular heat
equation on $[0,\lambda_1^{-1}]$ and has the same oscillation at every
time. The weighted energy identity in Lemma~\ref{lem:angularheat}
forces this oscillation to vanish, proving uniqueness
(Theorem~\ref{thm:raycomparison}). The representative is Cao's
soliton for $\varrho=1$ and an Apostolov--Cifarelli soliton for
$\varrho>1$ (Proposition~\ref{prop:rayrepresentatives}).

On a sector end, the Gram matrix $H=(\DD_x^2U)^{-1}$ of the coordinate rotation fields converges along each free gradient trajectory to the same
positive-definite matrix $P$, and $H\le P$ everywhere. The moment
quadrant has limiting metric $P^{-1}$. Its aperture and the weights
determine $P$ by the relations in Lemma~\ref{lem:matrixcalibration},
\phantomsection\label{not:diagonalvector}
\[
 P\lambda=2\boldsymbol{e},\qquad
 \cos\beta=-\frac{P_{12}}{\sqrt{P_{11}P_{22}}},\qquad
 \lambda=(\lambda_1,\lambda_2)^T,\quad \boldsymbol{e}=(1,1)^T.
\]
On each closed interior moment cone, $\DD_x^2U$ converges exponentially
to $P^{-1}$. After subtracting an affine function, the potential
satisfies $U(x)=\frac12x^TP^{-1}x+O(e^{-\kappa F})$ there
(Claim~\ref{claim:sectoraffine}). Convexity bounds the normalized
difference of two such potentials on the whole quadrant. A quadratic
barrier and the maximum principle on compact sublevels give equality
of the normalized potentials (Theorem~\ref{thm:sectorcomparison}).
Matching the collapsing circle on each facet gives a torus-equivariant
biholomorphic isometry.

Finally, Section~\ref{sec:construction} proves a general existence
theorem independent of the classification. For each normalized matrix
$P$, we retain the two one-variable terms in the symplectic potential
of a product of cigars and replace its quadratic part by
$\frac12x^TP^{-1}x$. Starting from this background, we run the modified
K\"ahler--Ricci flow. Barriers bound the evolving potential, and the
flow converges smoothly on compact sets to a complete steady soliton
$g_P$ with the prescribed asymptotic sector. For positive tip weights
and an acute aperture, Lemma~\ref{lem:matrixcalibration} gives a matrix
with $P_{12}<0$. In this case $g_P$ has positive sectional curvature,
which gives the acute sector examples in
Theorem~\ref{thm:classification}\textup{(iii)}.
Appendix~\ref{sec:explicitrays} gives
the computations for the cigars and the ray models of Cao and Apostolov--Cifarelli.

Chan--Conlon--Lai construct their K\"ahler flying wings by taking
expanders asymptotic to a family of K\"ahler cones, normalizing the
tip scalar curvature, and passing to pointed limits as the asymptotic
volume ratios tend to zero \cite[Section~5]{CCL}. Their examples on
$\mathbb C^2$ have equal tip weights \cite[Proposition~B.3]{CCL}, hence
$\lambda_1=\lambda_2=1/4$ in our normalization. At the tip, choose a real unit vector
in each of the two complex lines fixed by the respective circle factors
of the $U(1)\times U(1)$-action. In the intermediate examples the
sectional curvature of the plane spanned by these vectors lies strictly
between the corresponding values for Cao's soliton and the product of
two equal cigars \cite[Section~5, proof of Theorem~A]{CCL}. These are the endpoints
of the equal-weight family in Theorem~\ref{thm:classification}\textup{(iii)}.
Thus each intermediate example is isometric to an equal-weight model
$g_P$ with $0<\beta<\pi/2$.

\subsection*{Acknowledgments}
The author thanks Professor Yu Li for introducing her to this problem
and for helpful discussions about it.

\subsection*{AI declaration}
This project began in 2024. The original plan was to classify the
tangent cones at infinity, use collapsing theory for manifolds of
nonnegative sectional curvature to construct a singular torus fibration,
and then obtain an isometric $T^2$-action by a perturbation argument.
This approach was developed only in part. Beginning in September 2026,
ChatGPT-6-Astra was used to complete the project. It proposed the proof
strategy adopted here and helped draft and revise the manuscript.
The author takes full responsibility for the mathematical content and
correctness of this paper.

\section{Preliminary results and conventions}
\label{sec:basicgeometry}\label{sec:initial}
Let $(M^4,g,J,F)$ be a complete gradient K\"ahler steady soliton on a connected
complex surface. We use the sign convention $\Ric=\nabla^2 F$,
the real scalar curvature
$\Scal=\operatorname{tr}_{\mathbb R}\Ric$, the K\"ahler form
$\omega(U,V)=g(JU,V)$, and the Laplacian $\Delta=\operatorname{div}_g\nabla_g$.

\subsection{Soliton identities and flows}
\label{sec:solitonidentities}

\begin{definition}[Soliton vector fields and flows]\label{def:canonicalflows}
Set $X_0=\nabla F$ and $Y_0=JX_0$, and denote their flows by
$\Phi_t$ and $\Theta_t$, respectively. With our sign convention, the
self-similar Ricci flow of the soliton is $g(t)=\Phi_{-t}^*g$
\cite[Theorem~4.1]{CLN}.
\end{definition}

\begin{definition}[Drift Laplacian]\label{def:driftlaplacian}
For a smooth real function $u$, set
$\Delta_F u=\Delta u+X_0(u)=e^{-F}\operatorname{div}_g(e^F\nabla u)$.
\end{definition}

For shrinkers, the convention in \cite[Section~2]{LiZhangRigidity} is
$\Delta_f u=\Delta u-\langle\nabla f,\nabla u\rangle$.

\begin{lemma}\label{prop:solitonidentities}
There is a constant $c\ge0$ such that
\begin{equation}\label{eq:basicsteadynormalization}
 \Delta F=\Scal,\qquad \dd \Scal=-2\Ric(X_0,\cdot),\qquad \Scal+|X_0|^2=c.
\end{equation}
Moreover,
\begin{equation}\label{eq:basicdriftidentities}
 \Delta_F F=c,\qquad \Delta_F \Scal=-2|\Ric|^2.
\end{equation}
In particular, $0\le \Scal\le c$ and $|X_0|\le\sqrt c$. Either $\Ric\equiv0$ or $\Scal>0$ everywhere.
If $\Ric\ge0$, the potential is convex and
\begin{equation}\label{eq:basicgradientbounds}
 |\Ric|\le \Scal,\qquad |\dd \Scal|\le2\sqrt c\,\Scal.
\end{equation}
If $\Ric>0$, then $F$ is strictly convex and $M$ is noncompact.
\end{lemma}
\begin{proof}
Tracing the soliton equation gives $\Delta F=\Scal$. The contracted
Bianchi identity gives $\dd \Scal=-2\Ric(X_0,\cdot)$, so
$\Scal+|X_0|^2$ is constant. Taking the divergence of the identity for
$\dd \Scal$ gives the scalar equation in \eqref{eq:basicdriftidentities}.
The equation for $F$ follows from \eqref{eq:basicsteadynormalization}.
By Zhang \cite{ZhangComplete}, $X_0$ is complete. Hence
$g(t)=\Phi_{-t}^*g$ is a complete eternal Ricci flow. B.-L.~Chen's
nonnegativity theorem for ancient solutions \cite[Corollary~2.5]{ChenScalar}
gives $\Scal\ge0$, so \eqref{eq:basicsteadynormalization} yields
$\Scal\le c$ and $|X_0|\le\sqrt c$. If $\Scal$ vanishes at one point,
the strong minimum principle applied to $\Delta_F\Scal\le0$ gives
$\Scal\equiv0$. Equation~\eqref{eq:basicdriftidentities} then gives
$\Ric\equiv0$. When $\Ric\ge0$, convexity follows from the
soliton equation, and the norm of $\Ric$ is bounded by its trace.
The formula for $\dd \Scal$ gives the second bound in
\eqref{eq:basicgradientbounds}. If $\Ric>0$, the Hessian of $F$ is
positive definite, and integrating $\Delta F=\Scal>0$ excludes compactness.
\end{proof}

If $c=0$, then \eqref{eq:basicsteadynormalization} gives $\Scal\equiv0$
and $F$ is constant. Hence $\Ric=\nabla^2 F\equiv0$.
When $\Scal>0$, we replace $g$ by $cg$ and leave $F$ unchanged.
This preserves the soliton equation and divides both $\Scal$ and
$|\nabla F|^2$ by $c$. Thus we always take $c=1$ in this case.

\begin{proposition}\label{prop:basicflows}
The vector fields of Definition~\ref{def:canonicalflows} are complete
and holomorphic. The field $Y_0$ is Killing, $[X_0,Y_0]=0$, and
\begin{equation}\label{eq:phasehamiltonian}
 Y_0F=0,\qquad \iota_{X_0}\omega=\dd^c F,\qquad
 \iota_{Y_0}\omega=-\dd F,
 \qquad \dd^c F=-\dd F\circ J.
\end{equation}
For every real tangent vector $U$,
$\dd\dd^c F(U,JU)=2\Ric(U,U)$. In particular, $F$ is
plurisubharmonic if $\Ric\ge0$. The self-similar flow of
Definition~\ref{def:canonicalflows} is a complete eternal K\"ahler--Ricci flow satisfying
\begin{equation}\label{eq:eternalsolitonflow}
 \partial_tg(t)=-2\Ric_{g(t)},\qquad t\in\mathbb R.
\end{equation}
The flow $\Theta_t$ preserves $g$, $J$, $\omega$, $F$, and $\Scal$.
\end{proposition}
\begin{proof}
The endomorphism $A=\nabla X_0=\Ric^\sharp$ is self-adjoint and
commutes with $J$. Thus $X_0$ and $Y_0$ are holomorphic,
$\nabla Y_0=JA$ is skew-adjoint, and $[X_0,Y_0]=0$.
By Lemma~\ref{prop:solitonidentities},
$|Y_0|=|X_0|\le\sqrt c$, so $Y_0$ is also complete. The convention for $\omega$ gives
\eqref{eq:phasehamiltonian}. Since $\nabla J=0$ and $\nabla^2F=\Ric$,
\[
 \dd\dd^c F(U,JU)=\nabla^2F(U,U)+\nabla^2F(JU,JU)=2\Ric(U,U).
\]
The identity $\mathcal L_{X_0}g=2\Ric$ gives \eqref{eq:eternalsolitonflow},
and each time slice is a pullback of the complete metric.
Finally, $\Theta_t$ acts by holomorphic isometries and preserves $F$
by \eqref{eq:phasehamiltonian}.
\end{proof}

\subsection{Curvature in dimension four}
\label{sec:basiccurvature}

For real vectors, the K\"ahler symmetries and the first Bianchi identity
give
\begin{equation}\label{eq:bisectional-curvature}
 \Rm(u,Ju,v,Jv)=\Rm(u,v,u,v)+\Rm(u,Jv,u,Jv).
\end{equation}

We use $\Sec(u,v)=\Rm(u,v,u,v)$ for orthonormal $u,v$.
Extending $\Rm$ complex multilinearly, we write
\[
 R(Z,\overline{Z'},W,\overline{W'})
 =\Rm(Z,\overline{Z'},\overline{W'},W)
\]
for vectors of type $(1,0)$. Thus for $Z=(u-\sqrt{-1}Ju)/\sqrt{2}$
and $W=(v-\sqrt{-1}Jv)/\sqrt{2}$ we have
$R(Z,\bar Z,W,\bar W)=\Rm(u,Ju,v,Jv)$.

\begin{proposition}\label{prop:basiccurvature}
For a complete gradient K\"ahler steady soliton on a complex surface with
nonnegative holomorphic bisectional curvature, the real curvature operator is
nonnegative. In particular, $\Sec\ge0$, and the full curvature tensor
is uniformly bounded along \eqref{eq:eternalsolitonflow}.
\end{proposition}
\begin{proof}
Nonnegative bisectional curvature gives $\Ric\ge0$. Each bisectional
curvature of unit complex vectors is bounded above by the Ricci
curvature in the first direction, and $\Scal\le c$ by
\eqref{eq:basicsteadynormalization}. These bounds hold along the
complete eternal flow \eqref{eq:eternalsolitonflow}. If $M$ is
noncompact, Chen--Tang--Zhu \cite[Lemma~3.1]{CTZ} give $\Rm\ge0$.
Cho--Li \cite[Lemma~4.6]{ChoLi} proved the same conclusion for
complete ancient K\"ahler surfaces with nonnegative isotropic curvature.
On a K\"ahler surface this condition is equivalent to nonnegative
orthogonal bisectional curvature and hence follows from our hypothesis. If $M$ is compact, integrating $\Delta F=\Scal\ge0$
gives $\Scal\equiv0$, so all bisectional curvatures vanish and $g$ is flat.
Finally, the trace of the nonnegative curvature operator is $\Scal/2\le c/2$,
which gives the uniform curvature bound.
\end{proof}

\begin{lemma}\label{lem:curvaturesplitting}
Let $(N^4,h,J,F)$ be a complete gradient K\"ahler steady soliton on a
connected complex surface with nonnegative curvature operator.
Either its curvature operator is positive on real $(1,1)$-forms, in
which case $\Sec>0$, or its universal cover splits biholomorphically
and isometrically as a product of two complete curves, each a flat
complex line or a scaled Hamilton cigar.
If both factors are cigars, $N$ itself is their product.
\end{lemma}
\begin{proof}
Since $\Rm\ge0$, the trace bound $\tr\Rm=\Scal/2\le c/2$ from
\eqref{eq:basicsteadynormalization} bounds the curvature along the
lifted eternal flow. On the universal cover, Hamilton's strong maximum
principle \cite[Theorem~8.3]{Hamilton1986} and the holonomy argument
in \cite[Theorem~7.34]{CLN} show that an irreducible K\"ahler factor
has positive curvature operator on real $(1,1)$-forms unless it is
symmetric or Einstein. See also \cite[Section~5, proof of Theorem~A]{CCL}.
If the cover is irreducible and either symmetric or Einstein, its
scalar curvature is constant. Then \eqref{eq:basicdriftidentities}
gives $\Ric=0$.
Since $\Rm\ge0$, the cover would be flat. In the positive case every
nonzero decomposable two-form has a nonzero $(1,1)$ component,
since a nonzero real form of type $(2,0)+(0,2)$ on a complex
surface has nonzero square. It follows that $\Sec>0$.

In the reducible case, the K\"ahler de Rham splitting gives two
complete simply connected curves. The mixed Hessian of the lifted
potential vanishes, so each curve is a steady soliton. Its Gaussian
curvature $K\ge0$ satisfies $\dd K=-K\,\dd f$, where $f$ is the factor
potential. Hence the curve is flat or $K>0$ everywhere. In the latter
case, parametrize the negative gradient trajectory from a regular
point $p$ by arclength $s$. Along it $f$ decreases, so $K$ increases and
$\dd|\nabla f|/\dd s=-K\le-K(p)$. By completeness the trajectory
reaches a critical point in finite arclength. There $K$ attains its
maximum by the steady identity. After rescaling at the maximum,
Hamilton's classification \cite[Theorem~4.4.3]{CaoZhu} identifies the
factor with the cigar. Thus the cover is a product
of two cigars, a cigar times $\mathbb C$, or $\mathbb C^2$. In the
first case every isometry fixes the pair of tips, the unique maximum
point of the scalar curvature. The deck group is therefore trivial.
\end{proof}

\begin{lemma}\label{lem:strict}
For a complete gradient K\"ahler steady soliton on a connected complex surface, positive
sectional curvature is equivalent to positive holomorphic bisectional
curvature. Under either condition the curvature operator is positive
on real $(1,1)$-forms. If the bisectional curvature is nonnegative,
then $\Ric>0$ if and only if the sectional curvature is positive or
the surface is a product of two scaled Hamilton cigars.
\end{lemma}
\begin{proof}
If $\Sec>0$, at least one term on the right-hand side of
\eqref{eq:bisectional-curvature} is positive for every pair of
nonzero $u,v$. Conversely, positive bisectional curvature excludes a
product splitting, since the bisectional curvature of the two factor
lines vanishes. Proposition~\ref{prop:basiccurvature} and
Lemma~\ref{lem:curvaturesplitting} then give the asserted positivity.
Among the products in Lemma~\ref{lem:curvaturesplitting}, only a product
of two cigars has positive Ricci curvature. Its mixed planes have zero sectional curvature.
\end{proof}

\subsection{The soliton potential and its level sets}
\label{sec:basicpotential}

\begin{proposition}\label{prop:basictip}
Suppose the holomorphic bisectional curvature is nonnegative and $\Ric>0$.
Then $M$ is diffeomorphic to $\mathbb R^4$. The unique
critical point of $F$ is its minimum $o$. The scalar curvature has its
unique critical point at $o$, where it attains its maximum $\Scal(o)=1$.
\end{proposition}
\begin{proof}
Lemma~\ref{prop:solitonidentities} gives noncompactness, so the
equilibrium-point theorem of Deng--Zhu \cite{DZtip}
applies. The potential $F$ has a unique critical point $o$, its minimum
by strict convexity.
Equation~\eqref{eq:basicsteadynormalization} gives $\Scal(o)=1$ and
$\Scal<1$ away from $o$. Since $\dd \Scal=-2\Ric(X_0,\cdot)$ and $\Ric>0$,
$o$ is also the only critical point of $\Scal$. The Cao--Hamilton result
in \cite[Proposition~3.2]{CaoDimension} now gives the diffeomorphism
$M\simeq\mathbb R^4$.
\end{proof}

For the remainder of this section assume $\Sec>0$. We fix the additive constant
of the potential at the tip. Our normalizations are
\begin{equation}\label{eq:tipnormalization}
                      F(o)=0,\qquad c=\Scal(o)=1.
\end{equation}

\begin{proposition}
\label{prop:potentialgrowth}
Write $r(x)=d_g(o,x)$. There are constants
$m>0$ and $C<\infty$ such that
\begin{equation}\label{eq:potentialgrowthbound}
              mr(x)-C\le F(x)\le r(x).
\end{equation}
Thus $F$ is a proper exhaustion, positive on $M\setminus\{o\}$, with
compact sublevels. On each region $\{F\ge s_0\}$ with $s_0>0$,
there is a constant $a_0(s_0)>0$ such that
\begin{equation}\label{eq:basicradiallower}
                 \sola:=|X_0|^2=1-\Scal\ge a_0(s_0).
\end{equation}
\end{proposition}
\begin{proof}
Choose $r_0,b>0$ with $\Ric\ge bg$ on $B(o,r_0)$.
Along a unit-speed minimizing geodesic from $o$ of length at least
$r_0$, the derivative of $F$ is at least $br_0$ for $r\ge r_0$,
by $\nabla^2 F=\Ric>0$. Integration gives the lower bound in
\eqref{eq:potentialgrowthbound}, and $|\nabla F|\le1$ gives the upper
bound. The same radial derivative bounds $|\nabla F|$ from below
outside $B(o,r_0)$. Inside the closed ball its minimum on
$\{F\ge s_0\}$ is positive whenever that set meets the ball.
This proves \eqref{eq:basicradiallower}.
\end{proof}

\begin{proposition}
\label{prop:basiclevels}
Every trajectory of $X_0$ converges to $o$ in backward time. A
nonconstant $X_0$-trajectory meets each positive level exactly once
and has $F\to\infty$ in forward time. Each level
$\Sigma_s=\{F=s\}$ with $s>0$ is a smooth compact three-sphere, and
\[
                 M\setminus\{o\}\simeq(0,\infty)\times S^3.
\]
The field $V=X_0/\sola$ identifies the levels using $s=F$ as parameter.
Along the flow of $V$,
\begin{equation}\label{eq:basiclevelderivatives}
 VF=1,\qquad V\Scal=-\frac{2\Ric(X_0,X_0)}{\sola}<0,\qquad
 V\sola=\frac{2\Ric(X_0,X_0)}{\sola}>0.
\end{equation}
\end{proposition}
\begin{proof}
By Proposition~\ref{prop:basictip}, $o$ is the unique critical point
of $F$. It is a nondegenerate minimum, so the Morse lemma and
properness identify all sufficiently small positive levels with $S^3$.
Since $F$ is proper by Proposition~\ref{prop:potentialgrowth}, each
slab between two positive levels is compact. The identity $VF=1$
therefore identifies any two such levels diffeomorphically by the
flow of $V$. On a nonconstant $X_0$-trajectory, $F$ increases at
speed $\sola$, which has a positive lower bound on each
$\{F\ge s_0\}$ by \eqref{eq:basicradiallower}. Thus $F$ tends to
infinity in forward time and to zero in backward time. Compactness
of the sublevels and uniqueness of the minimum give backward
convergence to $o$. Differentiating $F$ and
\eqref{eq:basicsteadynormalization} along $V$ gives
\eqref{eq:basiclevelderivatives}.
\end{proof}

The following estimate on potential sublevels is a variant of the
Cheng--Yau gradient estimate \cite{CY}. For gradient estimates and a
Liouville theorem for weighted harmonic functions on smooth metric
measure spaces, see Brighton \cite[Theorems~1 and~2]{Brighton}.

\begin{lemma}[Gradient estimate for drift-harmonic functions]
\label{lem:scalar}
On a connected complete steady
soliton with $\Ric=\nabla^2F$, proper $F\ge0$, and $\Scal\ge0$, every
smooth solution of $\Delta_Fu=0$ satisfies
\begin{equation}\label{eq:driftgradientestimate}
 \sup_{\{F\le r\}}|\nabla u|^2
             \le\frac{C}{r}\sup_{\{F\le2r\}}|u|^2
\end{equation}
whenever $r\ge1$ and $\{F\le r\}$ is nonempty. The constant $C$ is
independent of $u$ and $r$. In particular, every bounded smooth
solution is constant.
\end{lemma}
\begin{proof}
If $\Scal+|\nabla F|^2=0$, then $F$ is constant. Since $F$ is proper,
$M$ is compact, and the maximum principle gives the conclusion. Otherwise rescale to
$\Scal+|\nabla F|^2=1$. This multiplies $\Delta_F$ by a positive
constant and preserves its kernel.

The identities \eqref{eq:basicsteadynormalization}
and \eqref{eq:basicdriftidentities} hold in every dimension and now give
$|\nabla F|\le1$ and $\Delta_F F=1$. The drift Bochner identity and the
steady equation give $\Delta_F|\nabla u|^2=2|\nabla^2u|^2$.
Choose a smooth cutoff $0\le\eta\le1$ equal to one on $[0,1]$ and
zero on $[2,\infty)$, with $|\eta'|^2\le C\eta$ and $|\eta''|\le C$.
For $\chi=\eta(F/r)$ the chain rule and $|\nabla F|\le1$ give
\[
 |\Delta_F\chi|\le C/r,\qquad |\dd\chi|^2\le C\chi/r^2.
\]
Set $v=|\nabla u|^2$ and $W=\chi v+(A/r)u^2$, where $A$ is a fixed
large constant. A maximum of $W$ on $\{F\le2r\}$ exceeding
$(A/r)\sup_{\{F\le2r\}}u^2$ is interior and has $\chi v>0$.
At such a point,
\[
 2\langle\nabla\chi,\nabla v\rangle
 \ge-\chi|\nabla^2u|^2-4|\dd\chi|^2v/\chi.
\]
Since $\Delta_F u^2=2v$ and $r\ge1$, this gives
$\Delta_F W\ge\chi|\nabla^2u|^2+(A/r)v>0$ if $A$ is sufficiently
large, contradicting the maximum principle. Thus $W$ is bounded by
$(A/r)\sup_{\{F\le2r\}}u^2$. On $\{F\le r\}$ we have $\chi=1$,
which gives \eqref{eq:driftgradientestimate}. Scaling back changes
only the constant. For bounded $u$, letting $r\to\infty$ gives
$\nabla u=0$.
\end{proof}

\subsection{Global Poincar\'e coordinates and soliton weights}
\label{sec:bryantcoordinates}

In a local holomorphic chart $z=(z_1,z_2)$, the Hermitian coefficients
of the metric are
\[
 g^{\mathrm H}_{j\bar k}
 :=2g(\partial_{z_j},\partial_{\bar z_k}),
 \qquad j,k\in\{1,2\},
\]
where we use the complex-bilinear extension of $g$.
The positive-definite Hermitian matrix
$g^{\mathrm H}=(g^{\mathrm H}_{j\bar k})$ represents $g$ as
\[
 g=\frac12\sum_{j,k=1}^2g^{\mathrm H}_{j\bar k}
   \bigl(\dd z_j\otimes \dd \bar z_k+\dd \bar z_k\otimes \dd z_j\bigr).
\]
In Section~\ref{sec:toric}, $H$ denotes the Gram matrix of the rotation fields $K_1,K_2$.
We write $(g^{\mathrm H})^{j\bar k}$ for the inverse tensor,
so $(g^{\mathrm H})^{j\bar k}g^{\mathrm H}_{\ell\bar k}=\delta^j_\ell$.
The Euclidean metric has $g^{\mathrm H}=I$ in this convention. The K\"ahler form
$\omega(U,V)=g(JU,V)$ and the real Laplacian are given by
\[
 \omega=\frac{\sqrt{-1}}{2}g^{\mathrm H}_{j\bar k}\dd z_j\wedge \dd \bar z_k,
 \qquad \Delta=4(g^{\mathrm H})^{j\bar k}\partial^2_{z_j \bar z_k}.
\]
We sum repeated indices from one to two and use
$\partial^2_{z_j \bar z_k}=\partial_{z_j}\partial_{\bar z_k}$.
A local real metric potential $\phi^{\mathrm R}$ satisfies
$g^{\mathrm H}_{j\bar k}=\partial^2_{z_j \bar z_k}\phi^{\mathrm R}$,
so $\omega=\frac{\sqrt{-1}}{2}\partial\bar\partial\phi^{\mathrm R}$.
Adding $\sqrt{-1}\,\partial\bar\partial\varphi$ to the K\"ahler form therefore
adds $2\varphi$ to the real metric potential.

\begin{theorem}\label{thm:basicbryant}
There are global holomorphic coordinates
$z=(z_1,z_2):M\to\mathbb C^2$ with $z(o)=0$ such that
\begin{equation}\label{eq:linearizedfield}
 Z:=\frac12(X_0-\sqrt{-1}\,JX_0)
    =\lambda_1z_1\partial_{z_1}
     +\lambda_2z_2\partial_{z_2},\qquad 0<\lambda_1\le\lambda_2.
\end{equation}
The numbers $\lambda_1,\lambda_2$ are the eigenvalues of
$\Ric^\sharp(o)$ acting on the complex tangent space. Each contributes
twice to the real spectrum, and
\begin{equation}\label{eq:weightssum}
          X_0=2\operatorname{Re}Z,\qquad
          1=\Scal(o)=2(\lambda_1+\lambda_2).
\end{equation}
In these coordinates,
\begin{equation}\label{eq:basicweightedvolume}
                 \log\det g^{\mathrm H}+F=C_0,
\end{equation}
so the measure $e^F \dd V_g$ has constant density with respect to
Euclidean volume.
\end{theorem}
\begin{proof}
Our surface is complete with positive Ricci curvature. By
Proposition~\ref{prop:basictip}, it is diffeomorphic to $\mathbb R^4$
and its scalar curvature has a critical point. Bryant's theorem
\cite[Section~4, Theorem~3]{Bryant} therefore gives global special
coordinates that linearize the soliton field. Bryant's holomorphic field is our
$Z$, and his real $X$ is half our gradient field. At $o$ we have
$DX_0=\Ric^\sharp$, which gives \eqref{eq:linearizedfield} and \eqref{eq:weightssum}.
The special-coordinate identity
\cite[Definition~1 and Remark~1, p.~59]{Bryant} gives \eqref{eq:basicweightedvolume}.
\end{proof}

\begin{definition}[Poincar\'e coordinates and weights]\label{def:bryantweights}
We choose \emph{Poincar\'e coordinates} for which the weighted volume
form $e^F\dd V_g$ has constant Euclidean density, as in
\eqref{eq:basicweightedvolume}.
The \emph{soliton weights} $\lambda_1,\lambda_2$ are the complex
Ricci eigenvalues at the tip and the linear coefficients in \eqref{eq:linearizedfield}.
\end{definition}

\begin{corollary}\label{cor:basictipexpansion}
A linear change of Poincar\'e coordinates gives
$g^{\mathrm H}(0)=I$ and preserves the diagonal field \eqref{eq:linearizedfield}.
In these coordinates,
\begin{equation}\label{eq:basictipexpansion}
 F(z)=\frac12\sum_{j=1}^2\lambda_j|z_j|^2+O(|z|^3).
\end{equation}
\end{corollary}
\begin{proof}
At $o$ the self-adjoint endomorphism $DX_0=\Ric^\sharp$ has an
orthonormal complex eigenbasis. A constant linear change to that
basis preserves \eqref{eq:linearizedfield}. Taylor's formula, the normalization
\eqref{eq:tipnormalization}, and $\nabla^2F(o)=\Ric(o)$ give \eqref{eq:basictipexpansion}.
\end{proof}

The quadratic vanishing of $F$ at the tip lets us integrate it
along the contracting flow $\Phi_t$ as $t\to-\infty$ to obtain a
global K\"ahler potential. In Proposition~\ref{prop:weightedcirclerigidity}
we differentiate this potential along a lifted circle action to prove
that the action preserves the metric.

\begin{definition}[Canonical real K\"ahler potential]
\label{def:canonicalpotential}
With the normalization \eqref{eq:tipnormalization}, define the canonical real
K\"ahler potential by
\begin{equation}\label{eq:basiccanonicalpotential}
           \phi^{\mathrm R}(z)=4\int_{-\infty}^0F(\Phi_tz)\,\dd t
\end{equation}
on $M$.
\end{definition}

\begin{proposition}
\label{prop:basiccanonicalpotential}
The integral in Definition~\ref{def:canonicalpotential} converges
smoothly and satisfies
\[
 g^{\mathrm H}_{j\bar k}=\partial^2_{z_j \bar z_k}\phi^{\mathrm R},\qquad
 \phi^{\mathrm R}(o)=0,\qquad X_0\phi^{\mathrm R}=4F,\qquad
 Y_0\phi^{\mathrm R}=0.
\]
The potential is invariant under every holomorphic isometry that
commutes with $X_0$ and fixes $o$.
\end{proposition}
\begin{proof}
By \eqref{eq:linearizedfield}, in Poincar\'e coordinates the maps
$\Phi_t$ contract each compact set to $o$ exponentially as
$t\to-\infty$, and their differentials decay exponentially as well.
Together with \eqref{eq:basictipexpansion}, this gives convergence
of the integral in every $C^k$ norm. Cartan's formula and
\eqref{eq:phasehamiltonian} give
$\mathcal L_{X_0}\omega=\dd \dd^cF$. Integrating
$\partial_t\Phi_t^*\omega$ and using
$\Phi_t^*\omega\to0$ gives
\[
 \omega=\frac14\dd \dd^c\phi^{\mathrm R}
       =\frac{\sqrt{-1}}{2}\partial\bar\partial\phi^{\mathrm R}.
\]
Along the gradient flow,
\[
 X_0(F\circ\Phi_t)(z)=(X_0F)(\Phi_tz)=\partial_t F(\Phi_tz).
\]
Integrating in $t$ and using $F(\Phi_tz)\to0$ as $t\to-\infty$ gives
$X_0\phi^{\mathrm R}=4F$.
A holomorphic isometry fixing $o$ and commuting with $X_0$ preserves
$\dd F=g(X_0,\cdot)$ and hence $F$. It therefore preserves the
integral. By Proposition~\ref{prop:basicflows}, $\Theta_t$ has these
properties, so $Y_0\phi^{\mathrm R}=0$. This is Bryant's
canonical potential in our normalization
\cite[Proposition~11 and (4.27)]{Bryant}.
\end{proof}

\subsection{The orbits of \texorpdfstring{$J\nabla F$}{J grad F} on the level sets}
\label{sec:basicphaseflow}

\begin{proposition}
\label{prop:weightedphaseflow}
In global Poincar\'e coordinates the flows of $X_0$ and $Y_0$ are
\begin{equation}\label{eq:basicexplicitflows}
 \begin{aligned}
 \Phi_t(z_1,z_2)&=(e^{\lambda_1t}z_1,e^{\lambda_2t}z_2),\\
 \Theta_t(z_1,z_2)&=(e^{\sqrt{-1}\lambda_1t}z_1,e^{\sqrt{-1}\lambda_2t}z_2).
 \end{aligned}
\end{equation}
For each $s>0$, the field $Y_0$ is tangent to $\Sigma_s$ and
satisfies $|Y_0|^2=\sola>0$ there. If $\lambda_1=\delta p$ and
$\lambda_2=\delta q$ with $p\le q$ coprime positive integers, then
$\delta^{-1}Y_0$ generates an effective locally free circle action of
period $2\pi$ on $\Sigma_s$. The stabilizers have orders $p$ and $q$
on the $z_1$- and $z_2$-axes, respectively, and are trivial off the axes.

For every $s>0$, each coordinate axis meets $\Sigma_s$ in a single
closed orbit of $Y_0$. If $\varrho$ is irrational, all other orbits
on $\Sigma_s$ are nonperiodic.
\end{proposition}
\begin{proof}
The flows have the stated form by \eqref{eq:linearizedfield}. On each regular
level $Y_0F=0$ by \eqref{eq:phasehamiltonian}, and $|Y_0|^2=|X_0|^2=\sola>0$ since $J$ is an isometry.
If the weight ratio is rational, the circle acts by
\[
      (z_1,z_2)\longmapsto(e^{\sqrt{-1}p\theta}z_1,e^{\sqrt{-1}q\theta}z_2).
\]
Coprimality gives effectivity and the stated stabilizers.
On either axis, $\Theta_t$ rotates through every angle, and
$X_0F=\sola>0$ makes $F$ strictly increasing with the radius.
By Proposition~\ref{prop:basiclevels}, a radial $X_0$-trajectory
on that axis meets every positive level. Thus its intersection with
each level is a single point, and rotating that point gives the
unique closed orbit on that axis at that level. Off the axes,
where $z_1z_2\ne0$, a nonzero period $T$ would give
$\lambda_jT\in2\pi\mathbb Z$ for both $j$ and hence a rational weight ratio.
\end{proof}

If $\varrho=q/p$ in lowest terms, the quotient of each regular level by this circle is the
weighted projective line $\mathbb P(p,q)$. It is smooth for $p=q=1$
and has one orbifold point for each weight greater than one.
If $\varrho$ is irrational, the $Y_0$-orbit is dense on the product of
the two coordinate circles through each point with $z_1 z_2\ne0$.

\section{Toric symmetry}\label{sec:toricsymmetry}

Throughout this section we assume $\Sec>0$ and use the normalization \eqref{eq:tipnormalization}.
Thus $F(o)=0$, $\Scal+\sola=1$, and $\sola=|X_0|^2$. Constant rescaling preserves the
isometry group and the ratio of the soliton weights. By
\eqref{eq:basicradiallower}, $\sola\ge a_0(s_0)>0$ on $\{F\ge s_0\}$ for
each $s_0>0$.

\begin{theorem}\label{thm:automatictoricity}
Let $(M^4,g,J,F)$ be a complete gradient K\"ahler steady soliton on a
connected complex surface with positive sectional curvature. Then $M$
admits an effective holomorphic isometric $T^2$-action that
preserves $F$ and contains the flow $\Theta_t$ of $Y_0$.
There are global Poincar\'e coordinates $z=(z_1,z_2)$ centered at the tip
$o$ with the tip weights $\lambda_1,\lambda_2$.
\begin{enumerate}
\item In these coordinates the action is
\[
 (\vartheta_1,\vartheta_2)\cdot(z_1,z_2)
 = (e^{\sqrt{-1}\vartheta_1}z_1,e^{\sqrt{-1}\vartheta_2}z_2),
 \qquad \vartheta_j\in\mathbb R/(2\pi\mathbb Z).
\]
Let $\mathfrak t$ be the Lie algebra of $T^2$ and
$\Lambda_T=\{X\in\mathfrak t:\exp(2\pi X)=1\}$ its integral lattice.
A nonzero element of $\Lambda_T$ is primitive if its flow has least
period $2\pi$. The coordinate generators $K_j=\partial_{\vartheta_j}$
form a basis of $\Lambda_T$ and satisfy
$Y_0=\lambda_1K_1+\lambda_2K_2$.
\item The action is free where $z_1z_2\ne0$. At a point of
$\{z_j=0\}\setminus\{o\}$ the stabilizer is the circle generated by $K_j$.
The tip $o$ is the unique point fixed by the full torus.
\item The coordinates satisfy the special volume identity
\eqref{eq:basicweightedvolume}, and the canonical real K\"ahler
potential is invariant under the torus.
\end{enumerate}
\end{theorem}

\subsection{Irrational weight ratio}\label{sec:irrationaltoricity}

Suppose $\varrho$ is irrational. In the global
Poincar\'e coordinates of Theorem~\ref{thm:basicbryant}, the flow
$\Theta_t$ rotates the two coordinates through angles $\lambda_1t$
and $\lambda_2t$, respectively. For a prescribed first angle $\theta_1$,
take $t_n=(\theta_1+2\pi n)/\lambda_1$, $n\in\mathbb Z$. As $n$
varies, $\lambda_2t_n$ is dense modulo $2\pi$. Every diagonal rotation
is therefore a smooth limit on compact sets of maps $\Theta_{t_n}$ preserving $g$ and
$F$. The closure of the flow is the full diagonal torus of holomorphic
isometries, acting effectively on $M$.

\subsection{Rational weight ratio}\label{sec:rationalquotient}

Suppose $\varrho=q/p$, where $1\le p\le q$ are coprime integers, and
write $(\lambda_1,\lambda_2)=\delta(p,q)$ with $\delta>0$.
Propositions~\ref{prop:basiclevels} and~\ref{prop:weightedphaseflow}
give the effective circle action on each positive level. In Poincar\'e
coordinates, each orbit of the real flow
$t\mapsto(e^{\lambda_1t}z_1,e^{\lambda_2t}z_2)$ in
$\mathbb C^2\setminus\{0\}$ meets $\Sigma_s$ once. Taking the quotient by
this weighted circle identifies $\Sigma_s/S^1$ with $\mathbb P(p,q)$.

\begin{definition}[Circle quotient and metric]\label{def:quotientmetric}
For $s>0$, let
\[
 \pi_s:\Sigma_s=\{F=s\}\longrightarrow
 B_s:=\Sigma_s/S^1\cong\mathbb P(p,q)
\]
be the quotient by the circle generated by
$\delta^{-1}Y_0$, whose flow has least period $2\pi$. Its horizontal distribution is
\[
 \mathcal H_s
   =\{U\in T\Sigma_s:g(U,Y_0)=0\}
   =\{X_0,JX_0\}^{\perp}\big|_{\Sigma_s}.
\]
The \emph{quotient metric} $g_s$ on $B_s$ is determined by
\[
 g_s(\dd\pi_s U,\dd\pi_s V)=g(U,V),
 \qquad U,V\in\mathcal H_s.
\]
At an orbit with nontrivial stabilizer, the identity holds in a local
orbifold chart. Thus $\pi_s$ is a Riemannian submersion in the
orbifold sense. The weighted complex orbits identify all $B_s$
with the \emph{fixed complex quotient} $B=\mathbb P(p,q)$,
so $g_s$ is a family of metrics on $B$.
\end{definition}

The projection along the weighted complex orbits is holomorphic.
Its differential restricts to a complex-linear isomorphism on each
horizontal plane. Hence all the metrics $g_s$ are Hermitian for the
same complex structure on $B$ and are conformal to one another.
The function $\sola$ descends to each quotient since $\Theta_t$ preserves
$g$ and $X_0$.

\begin{definition}[The weighted quotient metric]\label{def:quotientpressure}
Fix a smooth orbifold metric $k_{\rm ref}$ compatible with the complex
structure of $B$. The inverse conformal factor $\mathfrak p(s,\cdot)$
of the weighted quotient metric $\hat g_s$ is defined by
\begin{equation}\label{eq:quotientpressure}
             \hat g_s=\sola g_s=\mathfrak p(s,\cdot)^{-1}k_{\rm ref}.
\end{equation}
\end{definition}

\begin{proposition}\label{thm:rationalquotient}
Under the hypotheses of Theorem~\ref{thm:automatictoricity}, suppose
the weight ratio is rational.
\begin{enumerate}
\item The flow of $V=X_0/\sola$ identifies the quotients of all regular
levels with the fixed complex orbifold $B=\mathbb P(p,q)$.
The images of the coordinate axes have stabilizer orders $p$ and $q$ and are the
only possible cone points. The orbifold Euler characteristic is
$\chi=1/p+1/q$.
\item The reduced metrics satisfy the evolution, curvature, and
area identities \eqref{eq:Tran-quotient-evolution}
and \eqref{eq:Tran-quotient-areas}. In particular, the Gaussian
curvature $K_{\hat g_s}$ of $\hat g_s$ is positive, and
\[
  \Vol(g_s)=4\pi\chi s,\qquad
  \Vol(\hat g_s)=4\pi\chi(s-1+e^{-s}).
\]
\item The inverse conformal factor satisfies
$(\log\mathfrak p)_s=-\Scal/\sola$. As $s\to\infty$, it decreases pointwise
to a nonnegative function $\mathfrak p_\infty$, with convergence
in $C^{1,\gamma}(B,k_{\rm ref})$ for every $0<\gamma<1$.
For each $s_0>0$, $\dd_B\sqrt{\mathfrak p}$ is uniformly bounded on
$s\ge s_0$, and $\mathfrak p$ is bounded there in every
$W^{2,m}(B,k_{\rm ref})$, $1<m<\infty$. On the same end,
$K_{\hat g_s}\le C(s_0)\Scal$.
\end{enumerate}
\end{proposition}

Tran \cite[Theorem~1.1]{TranStructure} derived the
evolution equations for the circle quotient. We give a proof with
the increasing level parameter $s=F$, determine the integration
constants in the area formulas from the behavior at the tip, and
compute the curvature of the local quotient.

\begin{lemma}[Evolution of the quotient metric]\label{lem:basicquotientevolution}
In the fixed complex quotient, put $e=X_0/\sqrt{\sola}$,
$r=\Ric(e,e)$ and $b=\Scal/2-r$. Then
\begin{equation}\label{eq:Tran-quotient-evolution}
 \begin{aligned}
 \sola_s&=2r,&
 (g_s)_s&=\frac{2b}{\sola}g_s
       =(2K_{g_s}-\Delta_{g_s}\log \sola)g_s,\\
 K_{\hat g_s}&=\frac{b}{\sola^2}>0,&
 (\log\mathfrak p)_s&=-\frac{\Scal}{\sola} .
 \end{aligned}
\end{equation}
The areas and scalar mass satisfy
\begin{equation}\label{eq:Tran-quotient-areas}
 \begin{aligned}
 \Vol(g_s)&=4\pi\chi s,&
 \int_B \Scal\,\dd A_{g_s}&=4\pi\chi(1-e^{-s}),\\
 \Vol(\hat g_s)&=4\pi\chi(s-1+e^{-s}).
 \end{aligned}
\end{equation}
On a local quotient of a regular level by the flow of $Y_0$, including the
nonperiodic case, the Gaussian curvature of the horizontal metric
is $\Sec_g(U,JU)+4b^2/\sola$ for a horizontal unit vector $U$.
\end{lemma}
\begin{proof}
Along the flow of $V=X_0/\sola$, \eqref{eq:basiclevelderivatives} gives
$VF=1$, $\Scal_s=-2r$, and $\sola_s=2r$ by $\dd \Scal=-2\Ric(X_0,\cdot)$.
The restriction of $\Ric$ to the horizontal complex line is $b g$,
since $\Ric$ is $J$-invariant and its real trace is $2r+2b=\Scal$.
Let $\pi:M\setminus\{o\}\to B$ denote the projection along the
weighted complex orbits. For a fixed vector field $D$ on $B$, let
$\tilde D$ be its horizontal lift on each level. The bracket
$[V,\tilde D]$ projects to $[0,D]=0$ and annihilates $F$, since
$\tilde D F=0$ and $VF=1$. Hence $[V,\tilde D]$ is tangent to the
$Y_0$-orbit. When differentiating the inner product of two horizontal
lifts, both bracket terms therefore vanish. Restricting
\[
 \mathcal L_Vg=\frac{2}{\sola}\Ric
       +\dd(\sola^{-1})\otimes\dd F+\dd F\otimes\dd(\sola^{-1})
\]
to the horizontal plane gives $(g_s)_s=(2b/\sola)g_s$. Since
$2(r+b)=\Scal$, we obtain $(\sola g_s)_s=(\Scal/\sola)(\sola g_s)$ and
$(\log\mathfrak p)_s=-\Scal/\sola$.

To compute the curvature, work in the Poincar\'e coordinates of
Theorem~\ref{thm:basicbryant} where $z_1\ne0$. Choose a local branch
of $\log z_1$ and write
\[
 \zeta=\lambda_1^{-1}\log z_1,\qquad
 w=e^{-\lambda_2\zeta}z_2=z_2z_1^{-\varrho},\qquad \zeta=t+\sqrt{-1}\,\eta .
\]
The weighted complex flow translates $\zeta$ and fixes $w$, so
$X_0=\partial_t$ and $Y_0=\partial_\eta$. At a regular orbit $w$ is a
quotient coordinate, and at an exceptional orbit it is a coordinate on a
uniformizing chart.
Write $\phi=\phi^{\mathrm R}$. By Proposition~\ref{prop:basiccanonicalpotential},
$\phi$ is independent of $\eta$ and $\phi_t=4F$. Since $F_t=\sola>0$,
we have $\partial^2_{t t}\phi=4\sola$ and the level $F=s$ is the graph $t=t(s,w)$.
In particular, the Hermitian and complex-bilinear coefficients satisfy
\[
 g^{\mathrm H}_{\zeta\bar\zeta}=\frac14\partial^2_{t t}\phi=\sola,\qquad
 g(\partial_\zeta,\partial_{\bar\zeta})=\frac{\sola}{2},\qquad
 g^{\mathrm H}_{w\bar\zeta}=\frac12\partial^2_{w t}\phi.
\]
The horizontal lift of $\partial_w$ is obtained by subtracting its
projection onto the complex line spanned by $\partial_\zeta$. Hence,
writing $g_s=h|\dd w|^2$, we have
\[
 h=g^{\mathrm H}_{w\bar w}
   -\frac{|g^{\mathrm H}_{w\bar\zeta}|^2}{g^{\mathrm H}_{\zeta\bar\zeta}}
   =\partial^2_{w \bar w}\phi-\frac{(\partial^2_{w t}\phi)(\partial^2_{t \bar w}\phi)}{\partial^2_{t t}\phi},
 \qquad \det g^{\mathrm H}_{(\zeta,w)}=\sola h .
\]
The derivatives of $\phi$ on the right are taken in $(t,w)$ and
evaluated at $t=t(s,w)$.

To differentiate $h$ with the quotient point fixed, set
$H(s,w)=\phi(t(s,w),w)-4s\,t(s,w)$. Since $\phi_t=4s$ on this
graph, the chain rule gives $H_s=-4t$ and $H_w=\phi_w$. Differentiating
$\phi_t=4s$ in $\bar w$ at fixed $s$ gives
$t_{\bar w}=-\frac{\partial^2_{t \bar w}\phi}{\partial^2_{t t}\phi}$, so
$\partial^2_{w \bar w} H=\partial^2_{w \bar w}\phi+(\partial^2_{w t}\phi)t_{\bar w}=h$. It follows that
$h_s=-4\partial^2_{w \bar w}t=-\Delta_w t$, with
$\Delta_w=4\partial^2_{w \bar w}$.

The inverse coordinate change is $z_1=e^{\lambda_1\zeta}$,
$z_2=e^{\lambda_2\zeta}w$. Its complex Jacobian determinant is
$\lambda_1 e^{(\lambda_1+\lambda_2)\zeta}$. Its squared modulus is
$\lambda_1^2 e^t$ by \eqref{eq:weightssum}, so the determinant
transformation law and \eqref{eq:basicweightedvolume} give
\[
 \log(\sola h)=\log\det g^{\mathrm H}_{(z_1,z_2)}
                 +t+\log\lambda_1^2=t-s+\mathrm{const}.
\]
For $g_s=h|\dd w|^2$, we have $\Delta_{g_s}=h^{-1}\Delta_w$ and
$2K_{g_s}=-h^{-1}\Delta_w\log h$. Taking $\Delta_w$ at fixed $s$ yields
\[
       2K_{g_s}-\Delta_{g_s}\log \sola
       =-h^{-1}\Delta_w\log(\sola h)
       =\frac{h_s}{h}=\frac{2b}{\sola}.
\]
The curvature transformation under $\hat g_s=\sola g_s$ now gives
$K_{\hat g_s}=\sola^{-1}(K_{g_s}-\frac12\Delta_{g_s}\log \sola)=b/\sola^2>0$.
Here $b=\Ric(U,U)$ for a horizontal unit vector $U$. Interchanging
the two coordinates gives the same identities where $z_2\ne0$.

Put $A(s)=\Vol(g_s)$ and $\hat A(s)=\Vol(\hat g_s)$. In real dimension two, $(g_s)_s=(2b/\sola)g_s$ gives
$\partial_s\dd A_{g_s}=(2b/\sola)\dd A_{g_s}$. Since
$\dd A_{\hat g_s}=\sola\,\dd A_{g_s}$ and $K_{\hat g_s}=b/\sola^2$,
orbifold Gauss--Bonnet and the evolution of $\hat g_s$ give
\[
       A'=2\int_B K_{\hat g_s}\,\dd A_{\hat g_s}=4\pi\chi,
       \qquad
       \hat A'=\int_B \Scal\,\dd A_{g_s}=A-\hat A,
\]
where the last equality uses $\Scal=1-\sola$. By \eqref{eq:basictipexpansion},
after the dilation $z=\sqrt{s}\,\tilde z$ the levels converge smoothly
as radial graphs to the tip ellipsoid. On a finite collection of quotient
charts covering the ellipsoid quotient, the metrics $s^{-1}g_s$ therefore
have uniformly bounded area densities. Hence $A(s)=O(s)$
and $0\le\hat A(s)\le A(s)$ as $s\downarrow0$. Thus $A(s)=4\pi\chi s$.
Integrating $(e^s\hat A)'=4\pi\chi s e^s$ from zero gives
$\hat A(s)=4\pi\chi(s-1+e^{-s})$. The scalar mass is $\hat A'(s)$,
which proves \eqref{eq:Tran-quotient-areas}.

Finally, on a local quotient the horizontal pair $U,JU$ is
annihilated by $\dd^cF=g(Y_0,\cdot)$. Proposition~\ref{prop:basicflows} gives $\dd\dd^cF(U,JU)=2\Ric(U,U)$, so
\[
  g([U,JU],Y_0)=-\dd\dd^cF(U,JU)=-2b .
\]
As $|Y_0|^2=\sola$, the vertical part of $[U,JU]$ has squared norm
$4b^2/\sola$. The horizontal restriction of the level's second
fundamental form is $b g/\sqrt{\sola}$. The Gauss equation adds $b^2/\sola$
to $\Sec_g(U,JU)$, and O'Neill's submersion formula adds $3b^2/\sola$
to the resulting sectional curvature of the level.
\end{proof}

In a conformal coordinate $w$, the evolution of the quotient density is
\begin{equation}\label{eq:Tran-quotient-density}
             h_s=-\Delta_w\log(\sola h).
\end{equation}

\begin{lemma}\label{lem:pressureestimates}
The inverse conformal factor $\mathfrak p$ decreases pointwise to
a function $\mathfrak p_\infty\ge0$. For every $s_0>0$,
\[
 \sup_{s\ge s_0}\|\dd_B\sqrt{\mathfrak p}\|_{L^\infty(k_{\rm ref})}<\infty,
 \qquad
 \sup_{s\ge s_0}\|\mathfrak p\|_{W^{2,m}(k_{\rm ref})}<\infty
 \quad(1<m<\infty).
\]
Here $\dd_B$ is the exterior differential on $B$ at fixed $s$.
Moreover, $\mathfrak p(s,\cdot)\to\mathfrak p_\infty$ in
$C^{1,\gamma}(B,k_{\rm ref})$ for every $0<\gamma<1$, and
$0<K_{\hat g_s}\le \Scal/(2a_0^2)$ on $s\ge s_0$, where $a_0=a_0(s_0)$.
\end{lemma}
\begin{proof}
By \eqref{eq:Tran-quotient-evolution}, $(\log\mathfrak p)_s=-\Scal/\sola<0$,
so the pointwise limit exists. The curvature estimate follows from
$K_{\hat g_s}=b/\sola^2$, $0<b\le \Scal/2$, and $\sola\ge a_0$.
Set $v=\Scal/\sola$. Since $\sola=1-\Scal$, we have $\dd_Bv=\sola^{-2}\dd_B\Scal$.
On horizontal vectors, $\dd \Scal=-2\Ric(X_0,\cdot)$ gives
$|\dd_B \Scal|_{g_s}\le 2\sqrt{\sola}\,\Scal$, since $\Ric\ge0$.
Using $g_s=(\sola\mathfrak p)^{-1}k_{\rm ref}$, we obtain
\[
 \sqrt{\mathfrak p}\,|\dd_Bv|_{k_{\rm ref}}
   =\frac{|\dd_Bv|_{g_s}}{\sqrt{\sola}}
   \le\frac{2\Scal}{\sola^2}\le\frac{2}{a_0}v.
\]
Differentiating $\partial_s\sqrt{\mathfrak p}=-v\sqrt{\mathfrak p}/2$
on $B$ gives
\[
 \partial_s(\dd_B\sqrt{\mathfrak p})
 =-\frac12 v\,\dd_B\sqrt{\mathfrak p}
  -\frac12\sqrt{\mathfrak p}\,\dd_Bv.
\]
At each point of $B$, an integrating factor bounds
$|\dd_B\sqrt{\mathfrak p}|_{k_{\rm ref}}$ by the larger of its initial
value at $s_0$ and $2/a_0$.

Let $K_{\rm ref}$ and $\Delta_{\rm ref}$ be the Gaussian curvature and
Laplacian of $k_{\rm ref}$. The conformal curvature formula for
$\hat g_s=\mathfrak p^{-1}k_{\rm ref}$ gives
$K_{\hat g_s}=\mathfrak p(K_{\rm ref}+\frac12\Delta_{\rm ref}\log\mathfrak p)$.
Expanding the logarithm yields
\[
 \Delta_{\rm ref}\mathfrak p
 =4|\dd_B\sqrt{\mathfrak p}|_{k_{\rm ref}}^2
       -2K_{\rm ref}\mathfrak p+2K_{\hat g_s}.
\]
The right-hand side is uniformly bounded, since
$0<\mathfrak p(s,\cdot)\le\mathfrak p(s_0,\cdot)$.
Elliptic estimates in the fixed orbifold charts give uniform $W^{2,m}$
bounds for every $1<m<\infty$. Given $0<\gamma<1$, choose
$m>2/(1-\gamma)$ to obtain precompactness in $C^{1,\gamma}$.
Pointwise monotonicity identifies every subsequential limit with
$\mathfrak p_\infty$.
\end{proof}

\begin{proof}[Proof of Proposition~\ref{thm:rationalquotient}]
The flow of $V$ follows the real weighted orbits in Poincar\'e coordinates
and satisfies $VF=1$. It therefore gives the
identifications in Definition~\ref{def:quotientmetric}. The stabilizer
orders in Proposition~\ref{prop:weightedphaseflow} give
$\chi=2-(1-1/p)-(1-1/q)$. Lemma~\ref{lem:basicquotientevolution}
gives the evolution, curvature, and area identities.
Lemma~\ref{lem:pressureestimates} gives the convergence of the inverse
conformal factor and the stated estimates.
\end{proof}

\subsubsection{The case \texorpdfstring{$\mathfrak p_\infty\not\equiv0$}{of a limit positive somewhere}}\label{sec:nonzerosymmetry}

Let $\mathfrak p_\infty$ be the limit of the inverse conformal factor on the fixed quotient
$B$ from Proposition~\ref{thm:rationalquotient}. We use the limiting
metric on $\Omega_\infty=\{\mathfrak p_\infty>0\}$ to find a circle
of rotations on the quotient. We then lift it to $M$ and prove
that the lift acts by isometries.

\begin{theorem}
\label{thm:nonzeropressuresymmetry}\label{prop:nonzeropressureisometry}
Under the hypotheses of Proposition~\ref{thm:rationalquotient}, suppose
that $\Omega_\infty$ is nonempty.
\begin{enumerate}
\item The set $\Omega_\infty$ is the complement of two points in $B$.
With the limit metric $\mathfrak p_\infty^{-1}k_{\rm ref}$ it is a
complete flat cylinder. The cylinder rotations extend to a nontrivial
holomorphic circle action on $B$, independent of $s$.
\item In adapted global Poincar\'e coordinates, the coordinate rotation $K_2$
generates a periodic holomorphic lift of the quotient circle. The
lift commutes with $X_0$, has complex Jacobian of unit modulus, and
covers the quotient circle with finite degree. On $M$, its generator
satisfies $|K_2|\le C$ and $|K_2\phi^{\mathrm R}|\le C(1+F)$ for
a constant $C$.
\item The variation $K_2\phi^{\mathrm R}$ vanishes, so the lift is
isometric. This lift and the circle generated by $Y_0$ generate the
effective diagonal holomorphic isometric two-torus.
\end{enumerate}
\end{theorem}

\begin{lemma}\label{lem:pressureflatlimit}
The metric $\mathfrak p_\infty^{-1}k_{\rm ref}$ on $\Omega_\infty$
is a complete flat orbifold. Its underlying surface is the sphere
minus one or two points. It is isometric to the Euclidean plane, a finite
rotation quotient of the plane, or a flat cylinder.
\end{lemma}
\begin{proof}
Fix a point of $\Omega_\infty$. Integrating \eqref{eq:Tran-quotient-evolution}
between $s_0$ and $s_1$ gives
\[
 \int_{s_0}^{s_1}\frac{\Scal}{\sola}\,\dd s
 =\log\mathfrak p(s_0)-\log\mathfrak p(s_1).
\]
The right-hand side has a finite limit as $s_1\to\infty$ since $\mathfrak p_\infty>0$
at this point. The same evolution gives $\Scal_s=-\sola_s=-2r<0$.
Since $\sola\le1$, integrability implies $\Scal\to0$ pointwise, and
monotonicity gives uniform convergence on compact subsets.
Lemma~\ref{lem:pressureestimates} gives $C^{1,\gamma}$ convergence
of the weighted metrics on the same compact subsets, and their
curvature tends to zero there. In a local orbifold chart with coordinate
$w$, write the lifted metrics as $e^{2u_s}|\dd w|^2$. Their curvature
equation is $-\Delta_w u_s=K_{\hat g_s}e^{2u_s}$, with the curvature
pulled back to the chart. The right-hand side converges locally uniformly
to zero, so the limit $u_\infty$ is harmonic in distributions and hence
smooth and harmonic throughout the chart. Thus the limit metric is flat.
The zero set is nonempty, since otherwise the limiting flat metric
on the compact $B$ would contradict orbifold Gauss--Bonnet and
$\chi>0$. The uniform gradient bound on $\sqrt{\mathfrak p}$ passes
to its pointwise limit as a Lipschitz bound. Thus
$\sqrt{\mathfrak p_\infty}\le C d_{\rm ref}(\cdot,B\setminus
\Omega_\infty)$. Integrating the reciprocal distance shows that
a curve approaching the zero set has infinite length in the
limit metric. Thus every component is complete.

Since $B$ is connected, a compact open component would be all of $B$. All cone angles at singular points are at most
$\pi$, and coprimality allows at most one angle equal to $\pi$.
The classification of complete orientable flat cone surfaces
therefore leaves the three possibilities in the statement, since
the infinite pillowcase has two angles $\pi$
\cite[Proposition~4.4(b), pp.~79--80]{CHK}. Each of the remaining
components has underlying conformal type $\mathbb C$ or
$\mathbb C^\times$. The inclusion into the underlying Riemann sphere is
holomorphic and extends across each puncture. Indeed, fix an interior disk
with compact closure in the component. By injectivity, the image of a
sufficiently small punctured neighborhood of each end misses this disk.
Choose a coordinate on the target sphere whose pole lies inside the disk.
It is bounded on the complement of the disk, so the removable singularity
theorem extends the inclusion to a
holomorphic map of spheres. A regular value outside the images of
the added points has one preimage, so this map has degree one.
Each component is therefore the complement of one or two points in $B$.
Its complement is finite and cannot contain another open component.
\end{proof}

\begin{lemma}\label{lem:pressurenoplane}
The flat limit on $\Omega_\infty$ is a cylinder.
\end{lemma}
\begin{proof}
Suppose the limit is a plane or a finite rotation quotient of one.
Pass to the Euclidean orbifold cover of degree $d$, taking $d=1$ for the
plane, and choose a global flat complex coordinate $w$. Write the lifted
quotient metric as $h(s,w)|\dd w|^2$ and the weighted flat limit as
$H|\dd w|^2$. The scalar decay in the proof of Lemma~\ref{lem:pressureflatlimit}
gives $\sola=1-\Scal\to1$ locally. By \eqref{eq:Tran-quotient-evolution},
$h$ increases in $s$, and $\sola h\to H$ together with $\sola\to1$ gives
$h\to H$. In particular, $h\le H$. For any $s_i\to\infty$,
write $h_i(\xi,\tau)=h(-s_i\tau,\sqrt{s_i}\xi)$ for $\tau<0$,
and use the same convention for $\sola_i$ and $(h_s)_i$.
Set $m_i=\sola_i h_i$ and $q_i=\log(H/m_i)\ge0$.
By \eqref{eq:Tran-quotient-density},
$\Delta_\xi q_i=s_i(h_s)_i\ge0$. Since $\sola_s\ge0$ and $h_i\le H$,
we obtain
\[
 (q_i)_\tau-H^{-1}\Delta_\xi q_i
 =-(\log \sola_i)_\tau+(h_i^{-1}-H^{-1})\Delta_\xi q_i\ge0 .
\]
The function $u_i=1-e^{-q_i}=1-m_i/H$ is a bounded nonnegative
supersolution of the same heat equation, since $q\mapsto1-e^{-q}$ is
increasing and concave. Let $G(\xi)=(H/4\pi)e^{-H|\xi|^2/4}$ be
the time-one heat kernel of $H^{-1}\Delta_\xi$ on the plane.
The parabolic maximum principle compares $u_i$ with the heat evolution
of its data at $\tau=-2$. At $\tau=-1$, for every fixed $r>0$ this gives
\[
 u_i(0,-1)\ge\int_{\mathbb C}G(\xi)u_i(\xi,-2)\,\dd\xi
 \ge\frac{H}{4\pi}e^{-Hr^2/4}\int_{B_r}u_i(\xi,-2)\,\dd\xi .
\]
At $w=0$, $m(s_i,0)\to H$, where $m=\sola h$, so the left-hand side tends
to zero. Since $0\le H-h_i\le Hu_i$, it follows that
\[
 \int_{B_r}h_i(\xi,-2)\,\dd\xi\longrightarrow \pi r^2H .
\]
The lifted disk has area at most $d$ times the total quotient area.
By \eqref{eq:Tran-quotient-areas}, its rescaled area satisfies
\[
 \int_{B_r}h_i(\xi,-2)\,\dd\xi
 \le \frac d{s_i}\Vol(g_{2s_i})=8\pi d\chi .
\]
Thus $\pi r^2H\le8\pi d\chi$ for every $r>0$, a contradiction.
\end{proof}

\begin{proposition}
\label{thm:nonzeropressurecircle}
If $\mathfrak p_\infty\not\equiv0$, then $\Omega_\infty$ is a twice-punctured sphere
with a complete flat cylinder metric. The cylinder rotations extend
to a nontrivial holomorphic circle action on the original orbifold
$B$, independent of $s$.
\end{proposition}
\begin{proof}
Lemmas~\ref{lem:pressureflatlimit} and~\ref{lem:pressurenoplane}
give a smooth flat cylinder. Exponentiating a suitably normalized flat
coordinate on its universal cover identifies the cylinder with
$\mathbb C^\times$, where rotations act by
multiplication. The degree-one extension in Lemma~\ref{lem:pressureflatlimit}
fills in the two ends at $0$ and $\infty$. All orbifold singularities
lie at these punctures. In a uniformizer at a cone point, the rotations
lift to rotations modulo the finite stabilizer. The extended circle action
is independent of $s$, since it was constructed on $B$ from the limiting metric.
\end{proof}

The two fixed points of the quotient circle determine the axes of
adapted Poincar\'e coordinates in which a coordinate rotation gives the lift.

\begin{proposition}\label{prop:globalcirclelifts}
Suppose a nontrivial holomorphic circle action on $B$ fixes two points
and every cone point of $B$ is one of them.
After passing to the $p$-fold cover of its image circle,
the action lifts to a holomorphic circle action commuting with $X_0$.
In suitable global Poincar\'e coordinates the lift is rotation of $z_2$.
Its generator is $K_2$ and its complex Jacobian has unit modulus.
\end{proposition}
\begin{proof}
On the underlying Riemann sphere use the coordinate $U=z_2^p/z_1^q$.
If both weights exceed one, its two cone points are already $0$ and
$\infty$. If $p=1<q$, the unique cone point is $U=\infty$, the image of the
$z_2$-axis. Writing $U_*$ for the other fixed point, the change
\[
       (z_1,z_2)\longmapsto (z_1,z_2-U_*z_1^q)
\]
induces $U\mapsto U-U_*$ on the base. It commutes with the weighted
complex flow because $\lambda_2=q\lambda_1$. If $p=q=1$, take
two independent linear forms with kernels the two lines representing
the fixed points in $\mathbb P^1$. Using the forms as coordinates
lifts a M\"obius map sending the fixed points to $0$ and $\infty$.
This change commutes with the scalar complex flow. Both changes
have constant nonzero Jacobian, so they preserve
\eqref{eq:basicweightedvolume} up to the constant.

In the adapted coordinates the fixed points are $U=0,\infty$.
Every element of the quotient circle therefore acts by $U\mapsto cU$.
Its image is a nontrivial compact connected subgroup of
$\mathbb C^\times$, hence the full unit circle. For the flat cylinder,
the exponential coordinate of Proposition~\ref{thm:nonzeropressurecircle}
differs from $U$ by a constant factor and possibly inversion, since
both extend to coordinates on the sphere with the same two ends.
Thus multiplication by complex numbers of modulus one gives the cylinder rotations.

In these coordinates set
\[
     A_\theta(z_1,z_2)=(z_1,e^{\sqrt{-1}\theta}z_2),
     \qquad K_2=\left.\frac{\dd}{\dd\theta}\right|_{\theta=0} A_\theta .
\]
This holomorphic action has period $2\pi$, commutes with the
weighted complex flow, and has complex Jacobian $e^{\sqrt{-1}\theta}$.
On the space of weighted complex orbits it induces
$U\mapsto e^{\sqrt{-1}p\theta}U$, a $p$-fold covering of
the quotient circle. Together with the weighted circle it generates
all diagonal rotations, since their generators $(0,1)$ and $(p,q)$
span the Lie algebra of the diagonal torus.
\end{proof}

\begin{lemma}\label{lem:boundedcylinderlift}
Suppose $\Omega_\infty\ne\varnothing$ and let $K_2$ generate
the lift of the cylinder rotations in
Propositions~\ref{thm:nonzeropressurecircle} and~\ref{prop:globalcirclelifts}.
Then $|K_2|\le C$ and $|K_2\phi^{\mathrm R}|\le C(1+F)$ on $M$
for some constant $C$.
\end{lemma}
\begin{proof}
Work in the adapted Poincar\'e coordinates of
Proposition~\ref{prop:globalcirclelifts}. As in the proof of
Lemma~\ref{lem:basicquotientevolution}, write
\[
 z_1=e^{\lambda_1\zeta},\qquad z_2=e^{\lambda_2\zeta}w,\qquad
 t=\operatorname{Re}\zeta,\qquad \phi=\phi^{\mathrm R}.
\]
Then $X_0=\partial_t$, $\phi_t=4F$, and $\partial^2_{t t}\phi=4\sola$. On $F=s$,
write $t=t(s,w)$, $g_s=h|\dd w|^2$, and $k_{\rm ref}=h_0|\dd w|^2$.
The quotient calculation gives $g^{\mathrm H}_{\zeta\bar\zeta}=\sola$,
$h=g^{\mathrm H}_{w\bar w}-|g^{\mathrm H}_{w\bar\zeta}|^2/\sola$,
and $\log(\sola h)=t-s+\mathrm{const}$. Differentiating
$\phi_t(t(s,w),w)=4s$ at fixed $s$ gives
\[
 \frac{g^{\mathrm H}_{w\bar\zeta}}{\sola}
 =\frac{2\partial^2_{w t}\phi}{\partial^2_{t t}\phi}
 =-2\partial_w t(s,w)=-2\partial_w\log(\sola h).
\]
Here the two derivatives $\partial_w$ on the right
are taken at fixed $s$. We complete the square in the ambient metric
at $t=t(s,w)$ and evaluate it on $K_2$ using $\dd\zeta(K_2)=0$ and
$\dd w(K_2)=\sqrt{-1}\,w$. This gives
\[
 \begin{aligned}
 g&=\sola|\dd\zeta-2\partial_w\log(\sola h)\,\dd w|^2+h|\dd w|^2,\\
 |K_2|^2&=4\sola|w\partial_w\log(\sola h)|^2+|w|^2 h .
 \end{aligned}
\]

By Proposition~\ref{thm:nonzeropressurecircle} and the coordinate
identification in the proof of Proposition~\ref{prop:globalcirclelifts},
$U=w^p$ on the open cylinder and the limiting weighted metric
pulls back to $H|\dd w|^2/|w|^2$ for some $H>0$. Thus
$\mathfrak p_\infty=h_0|w|^2/H$ there. Fix $s_0>0$. Since
$\mathfrak p\ge\mathfrak p_\infty$ and $\sola\ge a_0$ for $s\ge s_0$,
we have $|w|^2h\le H/a_0$. The bound on
$|\dd_B\sqrt{\mathfrak p}|_{k_{\rm ref}}$ in
Lemma~\ref{lem:pressureestimates} gives
\[
 |w\partial_w\log\mathfrak p|
 \le C\,\frac{|w|\sqrt{h_0}}{\sqrt{\mathfrak p}}
 \le C\sqrt H .
\]
At each point of the open cylinder $\mathfrak p_\infty>0$.
The $C^1$ convergence in the same lemma therefore gives the same
bound for $w\partial_w\log\mathfrak p_\infty$. Since
\[
 \sola h=\frac{H}{|w|^2}\frac{\mathfrak p_\infty}{\mathfrak p},
 \qquad
 w\partial_w\log(\sola h)
 =-1+w\partial_w\log\mathfrak p_\infty-w\partial_w\log\mathfrak p,
\]
the first term in $|K_2|^2$ is uniformly bounded as well. The
bound extends across the two axes by continuity. The sublevel
$\{F\le s_0\}$ is compact, so $|K_2|\le C$ on $M$.

Finally, $[X_0,K_2]=0$ and $X_0\phi=4F$ give
$X_0(K_2\phi)=4K_2F$. Since $|\nabla F|\le1$, we have
$|K_2F|\le C$. Integrating along $V=X_0/\sola$ from the compact level
$\Sigma_{s_0}$ yields $|K_2\phi|\le C(1+F)$.
\end{proof}

To prove that the holomorphic lift is isometric, we study its
infinitesimal action on the canonical real K\"ahler potential.

\begin{definition}[Variation of the K\"ahler potential]\label{def:potentialdefect}
For a real holomorphic field $Y$ let $\mathcal B=Y\phi^{\mathrm R}$,
the infinitesimal variation of the canonical real K\"ahler potential.
\end{definition}

\begin{lemma}\label{lem:potentialdefectequation}
If a holomorphic lift $Y$ commutes with $X_0$ and its flow has complex
Jacobian of unit modulus, then the variation $\mathcal B$ satisfies
\begin{equation}\label{eq:liftdefect}
 \frac14\Delta\mathcal B+YF=0,\qquad
 X_0\mathcal B=4YF,\qquad
 \Delta_F\mathcal B=0 .
\end{equation}
If $\mathcal B$ vanishes, $Y$ is Killing.
\end{lemma}
\begin{proof}
Differentiate \eqref{eq:basicweightedvolume} after pulling it back
by the lift. The logarithmic determinant of the pulled-back
Hermitian metric has derivative
$\operatorname{tr}_{g^{\mathrm H}}\partial\bar\partial\mathcal B
=\frac14\Delta\mathcal B$, and the complex Jacobian has constant
modulus. Proposition~\ref{prop:basiccanonicalpotential} gives
$X_0\phi^{\mathrm R}=4F$, so $[X_0,Y]=0$ yields the second identity.
Together the two identities give the drift
equation. If $\mathcal B=0$, the metric variation vanishes.
\end{proof}

\begin{proposition}\label{prop:weightedcirclerigidity}
Suppose that the lift $Y$ in Lemma~\ref{lem:potentialdefectequation}
generates a $2\pi$-periodic global action and satisfies
$|Y|\le M$ and $|\mathcal B|\le C(1+F)$. Then $\mathcal B=0$ and
the lift is isometric.
\end{proposition}
\begin{proof}
Let $A_\theta$ be the flow of $Y$ and set
$m(s)=\sup_{\{F\le s\}}|\mathcal B|$. Since
$\mathcal B(A_\theta x)=\frac{\dd}{\dd \theta}\phi^{\mathrm R}(A_\theta x)$
and $A_{2\pi}$ is the identity, the average of $\mathcal B(A_\theta x)$
with respect to the circle parameter is zero. By continuity, each orbit contains a
zero of $\mathcal B$ and has length at most $L=2\pi M$.
Since $|\nabla F|\le1$, an orbit
through $\{F\le s\}$ stays in $\{F\le2s\}$ for
$s\ge\max\{1,L\}$.

By Lemma~\ref{lem:potentialdefectequation}, $\Delta_F\mathcal B=0$.
Integrating from a zero along each orbit and applying the gradient
estimate \eqref{eq:driftgradientestimate} with $r=2s$ gives
\[
 m(s)\le L\sup_{\{F\le2s\}}|\nabla\mathcal B|
       \le C s^{-1/2}m(4s).
\]
Starting with the assumed bound $m(s)=O(s)$, iterate the inequality
to obtain $m(s)=O(s^{1/2})$, $m(s)=O(1)$, and $m(s)=O(s^{-1/2})$.
Since $m$ is nondecreasing, $\mathcal B\equiv0$.
Lemma~\ref{lem:potentialdefectequation} then gives the isometry.
\end{proof}

\begin{proof}[Proof of Theorem~\ref{thm:nonzeropressuresymmetry}]
Proposition~\ref{thm:nonzeropressurecircle} gives the complete flat
cylinder and the fixed circle action on $B$.
By Proposition~\ref{prop:globalcirclelifts}, the $p$-fold cover
of this circle lifts to a periodic action commuting with $X_0=\nabla F$
and having complex Jacobian of unit modulus.
Lemma~\ref{lem:boundedcylinderlift} verifies the two bounds
in Proposition~\ref{prop:weightedcirclerigidity}. The variation $\mathcal B$ therefore
vanishes and $K_2$ is Killing. The two commuting circles have
independent generators in the adapted Poincar\'e coordinates, so they
generate the full diagonal torus.
\end{proof}

\subsubsection{The case \texorpdfstring{$\mathfrak p_\infty\equiv0$}{of vanishing limiting inverse conformal factor}}\label{sec:zeropressuresymmetry}

\begin{lemma}\label{lem:raydiameter}
If $\mathfrak p_\infty\equiv0$, then
$\operatorname{diam}(\Sigma_s,g|_{\Sigma_s})=o(s)$.
\end{lemma}
\begin{proof}
Set $h=\hat g_s$, $A=\Vol(h)$, $D=\operatorname{diam}(B,h)$, and
$P(s)=\max_B\mathfrak p(s,\cdot)$. We have
$h\ge P(s)^{-1}k_{\rm ref}$ and $P(s)\to0$ by
Lemma~\ref{lem:pressureestimates}. Choose $x,y\in B$ at distance $D$ in $h$. Their $h$-balls
of radius $D/3$ are disjoint, so one of them, say the ball about $x$,
has at most half the total $k_{\rm ref}$-area. The $h$-distance spheres
have zero $k_{\rm ref}$-area. Thus the $k_{\rm ref}$-area of $B_h(x,r)$ varies
continuously with $r$, and some $r_0\ge D/3$ gives a ball of half
the total reference area.

For $r$ sufficiently close to $r_0$, the ball $B_r=B_h(x,r)$ contains
between one third and two thirds of the reference area. The isoperimetric
inequality for the fixed metric $k_{\rm ref}$ gives
$\operatorname{Per}_{k_{\rm ref}}(B_r)\ge i_{\rm ref}>0$ whenever $B_r$
has finite perimeter. This inequality holds on the orbifold sphere
since its finitely many cone charts are bi-Lipschitz to smooth disks.
Write $V(r)=\Vol_h(B_r)$. Since $K_h>0$, orbifold Bishop--Gromov
comparison \cite[Theorem~1.4(i)]{LuOrbifold} makes $V(r)/r^2$
nonincreasing, also when $x$ is a cone point. Comparing lengths and
applying coarea, for almost every such $r$ we obtain
\[
   \frac{i_{\rm ref}}{\sqrt{P(s)}}
   \le \operatorname{Per}_h(B_r)
   \le V'(r)\le\frac{2V(r)}{r}\le\frac{2A}{r}.
\]
Letting $r\to r_0$ gives $D\le 6 A\sqrt{P(s)}/i_{\rm ref}$.
By \eqref{eq:Tran-quotient-areas}, $A=O(s)$, so
$D\le C s\sqrt{P(s)}$. On $s\ge s_0>0$, $g_s\le a_0^{-1}h$.
Paths in the regular part of $(B,g_s)$ lift horizontally with the
same length. Approximation in the cone charts gives the same
distance bound at exceptional orbits. Each fiber has length at most
$2\pi/\delta$, since $|Y_0|\le1$. Hence
$\operatorname{diam}(\Sigma_s,g|_{\Sigma_s})
\le C s\sqrt{P(s)}+2\pi/\delta=o(s)$.
\end{proof}

\begin{lemma}\label{lem:ambientray}
If $\mathfrak p_\infty\equiv0$, then as $r\to\infty$,
$(M,r^{-1}d_g,o)$ converges in the pointed Gromov--Hausdorff sense to a ray.
\end{lemma}
\begin{proof}
Choose a unit-speed minimizing ray $\gamma$ from $o$. Since $o$ minimizes
$F$, strict convexity and properness (Proposition~\ref{prop:potentialgrowth})
make $F\circ\gamma$ strictly increasing from zero to infinity.
Define $r_\gamma(s)$ by $F(\gamma(r_\gamma(s)))=s$.
For $x\in\overline B_g(o,r)$, the distance from $x$ to
$\gamma(r_\gamma(F(x)))$ is at most the diameter of the level through
that point. On $\overline B_g(o,r)$, \eqref{eq:potentialgrowthbound} gives $F\le r$. Apply
Lemma~\ref{lem:raydiameter} above a fixed level and compactness below
it to see that the distance to the ray is uniformly $o(r)$.
The maps $x\mapsto r_\gamma(F(x))$ have distance distortion $o(r)$.
Their images contain $[0,r]$ and lie in $[0,r+o(r)]$. The rescaled
spaces therefore converge to a ray.
\end{proof}

\begin{corollary}\label{cor:zeropressurescalardecay}
If $\mathfrak p_\infty\equiv0$, then $\Scal\to0$ uniformly at infinity.
\end{corollary}
\begin{proof}
Fix $0<\eps<1$. By \eqref{eq:Tran-quotient-areas}, the average of
$\Scal$ on $(B,g_t)$ is $(1-e^{-t})/t$. Choose $t$ sufficiently large
and $x_\eps\in\Sigma_t$ such that $\Scal(x_\eps)<\eps$.
Along the integral curve of $V=X_0/\sola$ through $x_\eps$,
\eqref{eq:basiclevelderivatives} gives $VF=1$ and
$V\Scal=-2\Ric(X_0,X_0)/\sola\le0$. Thus
$|V|=1/\sqrt{1-\Scal}\le1/\sqrt{1-\eps}$ along the forward curve.
For every $x\in\Sigma_s$ with $s\ge t$, we obtain
\[
 d_g(o,x)\le d_g(o,x_\eps)+\frac{s-t}{\sqrt{1-\eps}}
          +\operatorname{diam}(\Sigma_s,g|_{\Sigma_s}).
\]
Convexity of $F$ along a minimizing geodesic from $o$ to $x$ gives
$s=F(x)-F(o)\le d_g(o,x)|\nabla F(x)|$. By
Lemma~\ref{lem:raydiameter},
$\liminf_{s\to\infty}\min_{\Sigma_s}|\nabla F|\ge\sqrt{1-\eps}$.
Since $\Scal=1-|\nabla F|^2$ and $F$ is proper, letting $\eps\downarrow0$
proves the assertion.
\end{proof}

\begin{proposition}\label{thm:zeropressuretoricity}
Under the hypotheses of Theorem~\ref{thm:automatictoricity}, if the
weight ratio is rational and $\mathfrak p_\infty\equiv0$, the circle generated by
$Y_0$ is contained in an effective holomorphic isometric two-torus.
The torus acts diagonally in global Poincar\'e coordinates.
\end{proposition}
\begin{proof}
The soliton is complete and nonflat. Propositions~\ref{prop:basictip}
and~\ref{prop:potentialgrowth} give simple connectivity and properness of
$F$, and Corollary~\ref{cor:zeropressurescalardecay} gives uniform decay
of $\Scal$ at infinity. The periodic flow gives the quotient of
Proposition~\ref{thm:rationalquotient}\textup{(1)}, with
$\chi(B)=1/p+1/q>0$. Tran's level parameter is $t=-f=s$.
By Tran's asymptotic base theorem
\cite[Theorem~1.3(i)]{TranStructure}, the quotient $B$ carries a
shrinking soliton $(g_B,F_B)$. Let $\Phi^Y_t$ denote the flow of
$Y=-\nabla^{g_B}F_B$. Fix the identification of $B$ given by
\cite[Proposition~6.10]{TranStructure}. By the area law
\eqref{eq:Tran-quotient-areas} and \cite[(7.1)]{TranStructure}, we have
\[
 (\Phi^Y_{-\log s})^*(s^{-1}g_s)
    =g_B+O(s^{-1})\quad\text{in }C^1(g_B).
\]
The quotient has at most two cone points, so $g_B$ admits an isometric
circle of holomorphic rotations whose two fixed points include all
cone points \cite[Lemma~B.1]{TranStructure}.
By Proposition~\ref{prop:globalcirclelifts}, the $p$-fold
cover of this circle lifts to a compact connected group of holomorphic
transformations commuting with $X_0$ and having complex Jacobian of
unit modulus. Its image on $B$ preserves $g_B$ under the fixed
identification above. Hence Tran's estimate
\cite[Lemma~7.2]{TranStructure} applied to the generator $K_2$ gives
$\sup_{\Sigma_s}|K_2F|\le C/s$ for large $s$.

For $\mathcal B=K_2\phi^{\mathrm R}$, Lemma~\ref{lem:potentialdefectequation}
gives $\Delta_F\mathcal B=0$ and $X_0\mathcal B=4K_2F$.
Along $V=X_0/\sola$ the latter identity yields $|V\mathcal B|\le C/s$,
since $\sola\ge a_0>0$ on the end. Integrating from a fixed compact level
gives $|\mathcal B|\le C\log(2+F)$, as in Step~3 of the proof of
\cite[Theorem~7.1]{TranStructure}. By \eqref{eq:driftgradientestimate},
\[
 \sup_{\{F\le r\}}|\nabla\mathcal B|^2
 \le \frac{C}{r}\log^2(2+2r)\longrightarrow0 .
\]
Thus $\mathcal B$ is constant. The lift fixes $o$, so $\mathcal B(o)=0$.
Hence $K_2$ is Killing by Lemma~\ref{lem:potentialdefectequation}.
Together with the soliton circle its flow generates the full diagonal
torus in the adapted coordinates.
\end{proof}

\begin{proof}[Proof of Theorem~\ref{thm:automatictoricity}]
For an irrational weight ratio, the diagonal torus is the closure
of the flow of $Y_0$ by Subsection~\ref{sec:irrationaltoricity}. For a
rational ratio, Proposition~\ref{thm:rationalquotient} gives the limiting
inverse conformal factor $\mathfrak p_\infty$.
If $\mathfrak p_\infty\not\equiv0$, apply Theorem~\ref{thm:nonzeropressuresymmetry}.
If $\mathfrak p_\infty\equiv0$, apply Proposition~\ref{thm:zeropressuretoricity}. In each case
the torus acts by diagonal rotations in global Poincar\'e coordinates
with the given weights.
The formula \eqref{eq:basicexplicitflows} gives
$Y_0=\lambda_1K_1+\lambda_2K_2$, and the coordinate rotations have
the stated stabilizers. The torus fixes $o$ and commutes with $X_0$.
As an isometric action, it preserves $\dd F=g(X_0,\cdot)$ and hence $F$.
The coordinates satisfy \eqref{eq:basicweightedvolume}, and
Proposition~\ref{prop:basiccanonicalpotential} gives invariance of
the canonical real K\"ahler potential.
\end{proof}

\section{Asymptotic cones of toric solitons}\label{sec:toric}
Let $(M^4,g,J,F)$ be a complete gradient K\"ahler steady soliton on a
connected complex surface with positive sectional curvature. By Theorem~\ref{thm:automatictoricity},
there are global Poincar\'e coordinates in which the holomorphic isometric
$T^2$-action is diagonal. We write $K_j=\partial_{\vartheta_j}$ for the
coordinate generators. Under the normalization \eqref{eq:tipnormalization},
\eqref{eq:basicsteadynormalization} and \eqref{eq:weightssum} give
\[
            c=\Scal+|X_0|^2=1,\qquad 2(\lambda_1+\lambda_2)=1 .
\]

\subsection{The moment map and the symplectic potential}\label{sec:globalmoments}
On the free locus $M^\circ=\{z_1z_2\ne0\}$ write
$z_j=\exp(y_j+\sqrt{-1}\,\vartheta_j)$. Set
$\Phi=\phi^{\mathrm R}/4$, where $\phi^{\mathrm R}$ is the canonical
torus-invariant potential of Proposition~\ref{prop:basiccanonicalpotential}.
Then $\omega=\dd\dd^c\Phi$. Put $x_j=\partial_{y_j}\Phi$. Since
$J\partial_{y_j}=K_j$ and $\dd^c\Phi=-\dd\Phi\circ J$, we have
\[
 \dd^c\Phi=\sum_{j=1}^2 x_j\,\dd\vartheta_j,\qquad
 \omega=\sum_{j=1}^2\dd x_j\wedge\dd\vartheta_j,\qquad
 \iota_{K_j}\omega=-\dd x_j .
\]
The identity $x_j=\dd^c\Phi(K_j)$ defines a smooth extension to $M$.
Both generators vanish at $o$, so $\mu=(x_1,x_2)$ is the moment map
normalized by $\mu(o)=0$.

\begin{lemma}\label{lem:globalmomentquadrant}
The image of $\mu$ is the closed first quadrant
$Q=\mathbb R_{\ge0}^2$. On the free orbit space, the map
$y\mapsto\DD_y\Phi$ is a diffeomorphism from $\mathbb R^2$ onto
$Q^\circ=(0,\infty)^2$.
\end{lemma}
\begin{proof}
Pairing the moment identity with $\partial_{y_k}$ gives
\[
        \partial_{y_k}x_j=\omega(\partial_{y_k},K_j)=g(K_k,K_j).
\]
In particular $\DD_y^2\Phi$ is positive definite on $M^\circ$.
Along $z_j=0$ the circle generated by $K_j$ fixes every point,
so $x_j=0$ there. For $z_j\ne0$, fixing the other complex coordinate
and increasing $y_j$ from $-\infty$ gives $x_j>0$, since
$\partial_{y_j}x_j=|K_j|^2>0$. This identity also holds on the
other axis by continuity. Thus $\mu(M)\subset Q$ and
$\mu^{-1}(Q^\circ)=M^\circ$.

Write $\lambda=(\lambda_1,\lambda_2)^T$. By \eqref{eq:linearizedfield},
$X_0=\sum_j\lambda_j\partial_{y_j}$. Proposition~\ref{prop:basiccanonicalpotential}
gives $X_0\phi^{\mathrm R}=4F$, hence
\begin{equation}\label{eq:momentpotential}
          F=X_0\Phi=\lambda_1x_1+\lambda_2x_2
             =\langle\lambda,\mu\rangle .
\end{equation}
This holds on all of $M$ by continuity. The inverse image of any
compact set under $\mu$ is closed and lies in a sublevel of $F$, which
is compact by Proposition~\ref{prop:potentialgrowth}. Hence $\mu$ is proper
and $\mu(M)$ is closed. Its intersection with $Q^\circ$ is nonempty and
open by the positive Hessian. It is also closed in the connected set
$Q^\circ$, so it equals $Q^\circ$. Taking the closure gives $\mu(M)=Q$. Strict convexity makes $\DD_y\Phi$ injective, so
the local diffeomorphism on the free orbit space is global.
\end{proof}

We use Apostolov's action--angle and Legendre conventions
\cite[Chapter~2, \S\S2 and~4]{ApostolovToric}. On $Q^\circ$ let
$y=y(x)$ be the inverse from Lemma~\ref{lem:globalmomentquadrant}. The \emph{symplectic potential}
and its Hessian satisfy
\begin{equation}\label{eq:toricduality}
 U(x)=x\cdot y-\Phi(y),\qquad \DD_xU=y,\qquad
 G=\DD_x^2U,\qquad H=G^{-1}=\DD_y^2\Phi .
\end{equation}
Indeed $\dd U=y\cdot\dd x$, and the Hessians are the Jacobians of the
inverse coordinate maps. In particular, $H_{ij}=g(K_i,K_j)$. The torus
orbits are Lagrangian on $M^\circ$, so their $J$-images are orthogonal
to them. Since $\dd x=H\,\dd y$, the metric in action--angle coordinates
is
\begin{equation}\label{eq:actionanglemetric}
 g=\sum_{i,j=1}^2 G_{ij}\,\dd x_i\,\dd x_j
    +\sum_{i,j=1}^2 H_{ij}\,\dd\vartheta_i\,\dd\vartheta_j .
\end{equation}
Thus $G$ is the metric matrix on the free orbit space, and $H$ is the
Gram matrix of $K_1,K_2$. Write $B=M/T^2$ for
the orbit space with its quotient length metric and $\pi:M\to B$ for
the projection. On the axis $z_j=0$, the other moment $x_i$ increases
strictly with $|z_i|$. Together with Lemma~\ref{lem:globalmomentquadrant}
this shows that $\mu$ induces a proper continuous bijection $B\to Q$,
hence a homeomorphism. We compare symplectic potentials up to the
addition of an affine function of $x$.

The relative interior of the facet $x_j=0$ corresponds to
$\{z_j=0\}\setminus\{o\}$. The stabilizer is the circle generated by
$K_j$. In the basis $(K_1,K_2)$ of $\Lambda_T$, the primitive inward
normal to the facet is $e_j$. To determine the behavior of
$U$ there, put $r_j=|z_j|^2$. Smooth torus invariance gives
$\Phi=\Phi(r_1,r_2)$ locally, smooth up to the axes, and
\[
             x_j=2r_j\partial_{r_j}\Phi=r_j b_j.
\]
At $r_j=0$, the coefficient $b_j=2\partial_{r_j}\Phi$ is positive by
positivity of the metric in the complex normal line. On the open facet
$x_j=0$ the other moment satisfies $\partial_{r_i}x_i=|K_i|^2/(2r_i)>0$
for $i\ne j$. Thus
$r\mapsto x$ is locally invertible at a facet, and at the corner its
Jacobian is diagonal with positive entries $b_j(o)$. It follows that
\[
      \partial_{x_j}U=\log|z_j|
          =\frac12\log x_j-\frac12\log b_j(r(x)).
\]
Consequently the differential of $U-\frac12 x_j\log x_j$ extends smoothly
in the moment variables at an interior point of that facet. At the
corner the same holds after subtracting both terms. Integrating gives
the \emph{Guillemin boundary form} near each boundary point,
\begin{equation}\label{eq:primitiveboundary}
          U(x)=\frac12\sum_{j\in I}x_j\log x_j+\psi(x),
\end{equation}
where $I$ indexes the facets through the point and $\psi$ is smooth up
to those facets. For the corresponding formula on a compact toric manifold,
see \cite[(2.8) and Theorem~2.8]{AbreuToric}.

\begin{definition}[Normal disk coordinates and the marked quadrant]
\label{def:primitivefacetcoords}\label{def:interiormomentcone}
At the facet $x_j=0$ we use the real and imaginary parts of
$\zeta_j=\sqrt{2x_j}\,e^{\sqrt{-1}\,\vartheta_j}=\sqrt{2b_j}\,z_j$ as \emph{normal disk coordinates}, together with the surviving moment and angle.
At the corner we use both normal disks. A \emph{closed interior moment cone}
is a closed dilation-invariant subset of $Q$ on which
$x_j\ge\epsilon(x_1+x_2)$ for $j=1,2$ and some $\epsilon>0$.
For the positive weights in this section,
$\lambda_1(x_1+x_2)\le F\le\lambda_2(x_1+x_2)$, so we may equivalently
require $x_j\ge\epsilon F$ after adjusting $\epsilon$.

For a positive-definite symmetric matrix $P$, the \emph{marked quadrant}
is $Q$ with constant metric $P^{-1}$ and the two facets labelled by
their stabilizer circles. Its aperture $\beta(P)\in(0,\pi)$ is the angle
between the coordinate rays, so
\[
       \cos\beta(P)=\frac{(P^{-1})_{12}}
        {\sqrt{(P^{-1})_{11}(P^{-1})_{22}}}
       =-\frac{P_{12}}{\sqrt{P_{11}P_{22}}}.
\]
We say that $P$ is compatible with the labelled weights $\lambda$ if
$P\lambda=2\boldsymbol{e}$.
\end{definition}

\begin{theorem}\label{thm:toricends}
The asymptotic cone exists and is either a ray or a flat sector of
aperture $0<\beta\le\pi/2$. In the sector case the following hold.
\begin{enumerate}
\item Along every gradient trajectory in the free locus, $H$ converges
to the same positive-definite matrix $P$. In the basis $(K_1,K_2)$,
\[
                  H\le P,\qquad P\lambda=2\boldsymbol{e} .
\]
The soliton and its quotient by $T^2$ have the same asymptotic cone,
the marked quadrant with metric $P^{-1}$ and aperture $\beta(P)$.
Each labelled facet converges under pointed rescaling to the
corresponding boundary ray.
\item On every closed interior moment cone, $G$ converges exponentially
to $P^{-1}$. For each $\epsilon>0$ there are constants
$C_\epsilon,\kappa_\epsilon,s_\epsilon>0$ such that
\[
  |G-P^{-1}|\le C_\epsilon e^{-\kappa_\epsilon F}
       \quad\text{if }F\ge s_\epsilon\text{ and }x_j\ge\epsilon F
       \text{ for }j=1,2 .
\]
\end{enumerate}
\end{theorem}

\subsection{The geometry of the level sets}\label{sec:toricradial}
In the moment quadrant, the quotient of $\{F=s\}$ by $T^2$ is the interval
\[
 I_s=\{(x_1,x_2)\in\mathbb R_{\ge0}^2:
                 \lambda_1x_1+\lambda_2x_2=s\},\qquad s>0 .
\]
Restricting the quotient metric to the tangent direction of $I_s$ gives
its line element. We use $x_1$ as the coordinate along $I_s$, increasing
from $0$ to $s/\lambda_1$.

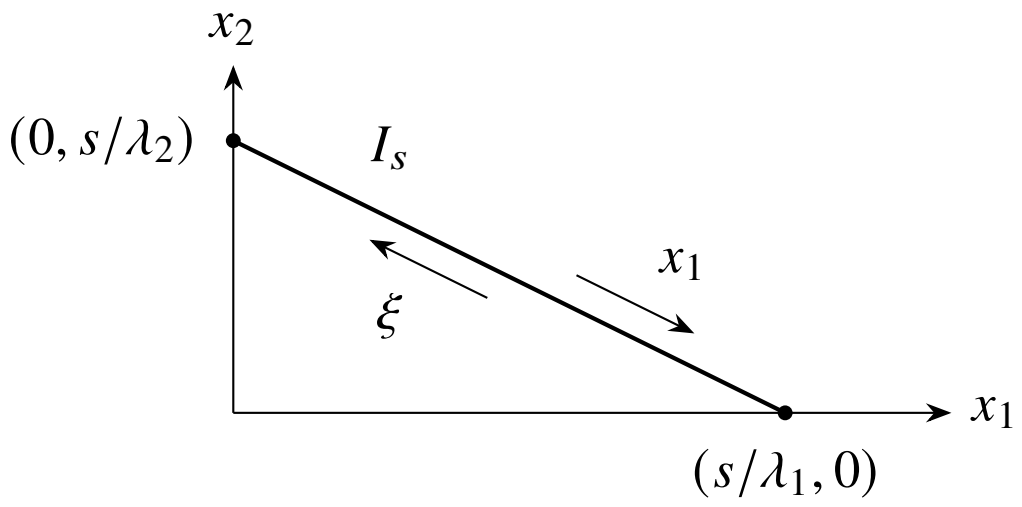
\begin{figure}[htb]
\centering
\begin{tikzpicture}[x=1cm,y=1cm,>=Stealth,font=\small]
  \draw[->] (0,0) -- (4.75,0) node[right] {$x_1$};
  \draw[->] (0,0) -- (0,2.30) node[above] {$x_2$};
  \coordinate (A) at (0,1.80);
  \coordinate (B) at (3.65,0);
  \draw[thick] (A) -- (B) node[pos=.20,above right=1pt] {$I_s$};
  \draw[->] (2.27,.91) -- (3.05,.525)
    node[midway,above right=1pt] {$x_1$};
  \draw[->] (1.68,.76) -- (.90,1.145)
    node[midway,below left=1pt] {$\xi$};
  \fill (A) circle (1.4pt) node[left=3pt] {$(0,s/\lambda_2)$};
  \fill (B) circle (1.4pt) node[below=3pt] {$(s/\lambda_1,0)$};
\end{tikzpicture}
\caption{The arrows along $I_s$ indicate increasing $x_1$ and increasing $\xi$.}
\label{fig:momentinterval}
\end{figure}

On the free locus use the holomorphic coordinates of
Lemma~\ref{lem:basicquotientevolution}. For a local branch of $\log z_1$, write
\[
 \zeta=\lambda_1^{-1}\log z_1=t+\sqrt{-1}\,\eta,\qquad
 z_2=e^{\lambda_2\zeta}w,\qquad w=e^{\xi+\sqrt{-1}\,\theta}.
\]
Then $X_0=\partial_t$, $Y_0=\partial_\eta$, and $F_t=\sola=1-\Scal$.
The field $V=X_0/\sola$ increases $s=F$ at unit speed and fixes $w$.
\phantomsection\label{eq:transverseweight}The coordinate $\xi=y_2-\varrho y_1$ is
globally defined on the free torus quotient, and
$\theta=\vartheta_2-\varrho\vartheta_1$ is a local angle. Each line of
constant $\xi$ in the $y$-plane is a gradient trajectory. By
Proposition~\ref{prop:basiclevels}, it approaches the tip as $t\to-\infty$
and escapes every compact set as $t\to\infty$. Properness of $F$ and
$F_t>0$ give global coordinates $(s,\xi)\in(0,\infty)\times\mathbb R$ on
$M^\circ/T^2$.
On a fixed level, $\xi$ increases from the $x_1$-axis to the
$x_2$-axis, as in Figure~\ref{fig:momentinterval}.
By \eqref{eq:basicradiallower}, $\sola$ has a positive lower bound on
each superlevel $\{F\ge s_0\}$ with $s_0>0$.

\begin{definition}[Radial density]\label{def:auxiliaryradialsurface}
Write $g_s=h(s,w)|\dd w|^2$ for the metric on the local surface
quotient of $\{F=s\}$ by $Y_0$. Torus invariance makes $h$ a function
of $s$ and $|w|$. Since $\dd\xi$ annihilates $X_0$ and $Y_0$, and
$|\dd w|^2=|w|^2(\dd\xi^2+\dd\theta^2)$, the radial density is
\[
 \mathcal H(s,\xi)=|\dd\xi|_g^{-2}=|w|^2 h(s,w),\qquad
 f=\log(\sola\mathcal H).
\]
Give the auxiliary cylinder $\mathbb R\times S^1$ the metric
$\mathcal H(s,\xi)(\dd\xi^2+\dd\theta^2)$ with angular period $2\pi$.
We write $\bar{\mathcal H}(s)=\sup_{\xi\in\mathbb R}\mathcal H(s,\xi)$ for the
maximum radial density at level $s$.
\end{definition}

\begin{samepage}
\begin{definition}[Meridian data]\label{def:meridiandata}
The meridian coefficient $\merq$ determines length on the interior of $I_s$ by
\[
                   g_{I_s}=\frac{\dd x_1^2}{\merq(s,x_1)} .
\]
Put $\widetilde U(s,x_1)=U(x_1,(s-\lambda_1x_1)/\lambda_2)$.
At fixed $s$, the tangent vector $E=(1,-\lambda_1/\lambda_2)$
has $\dd x_1(E)=1$. Since the orbit-space metric is
$G=\DD_x^2U$ and the coordinate change is linear,
\[
               \merq^{-1}=G(E,E)=\partial^2_{x_1 x_1}\widetilde U .
\]

Along a gradient trajectory parametrized by $s$, let $\sheld$ denote
the rate of change of $x_1$. Since $VF=1$, $V\xi=0$, and $J\nabla x_1=K_1$,
we have
\[
 \sheld:=\left.\frac{\partial x_1}{\partial s}\right|_\xi
   = Vx_1=\frac{g(X_0,\nabla x_1)}{\sola}=\frac{g(Y_0,K_1)}{\sola}.
\]
\end{definition}
\end{samepage}

Differentiating $\merq(s,x_1(s,\xi))$ along the trajectory gives
\[
 \left.\frac{\partial}{\partial s}\right|_\xi \merq(s,x_1(s,\xi))
 =\left.\frac{\partial \merq}{\partial s}\right|_{x_1}
   +\sheld\,\frac{\partial \merq}{\partial x_1}.
\]
Thus on torus-invariant functions $V=\partial_s|_\xi
=\partial_s|_{x_1}+\sheld\,\partial_{x_1}$.

\begin{lemma}\label{lem:radialidentities}
On the interior of each $I_s$, $s>0$, the meridian data satisfy the
following identities and boundary conditions.
\begin{enumerate}[label=(\arabic*),ref=\arabic*]
\item\label{item:radialgram} \emph{Gram matrix.}
In the basis $(Y_0,K_1)$ of the torus Lie algebra, the Gram matrix and its inverse are
\[
 \begin{pmatrix}
  \sola&\sola\sheld\\
  \sola\sheld&\merq+\sola\sheld^2
 \end{pmatrix},
 \qquad
 \DD^2_{(s,x_1)}\widetilde U
 =\begin{pmatrix}
  \displaystyle\frac{1}{\sola}+\frac{\sheld^2}{\merq}
    &\displaystyle-\frac{\sheld}{\merq}\\[2mm]
  \displaystyle-\frac{\sheld}{\merq}&\displaystyle\frac{1}{\merq}
 \end{pmatrix}.
\]
In particular, $\merq=|K_1-\sheld Y_0|^2$ and $\det H=\sola\merq/\lambda_2^2$.

\item\label{item:radialcoordinates} \emph{Coordinate change and auxiliary area.}
At fixed $s$ we have
\[
 \merq=\varrho^2\mathcal H,\qquad
 \partial_\xi x_1=-\varrho\mathcal H=-\merq/\varrho,\qquad
 \partial_\xi x_2=\mathcal H,\qquad
 2\pi\int_{\mathbb R}\mathcal H(s,\xi)\,\dd\xi
     =\frac{2\pi s}{\lambda_2}.
\]

\item\label{item:radialevolution} \emph{Evolution at fixed $\xi$.}
At fixed $\xi$ we have
\[
  \mathcal H_s=-\partial^2_{\xi \xi} f>0,\qquad f_s=\Scal/\sola,\qquad
  \partial_s g(L_i,L_j)=\frac{2}{\sola}\Ric(L_i,L_j)
\]
for any fixed torus generators $L_i,L_j$. In particular, $\partial_s\log\det H=\Scal/\sola$.

\item\label{item:meridianequations} \emph{Meridian equations.}
In the coordinates $(s,x_1)$,
\begin{equation}\label{eq:meridianidentities}
 \begin{aligned}
  \log(\sola\merq)&=\widetilde U_s+2\widetilde U_{x_1}-s+C,\\
  \merq_s&=-2\merq_{x_1}-\merq^2\partial^2_{x_1 x_1}\log(\sola\merq),\\
  \sheld&=2-\merq\partial_{x_1}\log(\sola\merq).
 \end{aligned}
\end{equation}
Here $\merq_s$ is taken at fixed $x_1$.

\item\label{item:radialendpoints} \emph{Endpoint slopes and concavity.}
The function $\merq(s,\cdot)$ extends smoothly to $I_s$. It vanishes
at both endpoints and satisfies
\[
 \merq_{x_1}(s,0)=2,\qquad
 \merq_{x_1}(s,s/\lambda_1)=-2\varrho,\qquad
 \partial^2_{x_1 x_1} \merq=-2K_{g_s}\le0.
\]
\end{enumerate}
\end{lemma}
\begin{proof}
\emph{(\ref{item:radialgram})}
The vector $\nabla x_1-\sheld X_0$ is tangent to $F=s$, since
$g(\nabla x_1,X_0)=\sola\sheld$ and $|X_0|^2=\sola$. Both gradients
$\nabla x_1$ and $X_0=\nabla F$ are orthogonal to the torus
orbits. For every vector $W$ tangent to $F=s$ we have
$g(\nabla x_1-\sheld X_0,W)=\dd x_1(W)$. Thus $\nabla x_1-\sheld X_0$ lifts
the gradient of $x_1$ on $I_s$. Its squared norm is $\merq$ by
$g_{I_s}=\merq^{-1}\dd x_1^2$. Applying $J$ gives
$\merq=|K_1-\sheld Y_0|^2$. Since $g(Y_0,K_1)=\sola\sheld$, the orthogonal
decomposition $K_1=(K_1-\sheld Y_0)+\sheld Y_0$ gives the stated Gram matrix.

The linear change $x\mapsto(s,x_1)$ has matrix
$D=\left(\begin{smallmatrix}\lambda_1&\lambda_2\\1&0\end{smallmatrix}\right)$.
Its rows give the generators $Y_0=\lambda_1K_1+\lambda_2K_2$ and
$K_1$, so their Gram matrix is $DHD^T$. Its inverse is
$(D^{-1})^T G D^{-1}=\DD^2_{(s,x_1)}\widetilde U$
by the chain rule. Inverting the displayed two-by-two matrix gives
the entries in (\ref{item:radialgram}). Taking determinants gives
$\sola\merq=(\det D)^2\det H=\lambda_2^2\det H$.

\emph{(\ref{item:radialcoordinates})}
On the local surface quotient of $F=s$ by $Y_0$ we have
$g_s=\mathcal H(\dd\xi^2+\dd\theta^2)$. The projection to $I_s$ forgets the
local angle $\theta$. Since
$\theta=\vartheta_2-\varrho\vartheta_1$ and $K_j\xi=0$, the projections
of $K_1,K_2$ to the surface are $-\varrho\partial_\theta$ and
$\partial_\theta$, respectively. The lift of $-\varrho\partial_\theta$
orthogonal to $Y_0$ is $K_1-\sheld Y_0$, giving $\merq=\varrho^2\mathcal H$.
The restriction of $\omega$ to the level descends to
$\mathcal H\,\dd\xi\wedge\dd\theta$, the area form in the complex
coordinate $\xi+\sqrt{-1}\,\theta$. Contracting this form with the
two projected generators and using $\iota_{K_j}\omega=-\dd x_j$
gives $\partial_\xi x_1=-\varrho\mathcal H$ and
$\partial_\xi x_2=\mathcal H$. The interior of $I_s$ is parametrized
by $-\infty<\xi<\infty$, and $x_2$ increases from $0$ to
$s/\lambda_2$. Integrating $\dd x_2=\mathcal H\,\dd\xi$ gives
the auxiliary area in (\ref{item:radialcoordinates}).

\emph{(\ref{item:radialevolution})}
For torus-invariant functions differentiation at fixed $\xi$ agrees
with transport by $V$ at fixed $w$. The calculation in the proof of
Lemma~\ref{lem:basicquotientevolution} uses a local quotient chart,
so it applies here for rational and irrational $\varrho$. In particular,
\eqref{eq:Tran-quotient-density} gives $h_s=-\Delta_w\log(\sola h)$.
For a radial function $|w|^2\Delta_w=\partial^2_{\xi \xi}$. Since
$f=\log(\sola h)+2\xi$, we obtain
$\mathcal H_s=|w|^2h_s=-\partial^2_{\xi \xi} f$. The same local calculation
gives $h_s/h=2b/\sola>0$ and $(\sola h)_s/(\sola h)=\Scal/\sola$, so
$\mathcal H_s>0$ and $f_s=\Scal/\sola$.

Every torus generator preserves $F$, $g$, and hence $X_0$ and $\sola$.
It therefore commutes with $V=X_0/\sola$ and is tangent to the level.
It follows that $\partial_s g(L_i,L_j)=(\mathcal L_Vg)(L_i,L_j)$.
In the identity
\[
 \mathcal L_V g=\frac{2}{\sola}\Ric+
       \dd(\sola^{-1})\otimes\dd F+\dd F\otimes\dd(\sola^{-1}),
\]
the last two terms vanish on $L_i,L_j$. This yields the asserted
variation. Also $\partial_s\log\det H=f_s=\Scal/\sola$ at fixed $\xi$
by (\ref{item:radialgram}) and (\ref{item:radialcoordinates}).

\emph{(\ref{item:meridianequations})}
Write $Z_j=y_j+\sqrt{-1}\,\vartheta_j$, so $z_j=e^{Z_j}$. The
Hermitian matrix in the $Z$-coordinates is
\[
  (g^{\mathrm H}_{Z_i\overline Z_j})
   =\big(\partial^2_{Z_i \overline Z_j}(4\Phi)\big)
   =\DD_y^2\Phi=H.
\]
The complex Jacobian of $Z\mapsto z$ is diagonal with entries $z_j$,
so its determinant has squared modulus $e^{2(y_1+y_2)}$.
Thus \eqref{eq:basicweightedvolume} in these coordinates reads
$\log\det H=2(y_1+y_2)-s+C_0$.
By Legendre duality, $y_j=U_{x_j}$. In the coordinates $(s,x_1)$,
the chain rule gives
\[
 y_1=\lambda_1\widetilde U_s+\widetilde U_{x_1},\qquad
 y_2=\lambda_2\widetilde U_s.
\]
Since $2(\lambda_1+\lambda_2)=1$ and $\sola\merq=\lambda_2^2\det H$,
this gives the first identity of \eqref{eq:meridianidentities}.
Differentiate it in $x_1$ at fixed $s$. The inverse matrix in
(\ref{item:radialgram}) gives
\[
 \partial_{x_1}\log(\sola\merq)
   =\partial^2_{s x_1} \widetilde U+2\partial^2_{x_1 x_1} \widetilde U
   =\frac{2-\sheld}{\merq}.
\]
Differentiating once more and interchanging the derivatives gives
\[
 \partial^2_{x_1 x_1}\log(\sola\merq)
   =\partial_s(1/\merq)+2\partial_{x_1}(1/\merq)
   =-\frac{\merq_s+2\merq_{x_1}}{\merq^2},
\]
where $\partial_s$ holds $x_1$ fixed. These are the two remaining
identities in \eqref{eq:meridianidentities}.

\emph{(\ref{item:radialendpoints})}
At the left endpoint the facet term in \eqref{eq:primitiveboundary}
gives $\partial^2_{x_1 x_1} \widetilde U=1/(2x_1)$ plus a smooth function.
At the right endpoint $x_2=(s/\lambda_1-x_1)/\varrho$, so the second
$x_1$-derivative of $\frac12 x_2\log x_2$ is
$1/(2\varrho^2x_2)=1/[2\varrho(s/\lambda_1-x_1)]$. Taking reciprocals shows
that $\merq$ extends smoothly to both endpoints and gives
\[
 \merq=2x_1+O(x_1^2),\qquad
 \merq=2\varrho(s/\lambda_1-x_1)+O((s/\lambda_1-x_1)^2),
\]
respectively. These expansions give the asserted slopes.

By (\ref{item:radialcoordinates}) the reduced surface metric is
$\merq^{-1}\dd x_1^2+(\merq/\varrho^2)\dd\theta^2$. In meridian arclength
$\dd\sigma=\merq^{-1/2}\dd x_1$, it is
$\dd\sigma^2+r(\sigma)^2\dd\theta^2$ with $r=\sqrt{\merq}/\varrho$.
Thus $r'=\merq_{x_1}/(2\varrho)$ and $r''=\sqrt{\merq}\,\partial^2_{x_1 x_1} \merq/(2\varrho)$, giving
$K_{g_s}=-r''/r=-\partial^2_{x_1 x_1} \merq/2$. By the local curvature formula
of Lemma~\ref{lem:basicquotientevolution}, this is
$\Sec_g(W,JW)+4b^2/\sola\ge0$ for a horizontal unit vector $W$.
It follows that $\partial^2_{x_1 x_1} \merq\le0$.
\end{proof}

\begin{lemma}[Scalar mass on a moment level]\label{lem:allweightmass}
For every positive weight ratio and every $s>0$,
\[
 \int_0^{s/\lambda_1} \Scal(s,x_1)\,\dd x_1
       =\frac{1-e^{-s}}{\lambda_1}.
\]
\end{lemma}
\begin{proof}
Put $m(s)=\int_0^{s/\lambda_1}\Scal(s,x_1)\,\dd x_1$.
Since $G$ and $H$ are inverse matrices, the volume form in the
action--angle coordinates \eqref{eq:actionanglemetric} has density
one. The change from $(x_1,x_2)$ to $(s,x_1)$ has inverse Jacobian
of absolute value $1/\lambda_2$ by \eqref{eq:momentpotential}.
Both angles have period $2\pi$, and the axes have zero volume. Thus
for any smooth invariant $h$ the coarea formula gives
\[
 \int_{\Sigma_s}\frac{h}{|\nabla F|}\,\dd A
 =c_0\int_0^{s/\lambda_1}h(s,x_1)\,\dd x_1,
 \qquad c_0=\frac{(2\pi)^2}{\lambda_2}.
\]
Both sides are continuous for $s>0$ since these levels are regular.
Apply the divergence theorem to $\Delta F=\Scal$ on the compact
sublevel $\{F\le s\}$ and use $|\nabla F|^2=1-\Scal$ on its boundary.
By the coarea identity,
\[
 c_0\int_0^s m(r)\,\dd r
 =\int_{\{F\le s\}} \Scal\,\dd V_g
 =\int_{\Sigma_s}|\nabla F|\,\dd A
 =c_0\left(\frac{s}{\lambda_1}-m(s)\right).
\]
Hence $m'+m=1/\lambda_1$. Since $0\le \Scal\le1$, we have $m(0+)=0$.
Solving the equation gives the asserted identity for all positive weights.
\end{proof}

\subsection{The limiting behavior of the radial density}\label{sec:densitylimits}\label{sec:sectorgeometry}
By parts~(\ref{item:radialcoordinates}) and~(\ref{item:radialendpoints})
of Lemma~\ref{lem:radialidentities},
$\merq=\varrho^2\mathcal H$ in the interior of $I_s$ and $\merq$ vanishes
at the endpoints. Thus the supremum in Definition~\ref{def:auxiliaryradialsurface}
is attained and
\[
 \bar{\mathcal H}(s)=\varrho^{-2}\max_{I_s}\merq(s,\cdot).
\]
Since $\mathcal H_s\ge0$ at fixed $\xi$ by
Lemma~\ref{lem:radialidentities}(\ref{item:radialevolution}), $\bar{\mathcal H}$ is
nondecreasing.

\begin{lemma}
\label{lem:infiniteauxray}
If $\bar{\mathcal H}(s)\to\infty$, the rescaled soliton converges to a ray.
\end{lemma}
\begin{proof}
At the diagonal point $x_1=x_2=2s$, the relative position
on $I_s$ is $x_1/(s/\lambda_1)=2\lambda_1\in(0,1)$. Put $A(s)=\merq(s,2s)$.
By concavity, the graph of $\merq(s,\cdot)$ lies above the chords
joining a maximizer to the two endpoints. Since $2\lambda_1\le 1/2$, at $2s$ this gives
\[
 A(s)\ge 2\lambda_1\max_{I_s}\merq
      \longrightarrow\infty.
\]
The two chords from $(2s,A(s))$ to the endpoints bound $\merq$ from
below, giving
\[
 \operatorname{diam}_{B}\{F=s\}
 \le\int_0^{s/\lambda_1}\frac{\dd x_1}{\sqrt{\merq(s,x_1)}}
 \le\frac{2s}{\lambda_1\sqrt{A(s)}}=o(s).
\]
The endpoint slopes and concavity also give $\merq\le Cs$ and
$|\merq_{x_1}|\le C$, where $x_1$-derivatives are taken at fixed $s$.
By \eqref{eq:basicsteadynormalization} and \eqref{eq:basicgradientbounds},
$\dd\sola=2\Ric(X_0,\cdot)$ and $0<\Scal\le1$. The meridian vector
$\partial_{x_1}$ has norm $\merq^{-1/2}$, so $|\sola_{x_1}|\sqrt{\merq}\le C$.
On each fixed positive superlevel, \eqref{eq:basicradiallower} gives
$\sola\ge a_0>0$. Thus \eqref{eq:meridianidentities} gives
$|\sheld|\le C(1+\sqrt{\merq})$. Since $\sola\le1$, the Gram matrix
in Lemma~\ref{lem:radialidentities}(\ref{item:radialgram}) is bounded
above by $C(1+s)\Id$ in the basis $(Y_0,K_1)$. The change to the
basis $(K_1,K_2)$ is fixed, and each orbit is parametrized by the
angular square $[0,2\pi]^2$. Its diameter is therefore at most
$C\sqrt{1+s}$.

Choose an ambient minimizing ray from $o$. By properness and
strict convexity of $F$, the ray meets every positive
level once, as in the proof of Lemma~\ref{lem:ambientray}. A minimizing segment
between two torus orbits realizes their quotient distance. Translate
it by the torus so that it starts at the prescribed point on the
first orbit. Joining its endpoint to the prescribed point on the
other orbit adds at most that orbit's diameter. Thus a point on level $s$ is within
$o(s)+C\sqrt{1+s}$ of the point on the ray at the same level.
On $B_g(o,r)$, the bound $F\le r$ and compactness of fixed
sublevels make this error uniformly $o(r)$. The distance comparison
in the proof of Lemma~\ref{lem:ambientray} then gives convergence to a ray for the
full family of rescalings.
\end{proof}

\begin{lemma}\label{lem:finiteauxiliary}
Suppose $\bar{\mathcal H}$ is bounded. There is a constant $H_*>0$ such that on
each trajectory of fixed $\xi$, as $s\to\infty$,
\[
 \mathcal H\to H_*,\qquad \sola\to1,\qquad
 \merq\to \varrho^2H_*,\qquad \sheld\to2,\qquad \frac{x_1(s,\xi)}s\to2 .
\]
The Gram matrix $H$ converges on each such trajectory to the same
positive-definite matrix $P$ in the basis $(K_1,K_2)$.
Moreover, $H\le P$ and $P\lambda=2\boldsymbol{e}$.
\end{lemma}
\begin{proof}
Fix $s_0>0$. By Lemma~\ref{lem:radialidentities}(\ref{item:radialevolution}),
$f_s=\Scal/\sola\ge0$ and $-\partial^2_{\xi \xi}f=\mathcal H_s\ge0$.
Since $\sola\le1$, we have
\[
 f(s_0,\xi)\le f(s,\xi)\le\log\sup_{r>0}\bar{\mathcal H}(r)\qquad(s\ge s_0).
\]
Thus $f(s,\cdot)$ increases to a finite concave function $f_\infty$
on $\mathbb R$. Integrating the evolution of $\mathcal H$ gives
\[
 -\partial^2_{\xi \xi}\left(\frac1{T-s_0}\int_{s_0}^T f(s,\cdot)\,\dd s\right)
   =\frac{\mathcal H(T,\cdot)-\mathcal H(s_0,\cdot)}{T-s_0}.
\]
The right side tends uniformly to zero. The time averages on the left
converge pointwise to $f_\infty$ and are bounded on each compact
interval by the preceding bounds on $f$. Testing against a compactly
supported smooth function and applying dominated convergence gives
$f_\infty''=0$ in distributions. Thus $f_\infty$ is affine, and its
global upper bound makes it constant. Set $H_*=\exp(f_\infty)>0$.

At fixed $\xi$, integrating $f_s=\Scal/\sola$ gives
$\int_{s_0}^\infty \Scal/\sola\,\dd s=f_\infty-f(s_0,\xi)<\infty$.
Since $\Scal$ is nonincreasing along this trajectory by
\eqref{eq:basiclevelderivatives} and $\sola\le1$, it follows that
$\Scal\to0$ and $\sola=1-\Scal\to1$. Hence
$\mathcal H=e^f/\sola\to H_*$ and $\merq\to \varrho^2H_*$. Concavity gives
\[
 f(s,\xi+1)-f(s,\xi)\le f_\xi(s,\xi)
                  \le f(s,\xi)-f(s,\xi-1).
\]
Both secants tend to zero. Using $\partial_\xi x_1=-\merq/\varrho$ from
Lemma~\ref{lem:radialidentities}(\ref{item:radialcoordinates}) and
$\log(\sola\merq)=f+2\log \varrho$ in \eqref{eq:meridianidentities} gives
\[
 \left.\partial_s x_1\right|_\xi=\sheld
    =2-\merq\,\partial_{x_1}\log(\sola\merq)=2+\varrho f_\xi\longrightarrow2 .
\]
Integration along the trajectory yields $x_1(s,\xi)/s\to2$.

By Lemma~\ref{lem:radialidentities}(\ref{item:radialgram}), the
limiting Gram matrix in the basis $(Y_0,K_1)$ is
\[
              \begin{pmatrix}1&2\\2&4+\varrho^2H_*\end{pmatrix}.
\]
Its determinant $\varrho^2H_*$ is positive.
To express this form in the ordered basis $(K_1,K_2)$, use
$K_2=(Y_0-\lambda_1K_1)/\lambda_2$. Its off-diagonal entry is
\[
 P_{12}=\frac{2-\lambda_1(4+\varrho^2H_*)}{\lambda_2}
       =4-\varrho H_*,
\]
since $\varrho=\lambda_2/\lambda_1$ and $\lambda_1+\lambda_2=1/2$.
The limiting pairing of $Y_0$ with $K_2$ is
$(1-2\lambda_1)/\lambda_2=2$, so
$P_{22}=(2-\lambda_1P_{12})/\lambda_2=4+H_*$. Hence
\[
 P=\begin{pmatrix}
  4+\varrho^2H_* & 4-\varrho H_*\\
  4-\varrho H_*   & 4+H_*
 \end{pmatrix},
 \qquad
 P\binom{\lambda_1}{\lambda_2}=\binom{2}{2}.
\]
For any fixed torus generator $L$, the variation formula in
Lemma~\ref{lem:radialidentities}(\ref{item:radialevolution})
gives $\partial_s|L|^2=2\Ric(L,L)/\sola\ge0$. Comparing with its
limit gives $H\le P$ along every trajectory. Continuity extends the
inequality to the closed quadrant.
\end{proof}

\subsection{Convergence to the asymptotic sector}\label{sec:interiorhessian}
When the level maxima $\bar{\mathcal H}(s)$ are bounded, we first compare $H$ with its
limit $P$ at points whose rescaled moments approach the diagonal.

\begin{lemma}\label{lem:centralmeridian}
Suppose $\bar{\mathcal H}(s)$ is bounded. There are $b_0,s_0>0$ such that
\begin{equation}\label{eq:meridianlower}
 \merq(s,x_1)\ge\frac{b_0}{s}\min\left\{x_1,\frac{s}{\lambda_1}-x_1\right\}
             \qquad\left(s\ge s_0,\ 0\le x_1\le\frac{s}{\lambda_1}\right).
\end{equation}
If $F(x^{(i)})=s_i\to\infty$ and $x^{(i)}_1/s_i\to 2$,
then $H(x^{(i)})\to P$.
\end{lemma}
\begin{proof}
On the trajectory $\xi=0$, Lemma~\ref{lem:finiteauxiliary} gives
$x_1(s,0)/s\to2$ and $\merq\to \varrho^2H_*>0$. The two chords from this point
to the endpoints of $I_s$ lie below the graph of $\merq$ by
Lemma~\ref{lem:radialidentities}(\ref{item:radialendpoints}).
Each chord has horizontal span at most $s/\lambda_1$, which proves
\eqref{eq:meridianlower}.

Choose $\delta>0$ so that $[2-2\delta,2+2\delta]\subset(0,1/\lambda_1)$.
On the strip $|x_1/s-2|\le2\delta$, \eqref{eq:meridianlower} gives a
uniform positive lower bound for $\merq$ at large $s$, while
$\merq\le \varrho^2\sup_s \bar{\mathcal H}(s)$ on the whole interval. Since
$a_0\le\sola\le1$ by \eqref{eq:basicradiallower}, the oscillation of
$f=\log(\sola\merq/\varrho^2)$ on the strip is uniformly bounded.
By Lemma~\ref{lem:radialidentities}(\ref{item:radialcoordinates}),
$\partial_\xi x_1=-\merq/\varrho$. Thus every point with $|x_1/s-2|\le\delta$
has a $\xi$-interval of radius $c_\delta s$ in the larger strip.
The two secants of the concave function $f(s,\cdot)$ on this interval
bound its derivative from above and below, so $|f_\xi|\le C_\delta/s$
on the smaller strip.

For large $i$, both $x^{(i)}_1$ and $x_1(s_i,0)$ lie in the smaller
strip and their difference is $o(s_i)$. The lower bound for $\merq$
and $\dd\xi=-\varrho\,\dd x_1/\merq$ show that the $\xi$-coordinate
$\xi_i$ of $x^{(i)}$ satisfies $|\xi_i|=o(s_i)$. The derivative bound
therefore gives $f(s_i,\xi_i)-f(s_i,0)\to0$.
Along the fixed trajectory $\xi=0$, Lemma~\ref{lem:finiteauxiliary}
gives $H\to P$.
Since $\det H=\varrho^2 e^f/\lambda_2^2$ by
Lemma~\ref{lem:radialidentities}(\ref{item:radialgram}), it follows that
$\det H(x^{(i)})\to\det P$. The eigenvalues of $P^{-1/2}H(x^{(i)})P^{-1/2}$
are at most one by $H\le P$, and their product tends to one.
Thus $H(x^{(i)})\to P$.
\end{proof}

The comparison arguments use the operator
\[
 \mathcal L_A u=\sum_{i,j=1}^2 A_{ij}\,\partial^2_{x_i x_j}u
                       +2\partial_{x_1}u+2\partial_{x_2}u.
\]
The drift annihilates $T=x_1-x_2$, and $\mathcal L_AF=1$. These identities give a
quadratic barrier for the part of the outer level far from the diagonal.

\begin{lemma}\label{lem:outerboundarycomparison}
Let $\lambda_1,\lambda_2>0$ satisfy $\lambda_1+\lambda_2=1/2$. Set
$F=\lambda_1x_1+\lambda_2x_2$ and $D_d=\{x_1>d,\ x_2>d\}$ for $d\ge0$. Let $A$ be continuous and symmetric
on $\overline D_d$ and positive definite in $D_d$. For $d=0$, assume also
that $Ae_j=0$ on $x_j=0$ for each coordinate vector $e_j$.
Let $w$ be continuous on $\overline D_d$, twice continuously differentiable
in $D_d$, and satisfy $\mathcal L_Aw\ge0$ there. For $d=0$, assume its
first and second moment derivatives extend continuously to the axes and tip.
On each nonempty compact sublevel $\overline D_d\cap\{F\le r\}$, the
maximum of $w$ is attained on $F=r$ or, when $d>0$, on one of the sides $x_j=d$.

Suppose in addition that $A\le P$ for a fixed positive-definite matrix
$P$ and that $w\le0$ on the sides when $d>0$. On the outer level
$\Gamma_r=\overline D_d\cap\{F=r\}$, set
\[
 m_r=\sup_{\Gamma_r\cap\{|T|\le r^{3/4}\}} w^+,\qquad
 N_r=\sup_{\Gamma_r}w^+,\qquad w^+=\max\{w,0\}.
\]
For $\nu=(1,-1)^T$, choose $K\ge2\nu^TP\nu$.
Then for $x\in\overline D_d$ and $r>F(x)$,
\begin{equation}\label{eq:quadraticcomparison}
 w(x)\le m_r+N_r B_r(x),\qquad
 B_r(x)=\frac{T(x)^2+K(r-F(x))}{r^{3/2}} .
\end{equation}
In particular, $m_r\to0$ and $N_r=o(\sqrt r)$ imply $w\le0$.
\end{lemma}
\begin{center}
\begin{minipage}{.94\linewidth}
\makeatletter\def\@captype{figure}\makeatother
\centering
\begin{tikzpicture}[x=1.05cm,y=.58cm,>=Stealth,font=\small,
  tail/.style={thick,dashed}, guide/.style={thin,black!65},
  core/.style={line width=1.8pt,blue!65!black}]
  \coordinate (leftcut) at ({24/11},{35/11});
  \coordinate (rightcut) at ({36/11},{25/11});
  \coordinate (diagonal) at ({30/11},{30/11});
  \fill[blue!10] (0,0) -- (1,0) -- (rightcut) -- (leftcut) -- (0,1) -- cycle;
  \draw[guide] (0,1) -- (4.18,5.18)
    node[right,font=\footnotesize,text=black] {$x_1-x_2=-r^{3/4}$};
  \draw[thin,densely dotted] (0,0) -- (4.18,4.18)
    node[right,font=\footnotesize] {$x_1=x_2$};
  \draw[guide] (1,0) -- (4.18,3.18)
    node[right,font=\footnotesize,text=black] {$x_1-x_2=r^{3/4}$};
  \draw[->] (0,0) -- (6.62,0) node[right] {$x_1$};
  \draw[->] (0,0) -- (0,5.82) node[above] {$x_2$};
  \draw[tail] (0,5) -- (leftcut);
  \draw[core] (leftcut) -- (rightcut);
  \draw[tail] (rightcut) -- (6,0);
  \node[left] at (0,5) {$r/\lambda_2$};
  \node[below] at (6,0) {$r/\lambda_1$};
  \node[above right,inner sep=1pt] at (.55,4.54) {$F=r$};
  \node[anchor=east,inner sep=1.5pt,font=\footnotesize] (coords) at (-.18,2.13)
    {$(2r,2r)$};
  \draw[thin,black!55] (coords.east) -- (1.64,2.13) -- (diagonal);
  \fill (diagonal) circle[radius=1.45pt];
\end{tikzpicture}
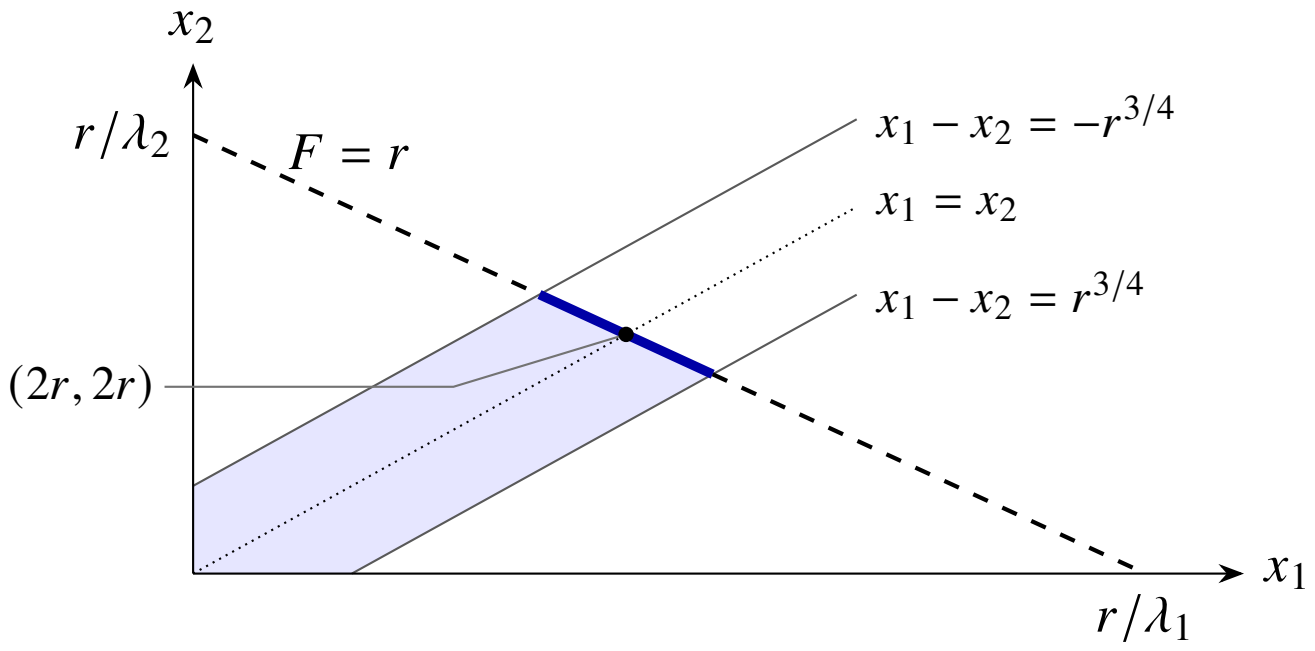
\caption{The strip $|x_1-x_2|\le r^{3/4}$ inside $F\le r$. The solid part of $F=r$
is the central segment in \eqref{eq:quadraticcomparison}. On the two
dashed tails $B_r\ge1$.}
\label{fig:sectorcomparisoncore}
\end{minipage}
\end{center}

\begin{proof}
For $\epsilon>0$ put $u=w+\epsilon F$. Then
$\mathcal L_Au\ge\epsilon>0$, which excludes an
interior maximum. If $d>0$, this leaves the outer level and the two
sides. If $d=0$, the strict inequality extends to the facets and tip by
continuity. At a maximum on the open facet $x_1=0$ with $F<r$, we have
$\partial_{x_1}u\le0$, $\partial_{x_2}u=0$, and
$\partial^2_{x_2 x_2}u\le0$. Since $Ae_1=0$ and $A_{22}\ge0$, these
inequalities give $\mathcal L_Au\le0$. The same test applies on $x_2=0$.
At the tip $A=0$ and both inward derivatives are nonpositive, so
$\mathcal L_Au\le0$ there as well. Letting $\epsilon\downarrow0$ proves
the assertion about the maximum.

Since $\mathcal L_A(T^2)=2\nu^TA\nu$, we have
\[
 \mathcal L_A B_r
  =\frac{2\nu^TA\nu-K}{r^{3/2}}\le0.
\]
The barrier is nonnegative throughout the compact sublevel and at least
one on the two tails $|T|\ge r^{3/4}$ of $\Gamma_r$ in
Figure~\ref{fig:sectorcomparisoncore}. Thus $m_r+N_r B_r$ dominates $w$
on $\Gamma_r$ and on the sides when $d>0$. Apply the compact maximum
principle to $w-m_r-N_rB_r$ to obtain \eqref{eq:quadraticcomparison}.
At fixed $x$ we have $B_r(x)=O_x(r^{-1/2})$, which proves the final
assertion.
\end{proof}

\begin{lemma}[Exponential convergence on interior moment cones]
\label{lem:sectorinterior}
Let $P$ be the matrix of Lemma~\ref{lem:finiteauxiliary}. For every
$\epsilon>0$, there are $C,\kappa,s_0>0$ such that
\[
              |G-P^{-1}|\le Ce^{-\kappa F}
\]
whenever $F\ge s_0$, $x_1\ge\epsilon F$, and $x_2\ge\epsilon F$,
as in Figure~\ref{fig:sectorinteriorcone}. The constants may depend on
the fixed soliton and on $\epsilon$.
\end{lemma}
\begin{center}
\begin{minipage}{.94\linewidth}
\makeatletter\def\@captype{figure}\makeatother
\centering
\begin{tikzpicture}[>=Stealth,font=\small,line cap=round]
  \coordinate (steep) at ({3/7},{6/7});
  \coordinate (shallow) at ({9/7},{9/28});
  \foreach \tone in {0,...,24}{
    \pgfmathsetmacro{\extent}{3.12-\tone*2/24}
    \fill[orange!\tone] (steep) -- (shallow)
      -- ({\extent*9/7},{\extent*9/28})
      -- ({\extent*3/7},{\extent*6/7}) -- cycle;
  }
  \draw[->] (0,0) -- (4.78,0) node[right] {$x_1$};
  \draw[->] (0,0) -- (0,3.65) node[above] {$x_2$};
  \draw[densely dotted] (0,0) -- (steep);
  \draw[densely dotted] (0,0) -- (shallow);
  \draw[->,thick] (steep) -- (1.65,3.30)
    node[above right,font=\footnotesize] {$x_1=\epsilon F$};
  \draw[->,thick] (shallow) -- (4.12,1.03)
    node[right,font=\footnotesize] {$x_2=\epsilon F$};
  \draw[thin,dashed] (0,1.125) -- (steep);
  \draw[thick] (steep) -- (shallow);
  \draw[thin,dashed] (shallow) -- (1.8,0);
  \node[left] at (0,1.125) {$F=s_0$};
  \draw[->,black!65] (1.19,1.04) -- (2.45,1.94)
    node[right,font=\footnotesize,text=black] {$F\to\infty$};
\end{tikzpicture}
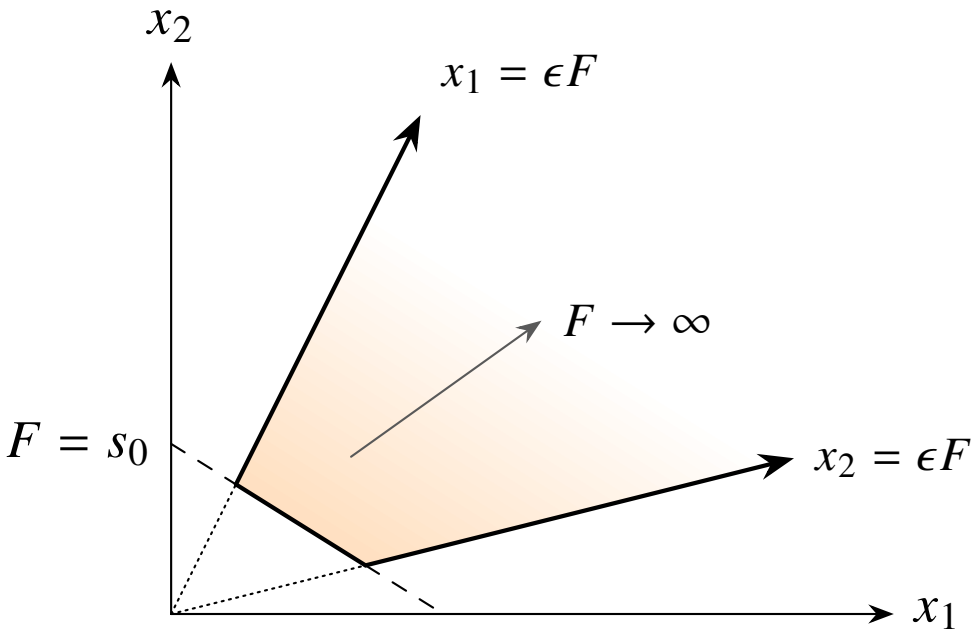
\caption{The shaded region extends between the two rays beyond $F=s_0$.
On this region $G$ converges exponentially to $P^{-1}$ as $F\to\infty$.}
\label{fig:sectorinteriorcone}
\end{minipage}
\end{center}

\begin{proof}
By Lemma~\ref{lem:finiteauxiliary}, $H\le P$, so
$\delta_P=\log\det P-\log\det H\ge0$. In the meridian coordinates,
Lemma~\ref{lem:radialidentities}(\ref{item:radialgram}) gives
$\det H=\sola\merq/\lambda_2^2$, and $s/\lambda_1-x_1=\varrho x_2$.
Fix $d>0$. On $\overline D_d$, the minimum in \eqref{eq:meridianlower}
is at least $d$ since $\varrho\ge1$. Thus for large $s=F$ we have
$\merq\ge c_d/s$ and $\sola\ge a_0>0$ by \eqref{eq:basicradiallower}.
Since $\det H$ is positive on all compact subsets of $\overline D_d$,
enlarging $C_d$ gives
\[
                    0\le\delta_P\le C_d+\log(1+F).
\]
On the central segment $F=r$, $|T|\le r^{3/4}$, we have
$x_1/r=2+2\lambda_2 T/r=2+O(r^{-1/4})$.
Lemma~\ref{lem:centralmeridian} therefore gives $\delta_P\to0$ uniformly
on this segment.

In logarithmic coordinates, \eqref{eq:basicweightedvolume} and
Legendre duality \eqref{eq:toricduality} give the following identity as in
the proof of Lemma~\ref{lem:radialidentities}(\ref{item:meridianequations}).
\[
 \log\det G=F-2(\partial_{x_1}U+\partial_{x_2}U)+C .
\]
Differentiating in $x_j$ and using $H=G^{-1}$ gives
$\mathcal L_H(\partial_{x_j}U)=\lambda_j$ for $j=1,2$.
Since $\delta_P=F-2(\partial_{x_1}U+\partial_{x_2}U)+C'$ and
$\mathcal L_H F=1$,
we obtain $\mathcal L_H\delta_P=0$.
To control $\delta_P$ on the artificial sides $x_j=d$, we use a
supersolution that decays away from those sides. Applying $\mathcal L_H$ to $(C_0+F)e^{-\kappa(x_j-d)}$
and dividing by $e^{-\kappa(x_j-d)}$ gives
\[
 1-2\kappa(H\lambda)_j
       +(C_0+F)(\kappa^2H_{jj}-2\kappa)\le0
\]
when $\kappa\max_j P_{jj}\le1$ and $C_0$ is sufficiently large. Indeed, the coefficient of $C_0+F$ is at most $-\kappa$, and
$|(H\lambda)_j|\le\|P\|\,|\lambda|$.
Set $B_d=C(C_0+F)\sum_j e^{-\kappa(x_j-d)}$. On either side $x_j=d$
one summand is one, so we can choose $C$ such that $w=\delta_P-B_d\le0$
on both sides. Now $\mathcal L_Hw\ge0$ and $H\le P$. The central
bound gives $m_r\to0$, while $N_r\le C_d+\log(1+r)=o(\sqrt r)$.
Applying Lemma~\ref{lem:outerboundarycomparison} on $D_d$ yields
\[
 \delta_P\le C(C_0+F)\sum_j e^{-\kappa(x_j-d)}.
\]
On a closed interior cone, $\min(x_1,x_2)\ge\epsilon F$, so the bound is
$Ce^{-\kappa'F}$. The eigenvalues of $P^{-1/2}HP^{-1/2}$
are at most one and have product $e^{-\delta_P}$. Each eigenvalue is
therefore at least $e^{-\delta_P}$. Matrix comparison and inversion
give the Hessian estimate.
\end{proof}

\begin{lemma}\label{lem:ordinarysector}
If $\bar{\mathcal H}$ is bounded, the entire family of rescaled moment
quadrants converges to the quadrant with metric $P^{-1}$. The two
labelled facets converge to their respective boundary rays. The
ambient soliton has the same asymptotic cone, with aperture
$0<\beta(P)\le\pi/2$.
\end{lemma}
\begin{proof}
By Lemma~\ref{lem:globalmomentquadrant} and the discussion following
\eqref{eq:actionanglemetric}, the moment map identifies $B=M/T^2$
with $Q$ and sends the tip to $0$. Write $|z|_{P^{-1}}^2=z^TP^{-1}z$. We first prove that, for every
fixed $L>0$,
\[
 \sup_{F(x),F(y)\le Lr}
 \frac{\big|d_B(x,y)-|x-y|_{P^{-1}}\big|}{r}\longrightarrow0 .
\]

For $v=(v_1,v_2)^T$, consider the smooth function $f_v=v_1x_1+v_2x_2$
on $M$. Since $J\nabla x_j=K_j$, Lemma~\ref{lem:finiteauxiliary} gives
$|\nabla f_v|^2=v^THv\le v^TPv$ everywhere, including the singular
orbits. The function is constant on each orbit. Integrating the gradient
bound between representatives of $x,y$ and taking the infimum over
those representatives gives
\[
       |v\cdot(x-y)|\le\sqrt{v^TPv}\,d_B(x,y).
\]
If $x\ne y$, take $v=P^{-1}(x-y)$ and divide by $|x-y|_{P^{-1}}$.
Thus $|x-y|_{P^{-1}}\le d_B(x,y)$ on all of $Q$.

Fix $0<\tau<\min\{L,1,1/(2\lambda_1)\}$, and let $F(x)=s\le Lr$.
If $s\ge\tau r$, move along $I_s$ by taking $x'_1$ to be the nearest
point to $x_1$ in $[\tau s,s/\lambda_1-\tau s]$. For large $r$,
\eqref{eq:meridianlower} applies. On the left end set $t=x_1$, and on the
right end set $t=s/\lambda_1-x_1$. Since $g_{I_s}=\dd x_1^2/\merq$, the
meridian length is at most
\[
           \int_0^{\tau s}\sqrt{\frac{s}{b_0t}}\,\dd t
                      =2s\sqrt{\frac{\tau}{b_0}} .
\]
Now $x'_1\ge\tau s$ and $\varrho x'_2=s/\lambda_1-x'_1\ge\tau s$.
If $s<\tau r$, take $x'=(2\tau r,2\tau r)$. Then $F(x')=\tau r$
by $2(\lambda_1+\lambda_2)=1$. The tip is fixed by $T^2$, so
Proposition~\ref{prop:potentialgrowth} bounds the distances from the
tip to $x$ and $x'$ by $C(1+\tau r)$. Passing through the tip gives
the same bound, after increasing $C$, for $d_B(x,x')$.
In both cases, with $c_0=1/\varrho$, we have
\[
 \tau r\le F(x')\le Lr,\qquad x'_j\ge c_0\tau F(x')\ (j=1,2),
 \qquad d_B(x,x')\le C_L(1+r\sqrt\tau).
\]

Apply this construction also to $y$. The inequalities defining the
adjusted region are linear, so they hold on the straight segment
$[x',y']$. By Lemma~\ref{lem:sectorinterior} with $\epsilon=c_0\tau$,
$G$ converges uniformly to $P^{-1}$ there as $r\to\infty$. The length
of this segment in $G$ is at most $(1+o_{\tau,L}(1))|x'-y'|_{P^{-1}}$.
Since $F\le Lr$ and both weights are positive, $|x'-y'|_{P^{-1}}\le C_L r$.
Moreover the lower bound already proved gives
\[
 |x'-y'|_{P^{-1}}\le |x-y|_{P^{-1}}+d_B(x,x')+d_B(y,y').
\]
Adding the two paths to the adjusted points and dividing by $r$, we obtain,
uniformly on $F(x),F(y)\le Lr$,
\[
 0\le\frac{d_B(x,y)-|x-y|_{P^{-1}}}{r}
       \le C_L\sqrt\tau+o_{\tau,L}(1).
\]
Taking $r\to\infty$ first and then $\tau\downarrow0$ proves the uniform
distance estimate.

The map $x\mapsto x/r$ sends $\{F\le Lr\}$ onto the triangle
$\{X\in Q:\lambda_1 X_1+\lambda_2 X_2\le L\}$ and sends each facet
onto the portion of the same labelled coordinate ray in that triangle.
In the rescaled distance its distortion tends to zero. By
Proposition~\ref{prop:potentialgrowth}, each fixed-radius ball about the
tip in the rescaled quotient lies in one of these sublevels with $L$
independent of $r$. The limiting triangles exhaust the flat quadrant, giving
pointed convergence for the full family. On each torus orbit, any two points differ by angles in
$[-\pi,\pi]^2$. The angular path with constant velocity realizing these
increments has length at most $D=\pi\sqrt{2\|P\|}$, since $H\le P$.
For $p,p'\in M$, compactness of $T^2$ gives a translate of $p'$ at
distance $d_B(\pi p,\pi p')$ from $p$. Thus
\[
 d_B(\pi p,\pi p')\le d_g(p,p')\le d_B(\pi p,\pi p')+D .
\]
After rescaling, $D/r\to0$, so the ambient soliton has the same cone.

Finally, at the fixed point $o$ the space of directions of $B$ is the
unit sphere in $T_oM$ modulo the two coordinate rotations
\cite[\S5.1]{GorodskiMetric}. In a unitary basis adapted to the two
coordinate lines, each orbit of unit vectors has a representative
$(\cos\alpha,\sin\alpha)$ with $0\le\alpha\le\pi/2$. Aligning the
phases of two vectors minimizes their angle, so the quotient distance
between their directions is $|\alpha-\alpha'|$.

Choose $p_j\in M$ over $re_j$ and minimizing geodesics from $o$ to
$p_j$ for $j=1,2$. Since $o$ is fixed, $d_g(o,p_j)=d_B(0,re_j)$.
By the preceding observation we can rotate the second geodesic by
$t\in T^2$ so that the initial angle is at most $\pi/2$.
Toponogov comparison on $M$ \cite[Theorem~10.3.1]{BBI} gives
\[
 d_B(re_1,re_2)^2\le d_g(p_1,tp_2)^2
 \le d_B(0,re_1)^2+d_B(0,re_2)^2.
\]
Divide by $r^2$ and apply the uniform distance estimate with
$L=\max\{\lambda_1,\lambda_2\}$, so both endpoints satisfy $F\le Lr$.
We obtain $|e_1-e_2|_{P^{-1}}^2\le |e_1|_{P^{-1}}^2+|e_2|_{P^{-1}}^2$,
so $\langle e_1,e_2\rangle_{P^{-1}}\ge0$ and $\beta(P)\le\pi/2$.
Since $P^{-1}$ is positive definite and $e_1,e_2$ are linearly
independent, $\beta(P)>0$.
\end{proof}
\begin{proof}[Proof of Theorem~\ref{thm:toricends}]
The maximum density $\bar{\mathcal H}(s)$ is nondecreasing. If $\bar{\mathcal H}(s)\to\infty$,
Lemma~\ref{lem:infiniteauxray} gives a ray as the ambient asymptotic
cone. If $\bar{\mathcal H}$ is bounded, Lemma~\ref{lem:finiteauxiliary} gives the
limiting matrix $P$,
the bound $H\le P$, and the relation $P\lambda=2\boldsymbol{e}$.
Lemma~\ref{lem:sectorinterior} gives the exponential Hessian
estimate, and Lemma~\ref{lem:ordinarysector} identifies the marked
cone and its two facets.
\end{proof}

\section{Uniqueness and classification}\label{sec:endcomparison}
On ray ends with the same labelled weights, the limiting meridian profiles
agree, and we show that the symplectic potentials on the common
moment quadrant differ by an affine function. For sector ends the same
conclusion follows from the limiting Gram matrix, which is determined by
the labelled weights and the aperture. We use these two uniqueness
results in Subsection~\ref{sec:classificationproof} to prove
Theorem~\ref{thm:classification}.

We retain the normalization $c=1$ whenever $\Scal>0$. At the tip of either soliton
under comparison, $\Scal(o)=1$ and hence
\[
       2(\lambda_1+\lambda_2)=1,\qquad \sola=1-\Scal .
\]
The diagonal meets $I_s$ at $x_1=x_2=2s$. In the adapted coordinates
$(s,x_1)$, we take $x_1$-derivatives at fixed $s$ and $s$-derivatives at fixed $x_1$.

We first verify the facet conditions of Lemma~\ref{lem:outerboundarycomparison}
for the operator obtained by subtracting two steady equations.

\begin{lemma}[Comparison on compact moment sublevels]
\label{lem:comparisoncaplift}
Let $U_1,U_2$ be smooth on the open quadrant, with positive definite Hessians
there. Suppose they have the boundary expansion
\eqref{eq:primitiveboundary} and positive tangential Hessians on the
open facets. Then $W=U_2-U_1$ is smooth in the moments up to the facets and the tip.
For the comparison operator
\[
 \mathcal L_A f=\sum_{i,j=1}^2 A_{ij}\partial^2_{x_i x_j}f
             +2\partial_{x_1}f+2\partial_{x_2}f,\qquad
 A=\int_0^1\big((1-t)\DD_x^2U_1+t\DD_x^2U_2\big)^{-1}\,\dd t,
\]
the matrix $A$ extends smoothly to the closed quadrant,
$Ae_j=0$ on $x_j=0$, and $A(0)=0$.
Suppose in addition that $F=\lambda\cdot x$ with both weights positive.
For $r>0$, if $w$ is smooth up to the boundary of $\{F\le r\}$ and
$\mathcal L_Aw\ge0$ in its interior,
then $\max_{\{F\le r\}}w=\max_{\{F=r\}}w$.
\end{lemma}

For the symplectic potential $U$ of a smooth toric metric, positivity
of the tangential Hessian follows directly from the metric. On the
open quadrant, the $(2,2)$ entry of $GH=I$ gives
\[
 (\partial^2_{x_1 x_2}U)\,g(K_1,K_2)
       +(\partial^2_{x_2 x_2}U)\,|K_2|^2=1.
\]
By \eqref{eq:primitiveboundary}, both derivatives extend smoothly to
$x_1=0$, $x_2>0$. There $K_1=0$ and $K_2\ne0$, so passage to the limit
gives
\[
 \partial^2_{x_2 x_2}U(0,x_2)=|K_2|^{-2}>0.
\]
Interchanging the indices gives the assertion on the other open facet.

\begin{proof}
The two potentials have the same singular term $\frac12x_j\log x_j$
at an open facet and the same sum of these two terms at the tip.
By \eqref{eq:primitiveboundary}, their difference is smooth in the
closed moment coordinates. Put $U_t=(1-t)U_1+tU_2$ and
$G_t=\DD_x^2U_t$. Differentiating $\log\det G_t$ with respect to
$t$ and integrating on $[0,1]$ gives
\[
 \log\det\DD_x^2U_2-\log\det\DD_x^2U_1
 =\int_0^1\tr\big(G_t^{-1}\DD_x^2W\big)\,\dd t
 =\sum_{i,j=1}^2A_{ij}\partial^2_{x_i x_j}W .
\]
Adding $2(\partial_{x_1}W+\partial_{x_2}W)$ gives $\mathcal L_A W$.

Near $x_1=0$, $x_2>0$, write
\[
 G_t=\begin{pmatrix}(2x_1)^{-1}+\alpha&\beta\\ \beta&\gamma\end{pmatrix},
 \qquad
 G_t^{-1}=
 \frac{1}{(1+2x_1\alpha)\gamma-2x_1\beta^2}
 \begin{pmatrix}
     2x_1\gamma&-2x_1\beta\\
     -2x_1\beta&1+2x_1\alpha
 \end{pmatrix}.
\]
The coefficients $\alpha,\beta,\gamma$ are smooth in $(t,x)$.
At the facet, $\gamma$ is a convex combination of the two positive
tangential Hessians. Thus the denominator is positive there for
$0\le t\le1$, and the inverse extends smoothly with first column zero.
The same argument applies at the other facet after interchanging the
indices. Near the tip put $D=\operatorname{diag}(2x_1,2x_2)$.
By \eqref{eq:primitiveboundary}, $G_t=D^{-1}+B_t$ for a smooth matrix
$B_t$. The identity $G_t^{-1}=(I+DB_t)^{-1}D$ gives a smooth extension
that vanishes at the tip. Averaging in $t$ preserves these boundary
properties. For positive weights the sublevel $\{F\le r\}$ is
compact, so the maximum principle follows from the facet and vertex
tests in the proof of Lemma~\ref{lem:outerboundarycomparison}.
\end{proof}

\subsection{Uniqueness in the ray case}\label{sec:ray}

\begin{theorem}
\label{thm:raycomparison}
Consider two complete gradient K\"ahler steady solitons on connected complex
surfaces with positive sectional curvature and the normalization \eqref{eq:tipnormalization}.
Use the moment coordinates of
Subsection~\ref{sec:globalmoments} for the torus action of Theorem~\ref{thm:automatictoricity}.
If they have the same labelled positive soliton weights and both
asymptotic cones are rays, their symplectic potentials on the common
moment quadrant differ by an affine function. There is a
torus-equivariant biholomorphic isometry between the two solitons.
\end{theorem}

On a ray end we first find, at each sufficiently distant point,
a scale at which the lifted ball has a uniform volume lower bound
after rescaling. Perelman's local curvature estimate then yields
$\Scal=O(F^{-1})$ up to the facets.
For both metrics, the rescaled meridian coefficients $\merq(s,sv)/s$
converge to the same profile $f_*(v)$ as $s\to\infty$. The leading terms cancel
in the difference, which we normalize by a single affine function.

\begin{definition}[Meridian comparison profiles]
\label{def:rayprofiles}
Rescale the meridian coefficient of Definition~\ref{def:meridiandata}.
Set $v=x_1/s\in[0,1/\lambda_1]$, $\rho=-\log s$, and
$f(\rho,v)=\merq(s,sv)/s$. On $I_s$, put
\[
 A(s)=\merq(s,2s),\qquad
 m(s,x_1)=\min\!\left\{x_1,\frac{s}{\lambda_1}-x_1\right\}.
\]
Thus $A(s)$ is the meridian coefficient on the diagonal and $m(s,x_1)$
is the smaller of the two endpoint separations in the $x_1$-coordinate.
Since $s/\lambda_1-x_1=\varrho x_2$, we also have $m(s,x_1)=\min\{x_1,\varrho x_2\}$.
A stationary comparison profile is a pair $(\mu,f_*)$, with
$\mu\in\mathbb R$ and $f_*\in C^\infty([0,1/\lambda_1])$, satisfying
\[
 f_*'-\mu f_*=2-v,\qquad f_*(0)=f_*(1/\lambda_1)=0,
 \qquad f_*>0\quad\hbox{on }(0,1/\lambda_1).
\]
The angular operator is $D_{f_*}:=f_*\partial^2_{v v}+(2-v)\partial_v$.
\end{definition}

For nonnegative functions we write $h_1\asymp h_2$ if
$C^{-1}h_2\le h_1\le Ch_2$ for a constant independent of the level.
A subscript indicates additional dependence.

\begin{lemma}[Stationary meridian profile]\label{lem:stationarymeridian}
For each pair of weights $0<\lambda_1\le\lambda_2$ with $2(\lambda_1+\lambda_2)=1$,
there is a unique pair $(\mu,f_*)$ as in Definition~\ref{def:rayprofiles}.
It has the following properties, with $\kappa_*>0$ depending only on
the weights.
\begin{enumerate}[label=(\arabic*),ref=\arabic*]
\item\label{item:stationaryslopes}
The endpoint slopes are $f_*'(0)=2$ and $f_*'(1/\lambda_1)=-2\varrho$.
\item\label{item:stationaryconcavity}
On $[0,1/\lambda_1]$ we have $-f_*''\ge\kappa_*$ and
$f_*(v)\asymp\min\{v,1/\lambda_1-v\}$.
\item\label{item:stationarypotential}
In the interior, $V_*:=-f_*(\log f_*)''\ge\kappa_*$.
\end{enumerate}
\end{lemma}
\begin{proof}
The first-order equation in Definition~\ref{def:rayprofiles} comes
from the stationary equation for the rescaled meridian in
Lemma~\ref{lem:rayprofile} below. Indeed, wherever $f_*>0$,
\[
 f_*+(2-v)f_*'+f_*^2(\log f_*)''
 =f_* f_*''-(f_*')^2+(2-v)f_*'+f_*
 =f_*^2\left(\frac{f_*'-(2-v)}{f_*}\right)'.
\]
Thus the left side vanishes precisely when the quotient in parentheses
is constant. Denoting this constant by $\mu$, we obtain
$f_*'-\mu f_*=2-v$. Multiplication by $e^{-\mu v}$ and integration
from the left endpoint give
\[
 f_*(v)=e^{\mu v}\int_0^v(2-w)e^{-\mu w}\,\dd w .
\]
The right endpoint condition is therefore equivalent to
\[
 M(\mu):=\frac{\int_0^{1/\lambda_1}v e^{-\mu v}\,\dd v}
                 {\int_0^{1/\lambda_1}e^{-\mu v}\,\dd v}=2 .
\]
Differentiating the quotient and completing the square gives
\[
 M'(\mu)=-\frac{\int_0^{1/\lambda_1}(v-M(\mu))^2 e^{-\mu v}\,\dd v}
                   {\int_0^{1/\lambda_1}e^{-\mu v}\,\dd v}<0.
\]
For $\mu\ne0$, integration by parts gives
\[
 M(\mu)=\frac1\mu-\frac{1/\lambda_1}{e^{\mu/\lambda_1}-1}.
\]
Hence $M(\mu)$ tends to $1/\lambda_1$ as $\mu\to-\infty$ and to
zero as $\mu\to\infty$. Since $0<2<1/\lambda_1$, continuity and
strict monotonicity determine $\mu$ uniquely. The integral defining
$e^{-\mu v}f_*(v)$ increases up to $v=2$ and then decreases to zero
at $1/\lambda_1$. This proves positivity in the interior, and the
formula gives smoothness up to both endpoints.

At the zeros of $f_*$ the first-order equation gives
$f_*'(0)=2$ and $f_*'(1/\lambda_1)=2-1/\lambda_1=-2\varrho$, since
$1/\lambda_1=2(1+\varrho)$. Differentiating that equation twice yields
$f_*'''-\mu f_*''=0$. Thus $f_*''=C_1e^{\mu v}$, where
\[
 C_1\int_0^{1/\lambda_1}e^{\mu v}\,\dd v
       =f_*'(1/\lambda_1)-f_*'(0)=-2(1+\varrho)<0 .
\]
Consequently $\kappa_*:=\min_{[0,1/\lambda_1]}(-f_*'')>0$.
The simple zeros at both endpoints and positivity in the interior
give the comparison in \textup{(\ref{item:stationaryconcavity})}.
Finally,
\[
 V_*=-f_*''+\frac{(f_*')^2}{f_*}\ge\kappa_* .
\]
\end{proof}

\begin{lemma}\label{lem:raygrowth}
For either soliton in Theorem~\ref{thm:raycomparison},
$\max_{F=s}\Scal\to0$ and $A(s)\to\infty$ as $s\to\infty$.
There are $C,s_0>0$ such that, for $s\ge s_0$,
\[
 A(s)\le4s,\qquad C^{-1}A(s)\le A(s')\le CA(s)
 \quad(s/2\le s'\le2s).
\]
For each $0<\delta<1/(2\lambda_1)$ there is $s_\delta>0$ such that
on the strip $\delta\le x_1/s\le 1/\lambda_1-\delta$ with
$s\ge s_\delta$ we have
\[
 \merq(s,x_1)\asymp_\delta A(s),\qquad
 \Scal(s,x_1)\le C_\delta A(s)^{-1/2},\qquad |\sheld(s,x_1)|\le C_\delta.
\]
\end{lemma}
\begin{proof}
Each ambient soliton is complete and noncompact, has nonnegative
sectional curvature and positive Ricci curvature, and has a critical point of
$F$ at the tip by Proposition~\ref{prop:basictip}. Since the ambient asymptotic
cone is a ray,
Hebbar and \v{S}e\v{s}um \cite[Theorem~7.9]{HS} give uniform scalar
curvature decay at infinity. By Proposition~\ref{prop:potentialgrowth}, $F$ is
proper. Its levels are compact and leave every compact set as $s\to\infty$. Thus
$M_s:=\max_{F=s}\Scal\to0$. On $\{F\ge s_0\}$, for fixed $s_0>0$, we have
$\sola=1-\Scal\ge a_0>0$ by \eqref{eq:basicradiallower}.

\emph{Step 1. Estimates on a fixed level.}
Let $W$ be a unit vector orthogonal to $X_0$ and $Y_0$. By
Lemma~\ref{lem:radialidentities}(\ref{item:radialendpoints}) and the
local curvature formula in Lemma~\ref{lem:basicquotientevolution},
\[
 -\frac12\partial^2_{x_1 x_1}\merq
    =K_{g_s}=\Sec_g(W,JW)+\frac{4b^2}{\sola}.
\]
The sectional curvatures contributing to $\Ric(W,W)$ are nonnegative.
Since $\Ric$ is $J$-invariant, the two directions $W,JW$ contribute
$2b$ to the scalar curvature. Hence
\[
 0\le\Sec_g(W,JW)\le\Ric(W,W)=b\le \Scal/2,
 \qquad
 0\le-\partial^2_{x_1 x_1}\merq\le \Scal+\frac{2\Scal^2}{a_0}\le C\Scal,
\]
where we used $\Scal\le1$. By
Lemma~\ref{lem:radialidentities}(\ref{item:radialendpoints}),
$\merq$ vanishes at both endpoints and $\partial_{x_1}\merq(s,0)=2$.
Integrating at fixed $s$ gives
\[
 \partial_{x_1}\merq(s,x_1)\ge 2-CM_s x_1.
\]
For $x_1\le 1/(CM_s)$ the slope is at least one. Integrating once
more, we obtain
\[
 \merq(s,x_1)\ge x_1\qquad
 \text{for }\quad 0\le x_1\le
 \min\left\{\frac{s}{2\lambda_1},\frac1{CM_s}\right\}.
\]
Both terms in the minimum tend to infinity. Evaluating at the right
end of this interval shows that $\max_{I_s}\merq\to\infty$.

Let $p$ be a point where $\merq(s,\cdot)$ attains its maximum.
Since $\merq$ is positive in the interior and vanishes at the endpoints,
$0<p<s/\lambda_1$. Concavity places the graph above the two chords
from $(p,\merq(s,p))$ to the endpoints. Thus
\[
 \frac{\merq(s,x_1)}{\merq(s,p)}\ge
 \begin{cases}
    x_1/p,&0\le x_1\le p,\\[2pt]
    (s/\lambda_1-x_1)/(s/\lambda_1-p),&p\le x_1\le s/\lambda_1.
 \end{cases}
\]
Bounding each denominator by $s/\lambda_1$ gives
\[
 \merq(s,x_1)\ge
 \min\left\{\frac{\lambda_1x_1}{s},1-\frac{\lambda_1x_1}{s}\right\}
 \max_{I_s}\merq .
\]
At the diagonal point $x_1=2s$, we have $x_1/(s/\lambda_1)=2\lambda_1\in(0,1)$.
Hence $A(s)=\merq(s,2s)\asymp\max_{I_s}\merq\to\infty$.
On the $\delta$-strip the minimum is at least $\lambda_1\delta$,
so $\merq(s,x_1)\asymp_\delta A(s)$. The tangent line at the left
endpoint gives $\merq(s,x_1)\le2x_1$, whence $A(s)\le4s$.

\emph{Step 2. Comparison between nearby levels.}
For $s\ge s_0$, set $J_s(\xi)=\sola(s,\xi)\mathcal H(s,\xi)$ and
$D_s=\max_{\xi\in\mathbb R}J_s(\xi)$. Since
$J_s=\sola\merq/\varrho^2$ and $\merq$ vanishes at both endpoints of $I_s$,
the maximum is attained. Step~1 and $a_0\le\sola\le1$ give
$D_s\asymp A(s)$. By Lemma~\ref{lem:radialidentities}(\ref{item:radialevolution}),
$\log J_s$ is concave in $\xi$ and $J_s$ is nondecreasing in $s$
at fixed $\xi$.

Fix $s\le s'\le2s$ and take $z$ with $J_{s'}(z)=D_{s'}$.
Applying concavity of $\log J_{s'}$ at the midpoint of $z$ and $\xi$
gives
\[
 J_{s'}\!\left(\frac{z+\xi}{2}\right)
 \ge\sqrt{D_{s'}J_{s'}(\xi)}
 \ge\sqrt{D_{s'}J_s(\xi)}
 \ge\sqrt{\frac{D_{s'}}{D_s}}\,J_s(\xi).
\]
Integration in $\xi$ gives a factor of two on the left. By
Lemma~\ref{lem:radialidentities}(\ref{item:radialcoordinates}),
$\int_{\mathbb R}\mathcal H\,\dd\xi=s/\lambda_2$, so
$a_0s/\lambda_2\le\int_{\mathbb R}J_s\,\dd\xi\le s/\lambda_2$.
Consequently
\[
 1\le \frac{D_{s'}}{D_s}
 \le 4\left(\frac{\int_{\mathbb R}J_{s'}\,\dd\xi}
                  {\int_{\mathbb R}J_s\,\dd\xi}\right)^2
 \le 4\left(\frac{s'}{a_0s}\right)^2 .
\]
Using $D_s\asymp A(s)$ and taking the smaller of $s,s'$ as the
initial level gives $A(s')\asymp A(s)$ for $s/2\le s'\le2s$
and all sufficiently large $s$.

\emph{Step 3. Bounds for $\Scal$ and $\sheld$.}
Fix $x_1^0$ in the $\delta$-strip. Since the meridian length element
is $\dd x_1/\sqrt{\merq}$ and $\merq\asymp_\delta A(s)$, a moment interval
of width comparable to $\sqrt{A(s)}$ has bounded length. Take
\[
 J=[x_1^0-\sqrt{A(s)},x_1^0+\sqrt{A(s)}].
\]
By $A(s)\le4s$, we have $\sqrt{A(s)}\le\delta s/2$ for all sufficiently
large $s$. Thus $J$ lies in the $\delta/2$-strip, where Step~1 gives
\[
 \int_J\frac{\dd x_1}{\sqrt{\merq(s,x_1)}}
      \le \frac{C_\delta |J|}{\sqrt{A(s)}}=2C_\delta.
\]
Since $\Ric\ge0$ and $|X_0|\le1$, the identity
\eqref{eq:basicsteadynormalization} gives
\[
 |\nabla \Scal|=2|\Ric(X_0,\cdot)|\le2|\Ric|\,|X_0|\le2\Scal.
\]
Since $\Scal>0$, we have $|\nabla\log \Scal|\le2$. Integrating along the
constant-angle lift of the meridian from $x_1^0$ to $x_1\in J$ gives
$\Scal(s,x_1)\ge c_\delta \Scal(s,x_1^0)$ for some $c_\delta>0$.
By Lemma~\ref{lem:allweightmass},
\[
 \frac1{\lambda_1}\ge
 \frac{1-e^{-s}}{\lambda_1}
 =\int_0^{s/\lambda_1} \Scal(s,x_1)\,\dd x_1
 \ge\int_J \Scal(s,x_1)\,\dd x_1
 \ge2c_\delta\sqrt{A(s)}\,\Scal(s,x_1^0).
\]
This proves $\Scal\le C_\delta A(s)^{-1/2}$ on the strip.

By \eqref{eq:meridianidentities},
\[
 \sheld=2-\partial_{x_1}\merq-\merq\partial_{x_1}\log \sola.
\]
Concavity and the two endpoint slopes give
$-2\varrho\le\partial_{x_1}\merq\le2$. Along the meridian at fixed $s$,
$|\partial_{x_1}|=\merq^{-1/2}$. Since $\sola=1-\Scal\ge a_0$, it follows that
\[
 \merq|\partial_{x_1}\log \sola|
   =\frac{\merq}{\sola}|\partial_{x_1}\Scal|
   \le\frac{\sqrt{\merq}}{a_0}|\nabla \Scal|
   \le C\sqrt{\merq}\,\Scal\le C_\delta,
\]
where the last inequality follows from $\merq\asymp_\delta A(s)$ and the scalar curvature bound just proved. Thus $|\sheld|\le C_\delta$
on the strip.
\end{proof}

We now prove a linear lower bound for $A(s)$ and the decay estimate $\Scal=O(F^{-1})$.
We take the angular cover so that boxes of the required size can be used for
every positive weight ratio.

\begin{lemma}\label{lem:raytypeI}
For either soliton in Theorem~\ref{thm:raycomparison}, there are
$C<\infty$ and $s_0>0$ such that, for $s\ge s_0$,
\[
 A(s)\ge C^{-1}s,\qquad
 C^{-1}m(s,x_1)\le \merq(s,x_1)\le C m(s,x_1),\qquad
 \max_{F=s}\Scal\le C/s.
\]
The estimates hold up to both endpoints of $I_s$.
\end{lemma}
\begin{proof}
\emph{Step 1. Metric and curvature on interior strips.}
On the angular cover of the free locus, use the chart of
Lemma~\ref{lem:basicquotientevolution} with the indices interchanged.
Take the soliton angle $\widetilde\eta$ and the transverse angle $\widetilde\theta$ to be
\[
 \widetilde\eta=\frac{\vartheta_2}{\lambda_2},\qquad
 \widetilde\theta=\vartheta_1-\lambda_1\widetilde\eta=-\theta/\varrho,
\]
where $\theta=\vartheta_2-\varrho\vartheta_1$ is the transverse
angle of Subsection~\ref{sec:toricradial}. Thus
$\vartheta_1=\widetilde\theta+\lambda_1\widetilde\eta$ and
$\vartheta_2=\lambda_2\widetilde\eta$, so $\partial_{\widetilde\eta}=Y_0$,
$\partial_{\widetilde\theta}=K_1$, and
\[
 x_1\,\dd\vartheta_1+x_2\,\dd\vartheta_2
   =s\,\dd\widetilde\eta+x_1\,\dd\widetilde\theta.
\]
Thus $(\widetilde\eta,\widetilde\theta)$ are dual to $(s,x_1)$. Completing the squares
in the two blocks of Lemma~\ref{lem:radialidentities}(\ref{item:radialgram})
gives
\[
 g=\frac{\dd s^2}{\sola}+\frac{(\dd x_1-\sheld\,\dd s)^2}{\merq}
      +\sola(\dd\widetilde\eta+\sheld\,\dd\widetilde\theta)^2+\merq\,\dd\widetilde\theta^2.
\]
The blocks are inverse to one another, so the metric determinant is
one and $\dd V_g=\dd s\,\dd x_1\,\dd\widetilde\eta\,\dd\widetilde\theta$.

On the $\delta$-strip of Lemma~\ref{lem:raygrowth}, we have
$a_0\le \sola\le1$, $\merq\asymp_\delta A(s)$ and $|\sheld|\le C_\delta$.
In particular $|\sheld|/\sqrt{\merq}$ is bounded since $A(s)\to\infty$.
Write
\[
 (\alpha_1,\alpha_2,\alpha_3,\alpha_4)
  =\left(\dd s,\frac{\dd x_1}{\sqrt{\merq}},\dd\widetilde\eta,\sqrt{\merq}\,\dd\widetilde\theta\right).
\]
In the completed squares, $\alpha_1$ and $\alpha_4$ are unchanged,
while the other two forms become
\[
 \beta_2=\alpha_2-\frac{\sheld}{\sqrt{\merq}}\alpha_1,\qquad
 \beta_3=\alpha_3+\frac{\sheld}{\sqrt{\merq}}\alpha_4.
\]
Conversely,
$\alpha_2=\beta_2+(\sheld/\sqrt{\merq})\alpha_1$ and
$\alpha_3=\beta_3-(\sheld/\sqrt{\merq})\alpha_4$.
The first change bounds $g$ above by a constant times
$\sum_i\alpha_i^2$, and the inverse change bounds
$\sum_i\alpha_i^2$ above by a constant times $g$. Hence
\[
 g\asymp_\delta
 \dd s^2+A(s)^{-1}\dd x_1^2+\dd\widetilde\eta^2+A(s)\,\dd\widetilde\theta^2.
\]

On the cover of the free locus, $(\widetilde\eta,\widetilde\theta)$ ranges over
$\mathbb R^2$, and boxes of arbitrary angular width project locally
isometrically to the soliton. Fix a point $p$ above
$(s,x_1^0)$ in the $\delta$-strip and set $A=A(s)$. On
\[
 \frac s2<s'<2s,\qquad
 \frac\delta2<\frac{x_1'}{s'}<\frac1{\lambda_1}-\frac\delta2,
\]
Lemma~\ref{lem:raygrowth} gives $A(s')\asymp A$. In the coordinates
\[
 \left(s',\frac{x_1'}{\sqrt A},\widetilde\eta,\sqrt A\,\widetilde\theta\right)
\]
we therefore have $\Lambda^{-2}g_{\rm Euc}\le g\le\Lambda^2g_{\rm Euc}$
for some $\Lambda=\Lambda(\delta)\ge1$, and the volume density is one.

Let $Q_u$ be the open coordinate cube centered at $p$ with half-side
$u$. A displacement of order $s$ in $x_1'$ corresponds to a displacement
of order $s/\sqrt A$ in the second coordinate. We take
$r=\gamma_\delta s/\sqrt A$ and fix $C>2\Lambda$. On $\overline Q_{Cr}$,
\[
 |x_1'-x_1^0|\le C\gamma_\delta s,\qquad
 |s'-s|\le C\gamma_\delta s/\sqrt A.
\]
Since $A\to\infty$, the second bound places $s'$ between $s/2$ and
$2s$ for large $s$. Moreover,
\[
 \left|\frac{x_1'}{s'}-\frac{x_1^0}s\right|
 \le\frac2s\left(|x_1'-x_1^0|+\frac{|s'-s|}{\lambda_1}\right)
 <\frac\delta2
\]
if $\gamma_\delta$ is sufficiently small. Thus the closed cube lies
in the larger strip.

Any curve from $p$ leaving $Q_{Cr}$ has Euclidean length at least
$Cr$ up to its first exit and hence $g$-length at least $Cr/\Lambda>2r$.
In particular, every curve from $p$ of length less than $r$ stays in
this chart and has Euclidean length less than $\Lambda r$.
Conversely, the straight segment from $p$ to any point of
$Q_{r/(2\Lambda)}$ has Euclidean length less than
$\sqrt4\,r/(2\Lambda)=r/\Lambda$, hence $g$-length less than $r$. Thus
\[
 Q_{r/(2\Lambda)}\subset B_{g(0)}(p,r)
 \subset\overline Q_{\Lambda r}\Subset Q_{Cr},\qquad
 \Vol_{g(0)}B_{g(0)}(p,r)\ge w_\delta r^4
\]
for some $w_\delta>0$.

Pull the eternal flow \eqref{eq:eternalsolitonflow} back by the
fixed covering map for $-r^2\le t\le0$. By Lemma~\ref{lem:strict}
and Proposition~\ref{prop:basiccurvature}, its curvature operator is
nonnegative. Since $\partial_tg=-2\Ric\le0$, we have $g(t)\ge g(0)$
and $B_{g(t)}(p,r)\subset B_{g(0)}(p,r)\Subset Q_{Cr}$ throughout $[-r^2,0]$.
The lifted eternal flow exists on this entire interval. Perelman's local
estimate, in the form of Cao--Zhu~\cite[Theorem~6.3.3(ii), p.~381]{CaoZhu},
applies to this possibly incomplete flow with the volume bound at time zero and
the curvature operator lower bound $-r^{-2}$ on the backward balls. Taking
$t_0=\bar\tau=1$ in that theorem gives
\[
 |\Rm|(p,0)\le\left(C+\frac{B}{\min\{1,\tau_0\}}\right)r^{-2},
\]
where $B,C,\tau_0$ depend only on $w_\delta$ and the dimension.
Consequently $\Scal(p)\le C_\delta r^{-2}\le C_\delta A(s)/s^2$.

\emph{Step 2. Linear growth of $A(s)$.}
Set $D(s)=\sola(s,2s)A(s)$. The diagonal lies in a fixed interior strip.
By parts~(\ref{item:radialgram}) and~(\ref{item:radialevolution}) of
Lemma~\ref{lem:radialidentities}, we have $\det H=\sola\merq/\lambda_2^2$ and
$\partial_s\log\det H|_\xi=\Scal/\sola$. Since
$\partial_s|_\xi=\partial_s|_{x_1}+\sheld\,\partial_{x_1}$, the formula
for $\sheld$ in \eqref{eq:meridianidentities} gives, at $x_1=2s$,
\[
 \begin{aligned}
 \frac{D'}{D}
   &=(\partial_s+2\partial_{x_1})\log(\sola\merq)\\
   &=(\partial_s+\sheld\partial_{x_1})\log(\sola\merq)
                 +(2-\sheld)\partial_{x_1}\log(\sola\merq)\\
   &=\frac{\Scal}{\sola}+A(s)\big[\partial_{x_1}\log(\sola\merq)\big]^2 .
 \end{aligned}
\]
By Lemma~\ref{lem:radialidentities}(\ref{item:radialendpoints}), $\merq$ is
concave with endpoint slopes $2$ and $-2\varrho$. Its tangent slope at $2s$ lies
between the slopes
of the chords from that point to the two endpoints. Hence
\[
 -\frac{A(s)}{(1/\lambda_1-2)s}
 \le \merq_{x_1}(s,2s)\le\frac{A(s)}{2s}.
\]
Along the meridian, $|\partial_{x_1}|=\merq^{-1/2}$. Thus
\eqref{eq:basicgradientbounds} and the curvature estimate of Step~1 give, on the diagonal,
\[
 |(\log \sola)_{x_1}|\le\frac{|\nabla \Scal|}{a_0\sqrt A}
       \le\frac{C\Scal}{\sqrt A}\le\frac{C\sqrt A}{s^2}.
\]
Since $A\le4s$, the two bounds yield
$|\partial_{x_1}\log(\sola\merq)|\le C/s$.
Substituting into the identity for $D'/D$ and using $D\asymp A$
gives $0\le D'\le CD^2/s^2$. Integrating $(1/D)'\ge-C/s^2$
from $s$ to $T$ gives
\[
 \frac1{D(s)}\le\frac1{D(T)}+C\left(\frac1s-\frac1T\right).
\]
Letting $T\to\infty$ and using $D(T)\ge a_0A(T)\to\infty$, we obtain
$A(s)\ge D(s)\ge C^{-1}s$.

The chords from $(2s,A(s))$ to the endpoints lie below the graph
of $\merq$, and the endpoint tangent lines lie above it. Therefore
\[
 A(s)\min\left\{\frac{x_1}{2s},
     \frac{s/\lambda_1-x_1}{(1/\lambda_1-2)s}\right\}
 \le \merq(s,x_1)\le\min\{2x_1,2\varrho(s/\lambda_1-x_1)\}.
\]
This proves $\merq(s,x_1)\asymp m(s,x_1)$ on $I_s$.

\emph{Step 3. Curvature near the facets.}
Fix $\epsilon>0$ with $4\epsilon<\min\{1/\lambda_1,1/\lambda_2\}$.
Near $x_1=0$, pass to the cover of $\{z_2\ne0\}$ on which only
$\vartheta_2$ is unwrapped. The collapsing angle $\vartheta_1$
retains period $2\pi$ so that the normal disk closes smoothly at its
center. The angle $\widetilde\theta=\vartheta_1-\lambda_1\widetilde\eta$ has the same
period on this cover.

On $0<x_1<2\epsilon s$, Step~2 gives $\merq\asymp x_1$.
The curvature estimate in the proof of Lemma~\ref{lem:raygrowth} gives
$0\le-\partial^2_{x_1 x_1}\merq\le C\Scal\le C$. Integrating from the left
endpoint, where $\merq_{x_1}=2$, and using $-2\varrho\le \merq_{x_1}\le2$ gives
\[
 |2-\merq_{x_1}|\le C\min\{x_1,1\}.
\]
By \eqref{eq:meridianidentities},
$\sheld=2-\merq_{x_1}-\merq(\log \sola)_{x_1}$. Consequently,
\[
 \frac{|\sheld|}{\sqrt{\merq}}
 \le\frac{|2-\merq_{x_1}|}{\sqrt{\merq}}+\sqrt{\merq}\,|(\log \sola)_{x_1}|
 \le C\frac{\min\{x_1,1\}}{\sqrt{x_1}}+\frac{|\nabla \Scal|}{a_0}
 \le C.
\]
The two coframe changes in Step~1 now give
\[
 g\asymp\dd s^2+\frac{\dd x_1^2}{x_1}
                 +x_1\,\dd\widetilde\theta^2+\dd\widetilde\eta^2 .
\]
With $u=\sqrt{2x_1}$ the middle terms are
$2\,\dd u^2+\frac12u^2\,\dd\widetilde\theta^2$. Thus the metric is uniformly
comparable to the Euclidean metric in
$(s,u\cos\widetilde\theta,u\sin\widetilde\theta,\widetilde\eta)$. These disk coordinates differ from
the normal disk coordinates of Definition~\ref{def:primitivefacetcoords} by a smooth rotation through
$-\lambda_1\widetilde\eta$, so the comparison extends by continuity across
the axis.

At the opposite facet interchange $(x_1,\vartheta_1,\lambda_1)$
and $(x_2,\vartheta_2,\lambda_2)$, unwrapping only $\vartheta_1$.
Since $\dd x_1=-\varrho\,\dd x_2$ at fixed $s$ and $Vs=1$, the new data are
\[
 \widetilde{\merq}=\frac{\merq}{\varrho^2},\qquad
 \widetilde{\sheld}=Vx_2=\frac{1-\lambda_1\sheld}{\lambda_2}.
\]
In particular, $\partial_{x_2}\widetilde{\merq}=-\merq_{x_1}/\varrho=2$ at $x_2=0$.
In these coordinates \eqref{eq:meridianidentities} reads
$\widetilde{\sheld}=2-\partial_{x_2}\widetilde{\merq}
-\widetilde{\merq}\,\partial_{x_2}\log \sola$. At $x_2=0$,
$\widetilde{\sheld}=0$ and $\sheld=1/\lambda_1$.
Here $\partial^2_{x_2 x_2}\widetilde{\merq}=\partial^2_{x_1 x_1}\merq$
at fixed $s$, so the same slope and gradient estimates give
$|\widetilde{\sheld}|/\sqrt{\widetilde{\merq}}\le C$. This yields the Euclidean
comparison on $x_2<2\epsilon s$.

For a center with $x_j\le\epsilon s$, the disk radius is at most
$\sqrt{2\epsilon s}$. Take $r=\gamma\sqrt s$ in the corresponding
Cartesian chart. For a fixed $C$ larger than twice the length
comparison constant, the cube $Q_{Cr}$ satisfies
\[
 |s'-s|\le C\gamma\sqrt s,\qquad
 \sqrt{2x_j'}\le\sqrt{2\epsilon s}+\sqrt2\,C\gamma\sqrt s.
\]
Choose $\gamma>0$ so that the second bound is less than
$\sqrt{3\epsilon s}$. For large $s$ we have $3s/4<s'<2s$, hence
$x_j'<2\epsilon s'$. The first-exit and straight-segment estimates
of Step~1 give compact containment of the time-zero ball in this
chart and a contained cube of half-side comparable to $r$.
The Euclidean comparison gives a volume lower bound $w r^4$ with
$w>0$ independent of the center and level. Pulling the eternal flow
back to the fixed cover of the corresponding axis neighborhood,
we again have compact containment of the backward balls. The same
local curvature estimate gives $\Scal\le C/r^2\le C/s$ on both smaller
caps. Their complement lies in a fixed interior strip, where Step~1
and $A(s)\le4s$ give the same bound.
\end{proof}

After division by $s$, the meridian coefficient $\merq(s,sv)$ approaches a
unique stationary profile. The error estimates up to the endpoints
will control the potential difference at the facets.

\begin{lemma}[Convergence to the stationary profile]\label{lem:rayprofile}
Let $(\mu,f_*)$ be the pair in Lemma~\ref{lem:stationarymeridian}
for the common weights in Theorem~\ref{thm:raycomparison}.
For either soliton the following estimates hold for all sufficiently
large $s$.
\begin{enumerate}[label=(\arabic*),ref=\arabic*]
\item\label{item:profilelog} \emph{Relative convergence.}
For $0<v<1/\lambda_1$,
\[
 \left|\log\frac{\merq(s,sv)}{s f_*(v)}\right|\le\frac Cs .
\]
\item\label{item:profileerrors} \emph{Pointwise error estimates.}
On the entire interval $I_s$,
\[
 \begin{aligned}
 |\merq(s,x_1)-s f_*(x_1/s)|&\le\frac{C m(s,x_1)}s,\\
 |\merq(s,x_1)-s f_*(x_1/s)|&\le\frac{C m(s,x_1)^2}s .
 \end{aligned}
\]
\item\label{item:profilederivative} \emph{Interior derivative estimate.}
For every $0<\delta<1/(2\lambda_1)$,
\[
 |\merq_{x_1}(s,x_1)-f_*'(x_1/s)|\le\frac{C_\delta}s
 \qquad\text{if }\quad \delta\le x_1/s\le1/\lambda_1-\delta .
\]
\end{enumerate}
\end{lemma}
\begin{proof}
\emph{Step 1. The rescaled equation and its error.}
By \eqref{eq:meridianidentities},
\[
 \merq_s=-2\merq_{x_1}-\merq^2\partial^2_{x_1 x_1}\log(\sola\merq).
\]
The change of variables $v=x_1/s$, $\rho=-\log s$ in
Definition~\ref{def:rayprofiles} puts all the meridians on a fixed
interval. Indeed, at fixed $s$,
\[
 \frac1s g_{I_s}=\frac{\dd x_1^2}{s \merq}=\frac{\dd v^2}{f(\rho,v)},
 \qquad \merq(s,x_1)=s f(\rho,v).
\]
When $x_1$ is fixed, $\partial_s\rho=-1/s$ and $\partial_s v=-v/s$.
Hence
\[
 \merq_s=f-f_\rho-vf_v,\qquad \merq_{x_1}=f_v,\qquad
 \partial^2_{x_1 x_1}\merq=s^{-1}\partial^2_{v v}f.
\]
Put $A_0(\rho,v)=\log \sola(s,sv)$. Substituting
$\log(\sola\merq)=A_0+\log s+\log f$ into the equation for $\merq$ gives
\[
 \begin{aligned}
 f_\rho&=f+(2-v)f_v+f^2\partial^2_{v v}\log f+fE,\\
 E&=f\partial^2_{v v}A_0=s\merq\partial^2_{x_1 x_1}\log \sola .
 \end{aligned}
\]
Setting $f_\rho=E=0$ gives the stationary equation in the proof of
Lemma~\ref{lem:stationarymeridian}. Put $z=\log(f/f_*)$. Dividing
the evolution equation by $f$ and the stationary equation by $f_*$,
then subtracting, gives
\[
 \begin{aligned}
 z_\rho
  &= (2-v)z_v+f\partial^2_{v v}z+(f-f_*)(\log f_*)''+E\\
  &= f\partial^2_{v v}z+(2-v)z_v-V_*(e^z-1)+E .
 \end{aligned}
\]
By Lemma~\ref{lem:stationarymeridian}(\ref{item:stationarypotential}),
$V_*\ge\kappa_*>0$. The zeroth-order term is negative at a positive
maximum of $z$ and positive at a negative minimum.

We claim that $|E|\le C/s$ on the whole interval. First fix $p$
with $F(p)=s$ and let $U=B_{g(0)}(p,2\sqrt s)$. Since
$|\nabla F|\le1$, we have $F\ge s-2\sqrt s\ge s/2$ on $U$ for
large $s$. The soliton diffeomorphisms in \eqref{eq:eternalsolitonflow} satisfy
\[
 \frac{\dd}{\dd u}F(\Phi_u x)=|X_0|^2(\Phi_u x)\ge0
 \qquad (u\ge0).
\]
Thus for $t\le0$ the points of $\Phi_{-t}(U)$ also satisfy $F\ge s/2$.
The curvature operator is nonnegative by Lemma~\ref{lem:strict} and
Proposition~\ref{prop:basiccurvature}. Thus Lemma~\ref{lem:raytypeI} gives
$|\Rm|\le C\Scal\le C/s$ there. Consequently the flow
$g(t)=\Phi_{-t}^*g$ has $|\Rm_{g(t)}|\le C/s$ on the fixed set $U$
for all $t\le0$.

Take a time interval $[-T,0]$ with $T$ a sufficiently small fixed
multiple of $s$. Since $g(-T)\ge g(0)$, the closed
$g(-T)$-ball of radius $\sqrt s$ about $p$ lies in $U$. These are
the initial ball and curvature bound for Shi's local derivative
estimates \cite[Theorem~1.4.2, pp.~192--193]{CaoZhu}. With curvature
bound $C/s$, radius $\sqrt s$ and elapsed time $T\asymp s$, the
second derivative estimate gives
\[
 |\nabla^2 \Scal|(p)\le C|\nabla^2\Rm|(p)
        \le\frac Cs\left(\frac1s+\frac1T+\frac Cs\right)
        \le\frac{C'}{s^2}.
\]
On $\Sigma_s=\{F=s\}$, the soliton equation and
\eqref{eq:basicgradientbounds} yield
\[
 |\mathrm{II}_{\Sigma_s}|\le\frac{|\Ric|}{\sqrt{\sola}}\le\frac Cs,
 \qquad
 |\nabla_{\Sigma_s}^2\Scal|
 \le|\nabla^2\Scal|+|\mathrm{II}_{\Sigma_s}|\,|\nabla \Scal|
 \le\frac C{s^2}.
\]

The block form \eqref{eq:actionanglemetric} shows that reflection
$\vartheta\mapsto2\vartheta^0-\vartheta$ is an isometry of $\Sigma_s$. The
constant-angle meridian $\vartheta=\vartheta^0$ is locally its fixed
curve, hence a geodesic of $\Sigma_s$. With arclength $\sigma$
increasing with $x_1$, we obtain
\[
 \dd\sigma=\frac{\dd x_1}{\sqrt{\merq}},\qquad
 |\partial^2_{\sigma \sigma}\Scal|\le C/s^2 .
\]
At $x_1=0$ the meridian extends smoothly across the center of the
first normal disk along a diameter. Indeed, for signed radius $r$
we have $x_1=r^2/2$ and $x_2=(s-\lambda_1r^2/2)/\lambda_2$, with
$\vartheta_2$ fixed. The half-turn $(z_1,z_2)\mapsto(-z_1,z_2)$
fixes the endpoint and reverses the signed radius, hence also the
signed arclength from that point. As it preserves $\Scal$, the restriction
of $\Scal$ is even in this arclength. At the other endpoint $x_2=r^2/2$
and $x_1=(s-\lambda_2r^2/2)/\lambda_1$. The second half-turn
$(z_1,z_2)\mapsto(z_1,-z_2)$ gives the same evenness there.
Thus $\Scal_\sigma=0$ at both endpoints.

Write $m=m(s,x_1)$. By Lemma~\ref{lem:raytypeI}, $\merq\asymp m$, so
the arclength from the endpoint at coordinate separation $m$ is
at most $C\int_0^m u^{-1/2}\,\dd u=2C\sqrt m$. Integrating from
that endpoint and using $\partial_\sigma=\sqrt{\merq}\,\partial_{x_1}$
gives
\[
 |\Scal_\sigma|\le\frac{C\sqrt m}{s^2},\qquad
 |\Scal_{x_1}|=\frac{|\Scal_\sigma|}{\sqrt{\merq}}\le\frac C{s^2}.
\]
Differentiating once more, we find
\[
 \partial^2_{\sigma \sigma}\Scal
   =\merq\partial^2_{x_1 x_1}\Scal+\frac12 \merq_{x_1}\Scal_{x_1}.
\]
The endpoint slopes and concavity from
Lemma~\ref{lem:radialidentities}(\ref{item:radialendpoints}) bound
$|\merq_{x_1}|$, so
$\merq|\partial^2_{x_1 x_1}\Scal|\le C/s^2$. Since $\sola=1-\Scal\ge a_0$,
\[
 \partial^2_{x_1 x_1}\log \sola
    =-\frac{\partial^2_{x_1 x_1}\Scal}{\sola}-\frac{\Scal_{x_1}^2}{\sola^2},
 \qquad
 |E|\le Cs\left(\frac1{s^2}+\frac{\merq}{s^4}\right)
       \le\frac{C'}s=C'e^\rho .
\]
Here $\merq\le Cs$, and the bound extends to the endpoints by smoothness.

\emph{Step 2. Comparison with the stationary profile.}
By Lemmas~\ref{lem:stationarymeridian} and~\ref{lem:raytypeI},
both $f$ and $f_*$ are comparable to $\min\{v,1/\lambda_1-v\}$.
Hence $|z|\le C_0$ uniformly for all sufficiently negative $\rho$.
By Lemma~\ref{lem:radialidentities}(\ref{item:radialendpoints}) and
Lemma~\ref{lem:stationarymeridian}(\ref{item:stationaryslopes}),
$f$ and $f_*$ have the same slopes at their simple zeros. Dividing
both functions by $v$ near the left endpoint and by $1/\lambda_1-v$
near the right one shows that $f/f_*$ extends smoothly with value
one at both endpoints. In particular,
\[
 z(\rho,0)=z(\rho,1/\lambda_1)=0.
\]

Set $Z(\rho)=\max_{[0,1/\lambda_1]}|z(\rho,\cdot)|$ and
$c_0=\kappa_* e^{-C_0}$. For $|z|\le C_0$,
\[
 \frac{e^z-1}{z}=\int_0^1 e^{tz}\,\dd t\ge e^{-C_0},
\]
with the quotient understood by continuity at zero. If $Z>0$,
all points realizing $Z$ lie in the interior. At a point where
$z=Z$ we have $z_v=0$ and $\partial^2_{v v}z\le0$, so
$z_\rho\le-c_0Z+Ce^\rho$. At a point where $z=-Z$ we have
$z_v=0$ and $\partial^2_{v v}z\ge0$, giving
$-z_\rho\le-c_0Z+Ce^\rho$.

The upper right Dini derivative $D^+Z$ is bounded by the largest
time derivative of $\pm z$ among the signs and points attaining
$Z(\rho)$. Indeed, choose maximizers at $\rho+h$ and use the same
sign and point to bound $Z(\rho)$ from below. Passing to a convergent
subsequence as $h\downarrow0$ gives the assertion by continuity of
$z_\rho$. If $Z=0$, then $z(\rho,\cdot)\equiv0$, so $z_\rho=E$
in the interior and $z_\rho=0$ at the endpoints. In all cases
\[
 D^+Z\le-c_0 Z+Ce^\rho .
\]
Since $Z$ is locally Lipschitz, integration with the factor
$e^{c_0\rho}$ gives, for $\rho_0<\rho$,
\[
 Z(\rho)\le e^{-c_0(\rho-\rho_0)}Z(\rho_0)
     +C\int_{\rho_0}^{\rho}e^{-c_0(\rho-\tau)}e^\tau\,\dd\tau .
\]
The bound $Z(\rho_0)\le C_0$ suffices to let $\rho_0\to-\infty$.
We obtain $Z(\rho)\le Ce^\rho/(1+c_0)$, which proves \textup{(\ref{item:profilelog})}.

\emph{Step 3. Pointwise and derivative estimates.}
Put $E_q(s,x_1)=\merq(s,x_1)-s f_*(x_1/s)$. Since
$E_q=s f_*(e^z-1)$ and $s f_*\asymp m$, Step~2 gives $|E_q|\le Cm/s$.
The bound $0\le-\partial^2_{x_1 x_1}\merq\le C\Scal$ from the proof of
Lemma~\ref{lem:raygrowth} and the estimate $\Scal\le C/s$ from Lemma~\ref{lem:raytypeI} give
\[
 |\partial^2_{x_1 x_1}E_q|
 \le |\partial^2_{x_1 x_1}\merq|+\frac1s|f_*''(x_1/s)|
 \le C\Scal+\frac Cs\le\frac{C'}s .
\]
At both endpoints $E_q=\partial_{x_1}E_q=0$ by the matching values and slopes.
Integrating twice from the nearer endpoint gives
$|E_q|\le(C'/s)\int_0^m(m-u)\,\dd u\le Cm^2/s$. This proves
\textup{(\ref{item:profileerrors})}. The quadratic bound controls
the difference of the reciprocal coefficients even near a facet.
Indeed, for $m>0$ the two estimates give
\[
 \left|\frac1{\merq}-\frac1{s f_*(x_1/s)}\right|
     =\frac{|E_q|}{\merq\,s f_*(x_1/s)}
     \le\frac Cs\min\left\{1,\frac1m\right\}.
\]

Fix $\delta$ as in \textup{(\ref{item:profilederivative})} and write
$I_\delta=[\delta,1/\lambda_1-\delta]$. On $I_{\delta/2}$,
Lemma~\ref{lem:raytypeI} gives $\merq\asymp m$. Together with the slope bound $-2\varrho\le\merq_{x_1}\le2$, this yields
$C_\delta^{-1}\le f\le C_\delta$ and $|f_v|\le C$. The same curvature estimate gives $|\partial^2_{v v}f|=s|\partial^2_{x_1 x_1}\merq|\le C$. In
the equation
of Step~1, $f^2\partial^2_{v v}\log f=f\partial^2_{v v}f-f_v^2$,
so $|f_\rho|\le C_\delta$ as well.

The equation for $z$ is therefore uniformly parabolic on this larger
strip, with a uniformly Lipschitz leading coefficient. Since $V_*$
is bounded there, the estimates for $E$ and $z$ in Steps~1 and~2 give
$|-V_*(e^z-1)+E|\le C_\delta e^\rho$. Consider the cylinders
\[
 Q=[\rho-1,\rho]\times I_{\delta/2},\qquad
 Q'=[\rho-1/2,\rho]\times I_\delta .
\]
Fix $p>3$. To localize the parabolic $W^{2,1}_p$ estimate
of \cite{KrylovParabolic}, take nested cylinders between $Q'$ and $Q$
with common terminal time $\rho$. On each pair of successive cylinders,
multiply $z$ by a cutoff equal to one on the smaller cylinder and
vanishing near the initial and lateral boundaries of the larger one.
If the spatial and initial time gaps are comparable to $h$, the cutoff
terms are bounded by $C_\delta(h^{-2}|z|+h^{-1}|z_v|)$. Spatial
interpolation bounds $h^{-1}\|z_v\|_{L^p}$ on the larger cylinder by
$\epsilon\|\partial^2_{v v}z\|_{L^p}+C_{\delta,p,\epsilon}h^{-2}\|z\|_{L^p}$.
Choose $\epsilon$ so that the coefficient of the $W^{2,1}_p$ norm
on the larger cylinder is at most $1/8$. Iterating with gaps proportional
to $2^{-j}$ and using $\sum_{j\ge0}8^{-j}4^j<\infty$ gives
\[
 \|z\|_{W^{2,1}_p(Q')}
 \le C_{\delta,p}\bigl(\|z\|_{L^p(Q)}
       +\|-V_*(e^z-1)+E\|_{L^p(Q)}\bigr)
 \le C_{\delta,p}'e^\rho .
\]
In one space dimension the parabolic Sobolev embedding for $p>3$ \cite{LiebermanParabolic}
bounds the spatial derivative up to the terminal time. Hence
$|z_v(\rho,v)|\le C_\delta e^\rho$ on $I_\delta$. Differentiating
$f=f_*e^z$ now gives
\[
 \merq_{x_1}(s,sv)-f_*'(v)
       =f_*'(v)(e^z-1)+f_*(v)e^zz_v ,
\]
which proves \textup{(\ref{item:profilederivative})}.
\end{proof}

The common leading profile cancels in the potential difference.
We subtract one affine function, independent of $s$, so that the difference
solves the same comparison equation throughout the end.

\begin{lemma}\label{lem:rayaffine}
For the two potentials in Theorem~\ref{thm:raycomparison}, affine
functions can be subtracted so that their difference $w$ satisfies
\[
 \mathcal Lw=\sum_{\alpha,\beta\in\{s,x_1\}}\mathsf A^{\alpha\beta}\partial^2_{\alpha \beta}w
            +\partial_s w+2\partial_{x_1}w=0,\qquad
 \mathsf A=\int_0^1((1-t)\DD^2U_1+t\DD^2U_2)^{-1}\,\dd t,
\]
where we write $U_i$ for $\widetilde U_i$ and take derivatives in $(s,x_1)$.
For large $s$,
\[
 |w_{x_1}|\le\frac Cs\left(1+\log\frac{s}{\lambda_1\max(1,m)}\right),
 \qquad \operatorname{osc}_{F=s}w\le C.
\]
On each fixed interior strip, $|w_s|+|w_{x_1}|\le C_\delta/s$.
\end{lemma}
\begin{proof}
Choose the affine terms of the two symplectic potentials so that
the constants in their steady equations agree.
Lemma~\ref{lem:radialidentities}(\ref{item:radialgram}) gives, in the adapted
coordinates, $\partial^2_{s x_1} U=-\sheld/\merq$ and $\partial^2_{x_1 x_1}
U=1/\merq$.
Combining these formulas with the last identity in
\eqref{eq:meridianidentities} gives $\partial^2_{s x_1}
U+2\partial^2_{x_1 x_1} U=\partial_{x_1}\log(\sola\merq)$.
The two solitons have the same pair $(\mu,f_*)$ by
Lemma~\ref{lem:stationarymeridian}, and $f_*'(2)=\mu f_*(2)$.
By parts~(\ref{item:profileerrors}) and~(\ref{item:profilederivative})
of Lemma~\ref{lem:rayprofile}, we have $\merq_i(s,2s)=s f_*(2)+O(1)$
and $(\merq_i)_{x_1}(s,2s)=f_*'(2)+O(s^{-1})$. Together with
$|(\sola_i)_{x_1}|=O(s^{-2})$ from the meridian estimate for $\Scal_{x_1}$ in its proof, this gives
\[
 \frac{\dd}{\dd s}(U_i)_{x_1}(s,2s)
       =\partial_{x_1}\log(\sola_i\merq_i)(s,2s)
       =\frac{\mu}{s}+O(s^{-2}).
\]
The common leading term cancels in $Z_0=U_2-U_1$, so
$A_\infty=\lim_{s\to\infty}(Z_0)_{x_1}(s,2s)$ exists.
Subtracting the two steady equations with their constants matched and applying
the log-determinant linearization in the proof of
Lemma~\ref{lem:comparisoncaplift} in the adapted coordinates gives $\mathcal L
Z_0=0$. Now subtract the fixed affine function $A_\infty(x_1-2s)$ from $Z_0$.
Its Hessian vanishes and the drift $\partial_s+2\partial_{x_1}$ annihilates
this function, so the normalized difference $w$ still solves $\mathcal Lw=0$.

The reciprocal coefficient estimate in the proof of
Lemma~\ref{lem:rayprofile} gives, for $m>0$,
\[
 |\partial^2_{x_1 x_1}w|=\left|\frac1{\merq_2}-\frac1{\merq_1}\right|
     \le\frac Cs\min\left\{1,\frac1m\right\}.
\]
Integrating the $O(s^{-2})$ bound for the derivative of
$(Z_0)_{x_1}(s,2s)$ from $s$ to infinity gives
\[
 |w_{x_1}(s,2s)|=|(Z_0)_{x_1}(s,2s)-A_\infty|\le C/s .
\]
Integrate first from $2s$ to the midpoint $s/(2\lambda_1)$.
There $m\ge s\min\{2,1/\lambda_1-2\}$ throughout, so this part
contributes at most $C/s$. From the midpoint to $x_1$, the distance
$m$ to the nearer endpoint decreases at unit speed. Thus for large $s$,
\[
 \begin{aligned}
 |w_{x_1}(s,x_1)|
 &\le\frac Cs\left(1+\int_{m(s,x_1)}^{s/(2\lambda_1)}
                    \min\{1,1/u\}\,\dd u\right)\\
 &\le\frac{C'}s\left(1+\log\frac{s}{\lambda_1\max\{1,m(s,x_1)\}}\right).
 \end{aligned}
\]
Here the integral up to $u=1$ contributes at most one, and the
remaining integral is logarithmic.

Since $w$ is torus invariant, its oscillation on $\{F=s\}$ equals
its oscillation on $I_s$. With $v=x_1/s$ we obtain
\[
 \begin{aligned}
 \operatorname{osc}_{F=s}w
 &\le\int_0^{s/\lambda_1}|w_{x_1}(s,x_1)|\,\dd x_1\\
 &\le\frac Cs\int_0^{s/\lambda_1}
       \left(1+\log\frac{s}{\lambda_1\max\{1,m\}}\right)\dd x_1\\
 &\le C\int_0^{1/\lambda_1}
       \left(1+\log\frac1{\lambda_1\min\{v,1/\lambda_1-v\}}\right)\dd v\\
 &=\frac{2C}{\lambda_1}\int_0^{1/2}(1-\log t)\,\dd t
 \le C' .
 \end{aligned}
\]
In the last equality we used symmetry about the midpoint and set
$t=\lambda_1v$ on the left half. Both endpoint singularities are
integrable, so the bound is independent of $s$.

The same calculation on a subinterval gives a uniform modulus of
continuity. Let $h=|v_1-v_2|$ with $0<h\le1/2$. On either half of
the interval the integrand increases toward the adjacent endpoint.
Thus each half contributes at most the integral over an interval of
length $h$ adjacent to that endpoint. It follows that
\[
 |w(s,sv_1)-w(s,sv_2)|
 \le 2C\int_0^h\bigl(1-\log(\lambda_1 v)\bigr)\,\dd v
 \le C'h(1+|\log h|).
\]

Subtracting the first identities in
\eqref{eq:meridianidentities} gives
$w_s+2w_{x_1}=\log(\sola_2\merq_2)-\log(\sola_1\merq_1)=O(1/s)$ by
Lemma~\ref{lem:rayprofile}(\ref{item:profilelog}) and the scalar
curvature bound in Lemma~\ref{lem:raytypeI}. The affine terms preserve
the equality of the constants in the steady equations. Thus
$|w_s|+|w_{x_1}|\le C_\delta/s$
on fixed interior strips.
\end{proof}

We first apply the maximum principle on compact sublevels. This
gives a uniform bound for the difference of the potentials and
determines the oscillation of every blow-down limit.

\begin{lemma}\label{lem:raybounds}
The function $w$ in Lemma~\ref{lem:rayaffine} is bounded on the closed
moment quadrant. For every $s>0$,
\[
 \operatorname{osc}_{F=s}w=\operatorname{osc}_{F\le s}w .
\]
In particular, the level oscillation is nondecreasing in $s$ and
converges to the oscillation of $w$ on the whole quadrant.
\end{lemma}
\begin{proof}
We verify that $w$ satisfies the equation of
Lemma~\ref{lem:comparisoncaplift} in the original moment coordinates.
The linear change $x\mapsto(s,x_1)$ has matrix
$B=\bigl(\begin{smallmatrix}\lambda_1&\lambda_2\\1&0\end{smallmatrix}\bigr)$.
Each Hessian in the new coordinates is
$(B^{-1})^T\DD_x^2 U_i B^{-1}$. Inverting the interpolated Hessian
and averaging gives $\mathsf A=BAB^T$, with $A$ as in
Lemma~\ref{lem:comparisoncaplift}. Thus
\[
 \tr\bigl(\mathsf A\DD^2_{(s,x_1)}w\bigr)=\tr(A\DD_x^2 w).
\]
Since $2(\lambda_1+\lambda_2)=1$, the drift
$2(\partial_{x_1}+\partial_{x_2})$ becomes
$\partial_s+2\partial_{x_1}$ in $(s,x_1)$. Hence
Lemma~\ref{lem:rayaffine} gives $\mathcal L_A w=0$.

Both potentials have the boundary expansion \eqref{eq:primitiveboundary},
and their tangential Hessians are positive by the metric argument
following the statement of Lemma~\ref{lem:comparisoncaplift}.
Applying that lemma to $w$ and $-w$ shows that the maximum and
minimum on $\{F\le s\}$ are attained on $\{F=s\}$. This proves the
equality of oscillations. The sublevels increase to the whole quadrant,
and Lemma~\ref{lem:rayaffine} bounds the level oscillations uniformly
for large $s$. Thus $|w(x)-w(0)|\le C$ for every $x$, and the result
follows.
\end{proof}

After rescaling, the comparison equation reduces in the limit to
the angular heat equation. The equation for $f_*$ puts the angular
operator in divergence form. We use this to show that the spatial
oscillation of a bounded solution cannot stay bounded away from zero.

\begin{lemma}[Weighted energy for the angular heat equation]\label{lem:angularheat}
Let $W$ be bounded and continuous on $\mathbb R\times[0,\lambda_1^{-1}]$
and smooth in the interior. Suppose that for every $\tau\in\mathbb R$ and $0<v<\lambda_1^{-1}$,
\[
 \partial_\tau W=D_{f_*}W,\qquad
 |W_v(\tau,v)|\le C\bigl(1+|\log\min\{v,\lambda_1^{-1}-v\}|\bigr).
\]
Set $\omega(v)=e^{-\mu v}$ and
$E(\tau)=\int_0^{\lambda_1^{-1}}\omega(v)W(\tau,v)^2\,\dd v$.
For any $\tau_1<\tau_2$,
\begin{equation}\label{eq:angularenergy}
 E(\tau_2)+2\int_{\tau_1}^{\tau_2}\int_0^{\lambda_1^{-1}}
       \omega f_*|W_v|^2\,\dd v\,\dd\tau=E(\tau_1).
\end{equation}
In particular,
\[
 \liminf_{\tau\to\infty}\operatorname{osc}_{[0,\lambda_1^{-1}]}
                  W(\tau,\cdot)=0.
\]
\end{lemma}
\begin{proof}
The identity $f_*'-\mu f_*=2-v$ in Definition~\ref{def:rayprofiles}
gives $(\omega f_*)'=(2-v)\omega$. Hence
\[
 \omega\partial_\tau W=\omega D_{f_*}W
   =\partial_v(\omega f_*W_v).
\]
Multiply by $2W$ and integrate by parts on
$[\delta,\lambda_1^{-1}-\delta]$ to obtain
\[
 \frac{\dd}{\dd\tau}\int_\delta^{\lambda_1^{-1}-\delta}\omega W^2\,\dd v
 +2\int_\delta^{\lambda_1^{-1}-\delta}\omega f_*|W_v|^2\,\dd v
 =2\bigl[\omega f_*W W_v\bigr]_\delta^{\lambda_1^{-1}-\delta}.
\]
By Lemma~\ref{lem:stationarymeridian}(\ref{item:stationaryconcavity}),
$f_*$ vanishes linearly at both endpoints. Since $W$ is bounded,
the boundary term has absolute value at most $C\delta(1+|\log\delta|)$ uniformly in $\tau$. Integrate
from $\tau_1$ to $\tau_2$ and then let $\delta\downarrow0$.
The boundary term tends to zero, and monotone convergence gives
\eqref{eq:angularenergy}.

Suppose that the oscillation is at least $b>0$ for all sufficiently
large $\tau$. The bound for $|W_v|$ is integrable in $v$ and independent
of $\tau$. We may therefore choose $0<\delta<\lambda_1^{-1}/2$ so that
the oscillation on each of $[0,\delta]$ and
$[\lambda_1^{-1}-\delta,\lambda_1^{-1}]$ is at most $b/4$ at every time.
Restricting to the middle interval decreases the oscillation by at
most $b/2$. Hence, by Cauchy--Schwarz,
\[
 \frac b2\le
 \operatorname{osc}_{[\delta,\lambda_1^{-1}-\delta]}W(\tau,\cdot)
 \le
 \left(\int_\delta^{\lambda_1^{-1}-\delta}
              \frac{\dd v}{\omega f_*}\right)^{1/2}
 \left(\int_0^{\lambda_1^{-1}}\omega f_*|W_v|^2\,\dd v\right)^{1/2}.
\]
The first integral is finite since $f_*>0$ in the interior.
The second integral is therefore bounded below by a positive constant
for all sufficiently large $\tau$. This contradicts
\eqref{eq:angularenergy} as $\tau_2\to\infty$, since $E\ge0$.
\end{proof}

\begin{proof}[Proof of Theorem~\ref{thm:raycomparison}]
Let $w$ be the difference of the two symplectic potentials after
the affine normalization of Lemma~\ref{lem:rayaffine}. By
Lemma~\ref{lem:raybounds}, the limit
\[
 b=\lim_{s\to\infty}\operatorname{osc}_{F=s}w
\]
is the oscillation of $w$ on the whole quadrant. We show that a
blow-down limit solves the angular heat equation and has spatial
oscillation $b$ at every time. Lemma~\ref{lem:angularheat} will then
give $b=0$.\par

\emph{Step 1. Compactness of the rescaled differences.}
In the adapted coordinates $(s,x_1)$, Lemma~\ref{lem:rayaffine} gives
\[
 \sum_{\alpha,\beta\in\{s,x_1\}}\mathsf A^{\alpha\beta}
      \partial^2_{\alpha \beta}w+w_s+2w_{x_1}=0
\]
on the free locus. For $r>0$ set
\[
 s=r\sigma,\qquad x_1=r\sigma v,\qquad
 W_r(\sigma,v)=w(r\sigma,r\sigma v),
 \qquad \sigma>0,\quad 0\le v\le\lambda_1^{-1}.
\]
By Lemma~\ref{lem:raybounds}, $|W_r|\le C$ independently of $r$.
Fix a slab $[\sigma_1,\sigma_2]\times[0,\lambda_1^{-1}]$ with
$0<\sigma_1<\sigma_2<\infty$. For large $r$,
Lemma~\ref{lem:rayaffine} gives
\[
 |\partial_\sigma W_r|=r|w_s+vw_{x_1}|\le C_\delta/\sigma
 \qquad\text{if }\delta\le v\le\lambda_1^{-1}-\delta .
\]
Moreover, $m(s,sv)=s\min\{v,\lambda_1^{-1}-v\}$. The estimate for
$w_{x_1}$ in the same lemma yields, on the whole open interval,
\begin{equation}\label{eq:rescaledangularbound}
 |\partial_v W_r|=s|w_{x_1}(s,sv)|
 \le C\bigl(1+|\log\min\{v,\lambda_1^{-1}-v\}|\bigr).
\end{equation}
The constant in \eqref{eq:rescaledangularbound} is independent of the slab.
Integrating as in Lemma~\ref{lem:rayaffine}, we obtain
\[
 |W_r(\sigma,v_1)-W_r(\sigma,v_2)|
 \le Ch(1+|\log h|),\qquad 0<h=|v_1-v_2|\le1/2 .
\]
For $0\le v\le\delta\le1/2$ and $\sigma,\sigma'$ in the slab,
comparison at the interior point $\delta$ gives
\[
 \begin{aligned}
 |W_r(\sigma,v)-W_r(\sigma',v)|
 &\le |W_r(\sigma,v)-W_r(\sigma,\delta)|\\
 &\quad+|W_r(\sigma,\delta)-W_r(\sigma',\delta)|\\
 &\quad+|W_r(\sigma',\delta)-W_r(\sigma',v)|\\
 &\le 2C\delta(1+|\log\delta|)
                 +C_{\delta,\sigma_1}|\sigma-\sigma'|.
 \end{aligned}
\]
At the right endpoint use $\lambda_1^{-1}-\delta$ in place of $\delta$.
Choosing first $\delta$ small and then $|\sigma-\sigma'|$ small
gives equicontinuity in $\sigma$ uniformly in $v$. Together with
the angular estimate this gives equicontinuity on the whole slab.

Given any sequence $r_i\to\infty$, apply the Arzel\`a--Ascoli theorem
on the slabs $[1/j,j]\times[0,\lambda_1^{-1}]$ and take a diagonal
subsequence. Along this subsequence,
\[
 W_{r_i}\longrightarrow W\quad\text{locally uniformly on }
                    (0,\infty)\times[0,\lambda_1^{-1}].
\]
The limit is bounded and continuous. For each fixed $\sigma>0$,
the convergence is uniform on the closed interval and $r_i\sigma\to\infty$.
Thus
\[
 \operatorname{osc}_{[0,\lambda_1^{-1}]}W(\sigma,\cdot)
 =\lim_{i\to\infty}\operatorname{osc}_{F=r_i\sigma}w=b .
\]

\emph{Step 2. The limiting operator.}
As in Lemma~\ref{lem:rayaffine}, write $U_i$ for the potentials in
$(s,x_1)$ and take Hessians in these coordinates.
By Lemma~\ref{lem:radialidentities}(\ref{item:radialgram}),
\[
 \DD^2 U_i=
 \begin{pmatrix}
  \sola_i^{-1}+\sheld_i^2/\merq_i&-\sheld_i/\merq_i\\
  -\sheld_i/\merq_i&1/\merq_i
 \end{pmatrix}.
\]
The common weights determine the same stationary profile $f_*$
by Lemma~\ref{lem:stationarymeridian}. On each fixed interior
angular strip, Lemmas~\ref{lem:raygrowth}, \ref{lem:raytypeI}
and~\ref{lem:rayprofile}(\ref{item:profileerrors}) give
\[
 \sola_i=1-\Scal_i=1+O(s^{-1}),\qquad \sheld_i=O(1),\qquad
 \merq_i(s,sv)=s f_*(v)+O(1).
\]
Since $f_*$ is bounded below by a positive constant on the strip,
$\merq_i\asymp s$ there. Thus
\[
 \frac1{\merq_i}-\frac1{s f_*(v)}
       =\frac{s f_*(v)-\merq_i}{\merq_i\,s f_*(v)}=O(s^{-2}).
\]
It follows that
\[
 \DD^2 U_i=
 \begin{pmatrix}
  1+O(s^{-1})&O(s^{-1})\\
  O(s^{-1})&\displaystyle\frac1{s f_*(v)}+O(s^{-2})
 \end{pmatrix}.
\]
The same expansion holds for $G_t=(1-t)\DD^2 U_1+t\DD^2 U_2$,
uniformly for $0\le t\le1$. In particular,
\[
 \det G_t=(1+O(s^{-1}))\left(\frac1{s f_*(v)}+O(s^{-2})\right)
             +O(s^{-2})
          =\frac1{s f_*(v)}+O(s^{-2}).
\]
Since $(\det G_t)^{-1}=s f_*(v)+O(1)$, the inverse formula gives
\[
 G_t^{-1}=\frac1{\det G_t}
 \begin{pmatrix}
 (G_t)_{22}&-(G_t)_{12}\\
 -(G_t)_{12}&(G_t)_{11}
 \end{pmatrix}
 =
 \begin{pmatrix}
 1+O(s^{-1})&O(1)\\
 O(1)&s f_*(v)+O(1)
 \end{pmatrix}.
\]
Averaging in $t$ as in Lemma~\ref{lem:rayaffine} yields
\[
 \mathsf A^{ss}=1+O(s^{-1}),\qquad
 \mathsf A^{s x_1}=O(1),\qquad
 \mathsf A^{x_1 x_1}=s f_*(v)+O(1).
\]
These estimates are uniform on each fixed interior strip.

Writing out the equation of Step~1, we have
\[
 \mathsf A^{ss}\partial^2_{s s}w
 +2\mathsf A^{s x_1}\partial^2_{s x_1}w
 +\mathsf A^{x_1 x_1}\partial^2_{x_1 x_1}w+w_s+2w_{x_1}=0 .
\]
Since $\sigma=s/r$ and $v=x_1/s$, the adapted derivatives are
\[
 \left.\partial_s\right|_{x_1}
    =\frac1r\left(\partial_\sigma-\frac v\sigma\partial_v\right),
 \qquad
 \left.\partial_{x_1}\right|_s=\frac1{r\sigma}\partial_v .
\]
In particular,
\[
 r(w_s+2w_{x_1})
    =\partial_\sigma W_r+\frac{2-v}{\sigma}\partial_v W_r .
\]
Applying the two operators once more, including their action on the
coefficients $1/\sigma$ and $v/\sigma$, gives
\[
 \begin{aligned}
 \partial^2_{x_1 x_1}w
 &=\frac1{r^2\sigma^2}\partial^2_{v v}W_r,\\
 \partial^2_{s x_1}w
 &=\frac1{r^2}\left(\frac1\sigma\partial^2_{\sigma v}W_r
       -\frac1{\sigma^2}\partial_v W_r
       -\frac v{\sigma^2}\partial^2_{v v}W_r\right),\\
 \partial^2_{s s}w
 &=\frac1{r^2}\left(\partial^2_{\sigma \sigma}W_r
       -\frac{2v}{\sigma}\partial^2_{\sigma v}W_r
       +\frac{v^2}{\sigma^2}\partial^2_{v v}W_r
       +\frac{2v}{\sigma^2}\partial_v W_r\right).
 \end{aligned}
\]
We evaluate $\mathsf A$ at $(r\sigma,r\sigma v)$.
Substituting the derivatives and multiplying by $r$ gives
\[
 \begin{aligned}
 0=\mathcal L_r W_r
 ={}&\frac{\mathsf A^{ss}}r\,\partial^2_{\sigma \sigma}W_r
   +\frac{2(\mathsf A^{s x_1}-v\mathsf A^{ss})}{r\sigma}
                                     \partial^2_{\sigma v}W_r\\
 &+\frac{\mathsf A^{x_1 x_1}-2v\mathsf A^{s x_1}+v^2\mathsf A^{ss}}
             {r\sigma^2}\,\partial^2_{v v}W_r\\
 &+\partial_\sigma W_r
   +\left(\frac{2-v}{\sigma}
          +\frac{2v\mathsf A^{ss}-2\mathsf A^{s x_1}}{r\sigma^2}\right)
                                  \partial_v W_r .
 \end{aligned}
\]
On compact subsets of $(0,\infty)\times(0,\lambda_1^{-1})$, the
coefficients of $\partial^2_{\sigma \sigma}$ and
$\partial^2_{\sigma v}$ are $O(r^{-1})$ by the preceding coefficient estimates. The angular
coefficient satisfies
\[
 \frac{\mathsf A^{x_1 x_1}-2v\mathsf A^{s x_1}+v^2\mathsf A^{ss}}
        {r\sigma^2}
   =\frac{r\sigma f_*(v)+O(1)}{r\sigma^2}
   \longrightarrow\frac{f_*(v)}{\sigma}.
\]
The first-order coefficients tend to $1$ and $(2-v)/\sigma$.
Among the second-order coefficients, only that of $\partial^2_{v v}$ has a
nonzero limit, since $\mathsf A^{x_1 x_1}$
grows linearly in $s$ while the other entries stay bounded.
Thus the formal limiting equation is
\[
 \partial_\sigma W+\sigma^{-1}D_{f_*} W=0,\qquad
 D_{f_*}=f_*\partial^2_{v v}+(2-v)\partial_v .
\]

\emph{Step 3. The angular heat equation.}
To pass to the limit using the locally uniform convergence in
Step~1, let a smooth function $\phi$ touch $W$ from above at an
interior point $p_0=(\sigma_0,v_0)$. Adding $\epsilon|p-p_0|^4$
to $\phi$ makes the contact strict and preserves its first and second
derivatives at $p_0$. On a sufficiently small closed ball about
$p_0$, let $p_i=(\sigma_i,v_i)$ maximize $W_{r_i}-\phi$.
Uniform convergence and strictness imply $p_i\to p_0$, so the
maximizers are interior for large $i$. At these points,
\[
 \DD W_{r_i}=\DD\phi,\qquad \DD^2 W_{r_i}\le\DD^2\phi .
\]
The second-order matrix of $\mathcal L_{r_i}$ is positive definite,
since it is obtained from $\mathsf A$ by the invertible coordinate
change and multiplication by $r_i>0$. Hence
\[
 0=\mathcal L_{r_i}W_{r_i}(p_i)\le\mathcal L_{r_i}\phi(p_i).
\]
By the locally uniform coefficient convergence of Step~2,
\[
 \bigl(\partial_\sigma\phi+\sigma^{-1}D_{f_*}\phi\bigr)(p_0)\ge0 .
\]
For a test function touching from below we use minima and obtain
the reverse inequality.

Set $\tau=-\log\sigma$ and write $W$ in the variables $(\tau,v)$.
Since $\partial_\tau=-\sigma\partial_\sigma$, multiplication by
$-\sigma$ gives $\partial_\tau\phi-D_{f_*}\phi\le0$ at an upper
contact and the reverse inequality at a lower contact. Thus
\[
 \partial_\tau W=D_{f_*}W
\]
in the viscosity sense on $\mathbb R\times(0,\lambda_1^{-1})$.
The diagonal extraction in Step~1 gives a single limit on $0<\sigma<\infty$, so
the equation holds for every real $\tau$.

To see that $W$ is smooth in the interior, fix a cylinder
$[\tau_-,\tau_+]\times[v_-,v_+]$ with
$0<v_-<v_+<\lambda_1^{-1}$. Here $f_*$ is smooth and bounded below by
a positive constant. The classical Dirichlet problem for this
uniformly parabolic equation with the continuous data of $W$ on the
initial and lateral boundaries has a solution $u$ continuous on
the cylinder and smooth in its interior by linear parabolic Dirichlet theory
\cite{LiebermanParabolic}. For $\epsilon>0$ put
\[
 u_\pm=u\pm\frac{\epsilon}{\tau_+-\tau}.
\]
If $W-u_+$ had a positive value, its positive maximum would occur
in the interior, since $W-u_+<0$ on the parabolic boundary and
$W-u_+\to-\infty$ as $\tau\uparrow\tau_+$. Adding this maximum to
$u_+$ gives an upper test function, contradicting
\[
 (\partial_\tau-D_{f_*})u_+=\frac{\epsilon}{(\tau_+-\tau)^2}>0 .
\]
The lower test with $u_-$ similarly gives $u_-\le W$. Letting
$\epsilon\downarrow0$ proves $W=u$ in the interior. Since the
cylinder was arbitrary, $W$ is smooth there for every real time.

\emph{Step 4. Weighted energy of the limit.}
It remains to verify the derivative estimate in
Lemma~\ref{lem:angularheat}. Fix $\tau\in\mathbb R$ and put
$\sigma=e^{-\tau}$. For $0<v_1<v_2<\lambda_1^{-1}$, integrate
\eqref{eq:rescaledangularbound} from $v_1$ to $v_2$ and pass to the
limit using the uniform convergence of $W_{r_i}(\sigma,\cdot)$. This gives
\[
 |W(\tau,v_2)-W(\tau,v_1)|
 \le C\int_{v_1}^{v_2}
       \bigl(1+|\log\min\{v,\lambda_1^{-1}-v\}|\bigr)\,\dd v .
\]
Dividing by $v_2-v_1$ and letting $v_2\downarrow v_1$ gives the
claimed bound because $W$ is smooth in the interior. The bound holds
with the same constant for every $\tau$.

For each fixed $\tau$, however large, $r_i e^{-\tau}\to\infty$ as
$i\to\infty$. Thus the oscillation in Step~1 equals $b$ at every time.
Applying Lemma~\ref{lem:angularheat} to the limit gives
\[
 b=\liminf_{\tau\to\infty}
       \operatorname{osc}_{[0,\lambda_1^{-1}]}W(\tau,\cdot)=0.
\]
By Lemma~\ref{lem:raybounds}, $w$ is constant.\par

The affine correction in Lemma~\ref{lem:rayaffine} is fixed and
the adapted coordinates are linear in $x$. Thus the original
symplectic potentials satisfy, for constants $b_0,b_1,b_2$,
\[
 U_2(x)-U_1(x)=b_1x_1+b_2x_2+b_0,\qquad
 \DD_x^2U_1=\DD_x^2U_2 .
\]
By \eqref{eq:actionanglemetric}, identifying equal moments and
angles preserves the metrics on the free loci. The Legendre
relation \eqref{eq:toricduality} gives
\[
 y^{(2)}=\DD_xU_2=\DD_xU_1+(b_1,b_2)=y^{(1)}+(b_1,b_2).
\]
Since $z_j=\exp(y_j+\sqrt{-1}\,\vartheta_j)$ in the global
Poincar\'e coordinates, this identification is
\[
 (z_1,z_2)\longmapsto(e^{b_1}z_1,e^{b_2}z_2).
\]
It extends across the axes and the tip to a torus-equivariant
biholomorphism of $\mathbb C^2$. The metric identity on the dense
free locus extends by continuity, so the map is a global isometry.
\end{proof}

The solitons of Cao and Apostolov--Cifarelli described in
Subsections~\ref{sec:caoray} and~\ref{sec:acray} realize the ray case
for every pair of normalized tip weights.

\begin{proposition}\label{prop:rayrepresentatives}
Every labelled positive weight vector with $\lambda_1+\lambda_2=1/2$ is realized
by a complete soliton with positive sectional curvature whose asymptotic cone is
a ray. The representative
is Cao's soliton for equal weights and an Apostolov--Cifarelli
soliton for unequal weights. After ordering the weights, the tip-weight ratio of
the Apostolov--Cifarelli solitons ranges over $(1,\infty)$.
\end{proposition}
\begin{proof}
For each example we use the torus action in
Subsection~\ref{sec:caoray} or~\ref{sec:acray}, which preserves $F$
and contains the flow of $Y_0$.
In the sector case, Theorem~\ref{thm:toricends} gives $H\le P$ for
a fixed positive definite matrix $P$. Thus every fixed torus Killing
field $K=c_1K_1+c_2K_2$ satisfies
\[
 |K|^2=\begin{pmatrix}c_1&c_2\end{pmatrix}H\binom{c_1}{c_2}
 \le\begin{pmatrix}c_1&c_2\end{pmatrix}P\binom{c_1}{c_2}.
\]
It suffices, therefore, to find one such field of unbounded length.

For equal weights, Cao's complete $U(2)$-invariant soliton has positive sectional
curvature \cite[Theorem~1.1]{Cao}. By symmetry and $\Scal(o)=1$,
$\lambda_1=\lambda_2=1/4$. Along $|z_1|=|z_2|$, formula
\eqref{eq:caorayfield} gives $|K_1-K_2|^2=2\rho\to\infty$ as
$\rho=x_1+x_2\to\infty$. Thus the cone is a ray.

For unequal weights, consider the Apostolov--Cifarelli solitons described in
Subsection~\ref{sec:acray}. They are complete and have positive sectional curvature
\cite[Corollary~1.3 and Appendix~A]{AC}. For fixed $0<v_0<1$,
\eqref{eq:acrayfield} gives a positive limit for $|K_2|^2/t$ as
$t\to\infty$ along $v=v_0$. Theorem~\ref{thm:toricends} again gives
a ray. By \eqref{eq:acrayweights} and the calculation following it,
the ratio $\varrho=\lambda_2/\lambda_1$ ranges over $(1,\infty)$. Since
$\lambda_1+\lambda_2=1/2$, the ratio determines both weights.
Interchanging the axes gives either labelling.
\end{proof}

\subsection{Uniqueness in the sector case}\label{sec:sector}\label{sec:matrixcalibration}
We compare two solitons with the same limiting Gram matrix. In
particular, when the aperture is $\pi/2$, we can compare the given
soliton with a product of two cigars.

\begin{theorem}
\label{thm:sectorcomparison}
Let $g_1,g_2$ be complete smooth toric gradient K\"ahler steady solitons on
$\mathbb C^2$ with positive Ricci curvature and the normalization
\eqref{eq:tipnormalization}. For each soliton, suppose there are global
holomorphic coordinates centered at the tip in which the torus acts
by coordinate rotations. Identify the two tori by matching the ordered
generators $K_j=\partial_{\vartheta_j}$, and suppose that the corresponding
tip weights $0<\lambda_1\le\lambda_2$ agree. Normalize both moment maps to
vanish at the tip and write $U_i$ for the symplectic potentials on the
common moment quadrant. Suppose
$H_i\le P$ for the same $P>0$, $P\lambda=2\boldsymbol{e}$, and
$\DD^2U_i-P^{-1}$ decays exponentially on every closed interior
moment cone of Definition~\ref{def:interiormomentcone}.
Then $U_2-U_1$ is affine, and there is a torus-equivariant
biholomorphic isometry between the two solitons.
\end{theorem}

\begin{proof}
For either soliton and each torus element $t$, the function
$F\circ t-F$ has parallel gradient by the soliton equation. Since
$\Ric>0$, this function is constant, and it vanishes at the tip.
Thus $X_0$ commutes with both rotations. Equivariance of its holomorphic
part $Z$ implies that the only possible monomial in the Taylor series
of $Z^j$ at the origin is $z_j$. Since $(\nabla X_0)_o=\Ric^\sharp(o)$,
we have $Z^j=\lambda_jz_j$ globally. Hence
$Y_0=\lambda_1K_1+\lambda_2K_2$. By \eqref{eq:phasehamiltonian},
$\dd F=-\iota_{Y_0}\omega=\lambda_1\dd x_1+\lambda_2\dd x_2$.
The normalization at the tip gives $F=\lambda\cdot x$.
By completeness and $\Ric>0$, the radial argument in
Proposition~\ref{prop:potentialgrowth} shows that $F$ is proper.
Hence the moment map $\mu$ is proper as well, and the proof of
Lemma~\ref{lem:globalmomentquadrant} gives $\mu(\mathbb C^2)=Q$.

We first normalize the affine parts of the potentials on interior
moment cones. Convexity will then bound their difference on the whole
quadrant, so that we can apply the quadratic barrier of
Lemma~\ref{lem:outerboundarycomparison}.

\begin{claim}[Common affine normalization]\label{claim:sectoraffine}
There are vectors $\alpha_i$ and constants $\gamma_i$ such that
$\widehat U_i=U_i-\alpha_i\cdot x-\gamma_i$ satisfy
\[
 \widehat U_i(x)=\frac12x^TP^{-1}x+O(e^{-\kappa F})
\]
on every closed interior moment cone, with $\kappa>0$ depending on
the cone. Both $\widehat U_i$ satisfy the steady equation with
constant $\log\det P^{-1}$.
\end{claim}
\begin{proof}
Put $V_i=U_i-\frac12x^TP^{-1}x$ and $p_r=(2r,2r)$, so $F(p_r)=r$.
Along the diagonal,
\[
 \frac{\dd}{\dd r}\DD V_i(p_r)
       =\DD^2 V_i(p_r)\binom{2}{2}=O(e^{-\kappa r}).
\]
The derivative is integrable at infinity, so $\DD V_i(p_r)$ has a
limit $\alpha_i$. Integrating from $r$ to infinity gives
$|\DD V_i(p_r)-\alpha_i|\le Ce^{-\kappa r}$. It follows that
\[
 \frac{\dd}{\dd r}\big(V_i(p_r)-\alpha_i\cdot p_r\big)
   =(\DD V_i(p_r)-\alpha_i)\cdot(2,2)=O(e^{-\kappa r}).
\]
A second integration gives
$V_i(p_r)-\alpha_i\cdot p_r=\gamma_i+O(e^{-\kappa r})$.

Fix a closed interior moment cone and choose $0<\epsilon<2$ so that
$x_j\ge\epsilon F$ there for $j=1,2$. For $x$ in this cone with
$F(x)=r$, the segment $[p_r,x]$ lies on $F=r$ and satisfies the
same two linear inequalities. Its length is $O(r)$ since
$0\le x_j\le r/\lambda_j$. Using the Hessian estimate on the cone
$\{x_j\ge\epsilon F,\ j=1,2\}$, Taylor's formula gives
\[
 \begin{aligned}
 |V_i(x)-\alpha_i\cdot x-\gamma_i|
 &\le |V_i(p_r)-\alpha_i\cdot p_r-\gamma_i|
       +|\DD V_i(p_r)-\alpha_i|\,|x-p_r|\\
 &\quad+\frac12|x-p_r|^2\sup_{[p_r,x]}|\DD^2V_i|\\
 &\le C(1+r^2)e^{-\kappa r}.
 \end{aligned}
\]
Decreasing $\kappa$ absorbs the polynomial factor.

By the calculation in Lemma~\ref{lem:radialidentities}(\ref{item:meridianequations}),
the steady equation in the variables $(x_1,x_2)$ is
\[
 \log\det\DD^2 U_i+2(\partial_{x_1}U_i+\partial_{x_2}U_i)=F+C_i.
\]
To obtain the volume identity \eqref{eq:basicweightedvolume} under these
hypotheses, observe that $\log\det g_i^{\mathrm H}+F$
in the original complex coordinates is pluriharmonic by the soliton
equation and invariant under the two rotations, hence constant by
the mean value property in each variable.
Since $P$ is symmetric and $P\lambda=(2,2)^T$, we have
\[
 2(P^{-1}x)_1+2(P^{-1}x)_2=(P\lambda)^TP^{-1}x
       =\lambda^Tx=F.
\]
Thus the quadratic part of $U_i$ contributes exactly $F$ to the
first-order term. At $p_r$, letting $r\to\infty$ and using
$\DD V_i(p_r)\to\alpha_i$ and $\DD^2 U_i(p_r)\to P^{-1}$ gives
\[
 C_i-2(\alpha_{i1}+\alpha_{i2})=\log\det P^{-1}.
\]
The left-hand side is the constant in the equation for $\widehat U_i$.
\end{proof}

Set $W=\widehat U_2-\widehat U_1$. Subtracting the two equations
and using the linearization in Lemma~\ref{lem:comparisoncaplift} gives
\[
 \mathcal L_A W=0,\qquad
 A=\int_0^1\big((1-t)\DD^2U_1+t\DD^2U_2\big)^{-1}\,\dd t .
\]
Inversion reverses the order of positive definite matrices. Thus
$H_i\le P$ gives $\DD^2 U_i=H_i^{-1}\ge P^{-1}$. The same lower
bound holds for every convex combination of the Hessians, so
inverting and averaging gives $0<A\le P$.

Set $V_i(x)=\widehat U_i(x)-\frac12x^TP^{-1}x$. Since
$\DD^2V_i=\DD^2U_i-P^{-1}\ge0$, for each interior $x$ the function
$t\mapsto V_i(tx)$ is convex on $(0,\infty)$ and continuous at $t=0$
by \eqref{eq:primitiveboundary}. Along this ray it tends to zero at
infinity by Claim~\ref{claim:sectoraffine}. A positive secant slope
would force linear growth at infinity, so $V_i(tx)$ is nonincreasing.
Consequently
\[
                        0\le V_i(x)\le V_i(0).
\]
Continuity extends the bound to the facets. It follows that
$W=V_2-V_1$ is bounded on the whole quadrant.

On $F=r$, putting $T=x_1-x_2$ gives
\[
 x_1=2r+2\lambda_2 T,\qquad x_2=2r-2\lambda_1 T.
\]
For $|T|\le r^{3/4}$ and $r$ large, both moments are at least $r$.
Thus the central segment in Figure~\ref{fig:sectorcomparisoncore} lies in
the fixed cone $\{x_j\ge F,\ j=1,2\}$, on which
Claim~\ref{claim:sectoraffine} gives $W\to0$ uniformly as $F\to\infty$.
Lemma~\ref{lem:comparisoncaplift} gives the facet conditions on $A$
and smoothness of $W$ up to the boundary. Apply
\eqref{eq:quadraticcomparison} with $d=0$ to $W$ and $-W$.
For each fixed $x$, this gives
\[
 |W(x)|\le
 \sup_{\{F=r,\ |T|\le r^{3/4}\}}|W|
     +C_xr^{-1/2}\sup_{\{F=r\}}|W|.
\]
The first term tends to zero by the interior estimate and the second
by boundedness. Hence $W=0$ on the closed quadrant.

Thus $U_2-U_1=\alpha\cdot x+\gamma$ for a constant vector $\alpha$
and a constant $\gamma$. By \eqref{eq:toricduality},
$\DD U_2=\DD U_1+\alpha$, so the map $z_j\mapsto e^{\alpha_j}z_j$
identifies the moment and angle coordinates. The equal Hessians give
the same action--angle metric by \eqref{eq:actionanglemetric}.
The map extends across the axes and the tip as a torus-equivariant
biholomorphic isometry.
\end{proof}

We now compare a soliton with a right-angle asymptotic cone to a
product of two cigars and determine $P$ for each acute aperture.

\begin{lemma}
\label{lem:matrixcalibration}
\label{lem:acutecalibration}
Let $(M^4,g,J,F)$ be a complete gradient K\"ahler steady soliton on
a connected complex surface with positive sectional curvature and
a sector asymptotic cone as in Theorem~\ref{thm:toricends}.
Then its aperture is acute.
For every labelled positive weight vector $\lambda$ with $\lambda_1+\lambda_2=1/2$ and every
$0<\beta<\pi/2$, there is exactly one positive-definite matrix $P$ satisfying
$P\lambda=2\boldsymbol{e}$ whose constant-metric quadrant has aperture $\beta$.
Its off-diagonal entry is negative.
\end{lemma}
\begin{proof}
Write $P=\left(\begin{smallmatrix}A&B\\ B&D\end{smallmatrix}\right)$.
Since $\cos\beta=-B/\sqrt{AD}$, Theorem~\ref{thm:toricends} gives
$B\le0$. If $B=0$, then $P\lambda=(2,2)^T$ gives
$A=2/\lambda_1$ and $D=2/\lambda_2$. By \eqref{eq:cigarproduct}
in Subsection~\ref{sec:cigar}, the product of cigars of scales $A,D$
has the same weights and limiting matrix. Its inverse Hessian is
bounded above by $P$, and its Hessian converges exponentially to
$P^{-1}$ on every closed interior moment cone. Theorem~\ref{thm:toricends}
gives the same estimates for the given soliton. Thus
Theorem~\ref{thm:sectorcomparison} identifies it with the product,
contrary to positivity of the mixed sectional curvatures.
Hence $B<0$ and the aperture is acute.

Conversely, fix the labelled weights. Solving $P\lambda=(2,2)^T$ gives
\[
 P=\begin{pmatrix}
 \dfrac{2-\lambda_2 B}{\lambda_1} & B\\[2mm]
 B & \dfrac{2-\lambda_1 B}{\lambda_2}
 \end{pmatrix},\qquad B<0.
\]
Both diagonal entries are positive and, since $\lambda_1+\lambda_2=1/2$,
\[
 \det P=\frac{4}{\lambda_1\lambda_2}
    -2B\left(\frac1{\lambda_1}+\frac1{\lambda_2}\right)
    =\frac{4-B}{\lambda_1\lambda_2}>0 .
\]
Thus $P$ is positive definite. The angle formula gives
\[
 \tan^2\beta=\frac{AD-B^2}{B^2}
   =\frac{\det P}{B^2}=\frac{4-B}{\lambda_1\lambda_2 B^2}.
\]
As $B$ increases from $-\infty$ to zero, the right-hand side increases
strictly from zero to infinity, since
\[
 \frac{\dd}{\dd B}\left(\frac{4-B}{B^2}\right)
        =\frac{B-8}{B^3}>0.
\]
Hence each acute aperture determines exactly one such matrix.
\end{proof}

\subsection{Proof of the main theorem}\label{sec:classificationproof}
By Proposition~\ref{prop:basiccurvature} and Lemma~\ref{lem:curvaturesplitting},
either $\Sec>0$ or the universal cover is a product of two curves,
each a flat complex line or a scaled Hamilton cigar. In particular,
the complex rank of $\Ric$ is constant. In ranks one and two we have
$\Scal>0$ and take $c=1$ by rescaling.

\emph{Rank zero.}
The universal cover is Euclidean $\mathbb C^2$. Since $\nabla^2 F=0$,
the lifted potential is a real linear function $\ell$ up to a constant.
Any discrete group $\Gamma$ of unitary affine isometries acting freely
and preserving $\ell$ gives such a quotient. For $\gamma(z)=Az+b$,
invariance means $\ell\circ A=\ell$ and $\ell(b)=0$, and freeness
requires $b\notin\operatorname{im}(I-A)$ for $\gamma\ne\Id$.
By lifting biholomorphic isometries, we see that two sets of
quotient data are equivalent precisely when a unitary affine map $H(z)=Bz+d$ satisfies
$H\Gamma H^{-1}=\Gamma'$ and $\ell'\circ B=\ell$.

\emph{Rank one.}
The Ricci kernel and its orthogonal complement are tangent to the
flat line and the cigar, respectively. Thus each deck transformation
preserves both factors and, by Subsection~\ref{sec:cigar}, has the form
$(w,z)\mapsto(\eta w,uz+a)$ with $\eta,u\in U(1)$.
If $u\ne1$, it fixes $(0,a/(1-u))$. If $u=1$ and $a=0$, it fixes
the origin. Hence projection to translations is injective, and proper
discontinuity on $\{0\}\times\mathbb C$ makes its image $\Lambda$
discrete. The action is therefore
\[
 (w,z)\longmapsto(\chi(a)w,z+a),\qquad a\in\Lambda ,
\]
where $\chi:\Lambda\to S^1$ is a character. Conversely every such
action is free and properly discontinuous. Two steady potentials differ
by a function with parallel gradient, which here lies in the flat factor.
Thus the potentials that descend to the quotient are $F_\sigma(w)+\ell(z)$ up to constants,
where $\ell$ is real linear and vanishes on $\Lambda$.
By Subsection~\ref{sec:cigar}, $c=4/\sigma+|\dd\ell|^2=1$. If
$\ell\ne0$, the potential has no critical point and $\max \Scal=4/\sigma<1$.
A lifted biholomorphic isometry preserves the cigar scale, rotates the
cigar and acts by $z\mapsto uz+d$ on the line. Conjugating the actions
and comparing potentials gives the necessary and sufficient conditions
\[
 \sigma=\sigma',\qquad u\Lambda=\Lambda',\qquad
 \chi'(ua)=\chi(a),\qquad \ell'(uz)=\ell(z)
\]
for some $u\in U(1)$ and all $a\in\Lambda$, $z\in\mathbb C$.

\emph{Rank two.}
By Lemma~\ref{lem:strict}, the surface is a product of two cigars
or has positive sectional curvature. For the product, Subsection~\ref{sec:cigar}
gives a proper potential with a unique tip, the coordinate torus action
and a right-angle asymptotic cone. The weights determine the two scales
up to interchange. In the positively curved case,
Propositions~\ref{prop:basictip} and~\ref{prop:potentialgrowth} give the
unique tip and properness of $F$. Theorems~\ref{thm:basicbryant}
and~\ref{thm:automatictoricity} identify the surface biholomorphically
with $\mathbb C^2$ and give the diagonal torus action preserving $F$.

Set $F(o)=0$. Since $\Scal(o)=1$, \eqref{eq:weightssum} gives $\lambda_1+\lambda_2=1/2$, and
the ordered ratio $\varrho$ determines both weights.
By Theorem~\ref{thm:toricends} and Lemma~\ref{lem:matrixcalibration},
the positively curved case gives a ray or an acute sector.
For a ray, Proposition~\ref{prop:rayrepresentatives} gives existence
for every $\varrho\ge1$ and Theorem~\ref{thm:raycomparison} gives uniqueness.
For an acute sector, Lemma~\ref{lem:matrixcalibration} determines $P$
from $(\beta,\varrho)$. Theorem~\ref{thm:toricends} gives the estimates
required for uniqueness by Theorem~\ref{thm:sectorcomparison}.
Existence follows from the final assertion of
Theorem~\ref{thm:sectorexistence}.

The aperture is an isometry invariant. In the positively curved case the tip is
the unique maximum of $\Scal$ by Proposition~\ref{prop:basictip}, and the scalar
curvature formula in Subsection~\ref{sec:cigar} gives the same property for the
product. An isometry therefore preserves the ordered Ricci eigenvalue ratio
there. Since $\Ric>0$ precludes
nonzero parallel fields, the potential is unique up to a constant.
\qed

\section{Construction of solitons with a prescribed sector at infinity}\label{sec:construction}
Throughout this section let
\[
 P=\begin{pmatrix}A&B\\ B&D\end{pmatrix}>0,\qquad
 4\boldsymbol{e}^TP^{-1}\boldsymbol{e}=1,\qquad
 \lambda=2P^{-1}\boldsymbol{e}
 =\frac{2}{AD-B^2}\begin{pmatrix}D-B\\ A-B\end{pmatrix}.
\]
The normalization fixes the scale of $P$ and gives $2(\lambda_1+\lambda_2)=1$.
After interchanging the coordinates we may assume $A\ge D$. Then
$\lambda_1\le\lambda_2$ and $B<\sqrt{AD}\le A$, so $\lambda_2>0$
and $\lambda_1$ has the sign of $D-B$. In particular, $0<B<D$ gives two positive weights,
$B=D$ gives a zero weight, and $D<B<\sqrt{AD}$ gives weights of
opposite signs.

We measure decay in $\rho=x_1+x_2$ since $F=\lambda\cdot x$ need not
be proper. We use the closed interior moment cones of
Definition~\ref{def:interiormomentcone}.

For diagonal $P$, the symplectic potential of the product of cigars
of scales $A,D$ is $\frac12x^TP^{-1}x+\Phi_A(x_1)+\Phi_D(x_2)$
by Appendix~\ref{sec:cigar}. For general $P$ we change only the
quadratic part, retaining the two one-variable terms that give the
logarithmic terms in \eqref{eq:primitiveboundary}.

\begin{definition}[Background potential and operator]
\label{def:matrixseed}
For $T>0$ and $x\ge0$, define the normalized one-variable potential by
\[
 \Phi_T(x)=-\frac12\int_x^\infty\log(1-e^{-2r/T})\,\dd r.
\]
The background potential on the moment quadrant is
\[
 U_0=\frac12x^TP^{-1}x+\Phi_A(x_1)+\Phi_D(x_2).
\]
Write
\[
 G_0=\DD_x^2U_0,\qquad H_0=G_0^{-1}.
\]
For a potential $U$ with $\DD_x^2U>0$ on the open quadrant, define
\[
 \mathcal S(U)=\log\det \DD_x^2U-\lambda\cdot x+2(\partial_{x_1}U+\partial_{x_2}U)
                         -\log\det P^{-1}.
\]
For the determinant computation, write
\[
 \tau_j=e^{-2x_j/P_{jj}},\qquad \theta=\frac{B^2}{AD},\qquad
 \eta=\tau_1\tau_2,\qquad Q=-\log(1-\theta\eta).
\]
The condition $\Phi_T(\infty)=0$ fixes the additive constants in $U_0$.
\end{definition}

For $\alpha\in\mathbb R^2$ and $b\in\mathbb R$,
\[
 \mathcal S(U+\alpha\cdot x+b)=\mathcal S(U)+2(\alpha_1+\alpha_2).
\]
Thus adding $a(x_1-x_2)+b$ preserves the steady equation. We fix this
affine freedom by the following condition at infinity.

\begin{definition}[End normalization]\label{def:endnormalization}
A symplectic potential $U$ for this $P$ is \emph{end-normalized} if
\[
 U-U_0\longrightarrow0\qquad(x_1+x_2\longrightarrow\infty)
\]
over the whole moment quadrant, including both facets.
\end{definition}

\begin{theorem}[Toric steady solitons with a prescribed sector at infinity]\label{thm:sectorexistence}
Let $P$ be any positive-definite symmetric matrix with
$4\boldsymbol{e}^TP^{-1}\boldsymbol{e}=1$ and set $\lambda=2P^{-1}\boldsymbol{e}$.
There exists a complete smooth toric gradient K\"ahler steady soliton
$g_P$ on standard $\mathbb C^2$. The two coordinate rotations have
least period $2\pi$. In moment coordinates normalized
by $x(0)=0$, the soliton potential satisfies
\[
 F=\lambda\cdot x,\qquad F(0)=0,\qquad \Scal+|\nabla F|^2=1.
\]
The scalar curvature is positive everywhere.
The Ricci eigenvalues at the origin are $\lambda_1,\lambda_2$.
The full asymptotic cone is the quadrant with constant metric $P^{-1}$
and aperture $\beta$ given by
\[
 \cos\beta=-\frac{B}{\sqrt{AD}},\qquad 0<\beta<\pi .
\]

The symplectic potential $U_P$ uniquely solves $\mathcal S(U_P)=0$
among potentials with positive definite Hessian on the open quadrant,
the boundary expansion \eqref{eq:primitiveboundary} and the end normalization of
Definition~\ref{def:endnormalization}. For some $a,C>0$,
\[
 |U_P-U_0|+|\DD_x^2(U_P-U_0)|\le Ce^{-a(x_1+x_2)}
\]
on the whole end, including both facets. The Gram matrix
$H_P=(\DD_x^2U_P)^{-1}$ extends continuously to the closed quadrant
and satisfies $H_P(x)<P$ for every $x$ in the closed quadrant. On each closed
interior moment cone, $\DD_x^2U_P$ converges exponentially to $P^{-1}$
as $x_1+x_2\to\infty$.

For $B<0$ the sectional curvature is positive. For $B=0$ the metric
is a product of two scaled Hamilton cigars. For $B>0$ the tangent--normal
holomorphic bisectional curvature is negative somewhere on each axis.
At the origin some pair of lines has positive bisectional curvature
since $\Scal(0)=1$.

In particular, for any $0<\lambda_1\le\lambda_2$ with
$\lambda_1+\lambda_2=1/2$ and any $0<\beta<\pi/2$, the matrix $P$
of Lemma~\ref{lem:matrixcalibration} gives a complete toric gradient
K\"ahler steady soliton on $\mathbb C^2$ with these tip weights,
aperture $\beta$ and positive sectional curvature.
\end{theorem}

We solve the scalar K\"ahler--Ricci flow between two barriers. Their
difference decays along the entire end. Inverting the Legendre map in
normal coordinates transfers this decay to the moment Hessian and
identifies the limiting cone. For $B<0$, nonnegative holomorphic
bisectional curvature passes from the background to the stationary
limit, and the acute angle excludes a product of cigars.

\subsection{Barriers for the steady equation}\label{sec:modelbarriers}
Differentiating the background potential gives
\[
 \Phi_T''(x)=\frac{e^{-2x/T}}{T(1-e^{-2x/T})},\qquad
 y_j=(\DD U_0)_j=(P^{-1}x)_j+
                    \frac12\log(1-e^{-2x_j/P_{jj}}).
\]
Near $x_j=0$, the derivative $y_j$ is the sum of $\frac12\log x_j$ and a term
that is smooth at $x_j=0$. The boundary expansion
\eqref{eq:primitiveboundary}, the positive tangential Hessians and
the periods $2\pi$ thus give a smooth metric $g_0$ across the axes
and the origin.
Write $\omega_0=g_0(J\cdot,\cdot)$ for its K\"ahler form. In traces
and determinants we identify a K\"ahler form with its Hermitian metric,
and $\Ric(\omega_0)$ denotes the Ricci form of $g_0$.
The norm $|\cdot|_{\omega_0}$ is induced by $g_0$. From $G_0\ge P^{-1}$
we obtain $H_0\le P$. Direct expansion gives
\[
 \frac{\det G_0}{\det P^{-1}}
    =\frac{1-\theta\tau_1\tau_2}{(1-\tau_1)(1-\tau_2)}.
\]
The logarithms of the denominator factors cancel against the facet
terms in $2(\partial_{x_1}U_0+\partial_{x_2}U_0)$, giving $\mathcal S(U_0)=-Q$. A rank-one perturbation gives a barrier on which
$\mathcal S$ is nonnegative and the Hessian remains positive definite.

\begin{lemma}\label{lem:modelbarriers}
Put $q_0=-\log(1-\theta)$ and $p_0=\boldsymbol{e}^T P\boldsymbol{e}$. Fix $\sigma=\sigma(P)>0$ such that
\[
 \sigma\le\min(2/A,2/D),\quad
 \sigma p_0\le\frac12,\quad q_0\sigma p_0\le\frac12.
\]
For $\zeta=e^{-\sigma(x_1+x_2)}$, $K=q_0/(2\sigma)$,
and $U_-=U_0-K\zeta$ one has
\[
 \frac34G_0\le \DD^2U_-\le G_0,\qquad
 \mathcal S(U_-)\ge\frac12q_0\zeta,\qquad \mathcal S(U_0)\le0.
\]
\end{lemma}
\begin{proof}
Since $\eta^m\le\eta$ for $m\ge1$, the logarithmic series gives
\[
 Q=\sum_{m\ge1}\frac{\theta^m\eta^m}{m}
   \le\eta\sum_{m\ge1}\frac{\theta^m}{m}=q_0\eta .
\]
The bound $\sigma\le\min(2/A,2/D)$ gives
$\eta=e^{-2x_1/A-2x_2/D}\le\zeta$. Differentiating the perturbation gives
\[
 2(\partial_{x_1}+\partial_{x_2})(-K\zeta)=4K\sigma\zeta,
 \qquad \DD_x^2(-K\zeta)=-K\sigma^2\zeta\,\boldsymbol{e}\boldsymbol{e}^T.
\]
The choice $K=q_0/(2\sigma)$ gives a first-order term $2q_0\zeta$,
while the Hessian term has one additional factor of $\sigma$.
Set $v=G_0^{-1/2}\boldsymbol{e}$. The matrix $G_0^{-1/2}(\DD_x^2U_-)G_0^{-1/2}=I-K\sigma^2\zeta vv^T$
has eigenvalues $1$ and $1-t$, where
\[
 t=K\sigma^2\zeta\,\boldsymbol{e}^TH_0\boldsymbol{e}
   \le\frac12 q_0\sigma p_0\zeta\le\frac14 .
\]
Here we used $H_0\le P$, $q_0\sigma p_0\le1/2$ and $\zeta\le1$. Thus
$\frac34G_0\le\DD_x^2U_-\le G_0$ and
$\det(\DD_x^2U_-)/\det G_0=1-t$. The bound $\sigma p_0\le1/2$ gives
$2t\le q_0\zeta/2$. Using $\log(1-t)\ge-2t$ and $\mathcal S(U_0)=-Q\le0$,
we conclude that
\[
 \mathcal S(U_-)=-Q+\log(1-t)+2q_0\zeta
     \ge -q_0\zeta-\frac12 q_0\zeta+2q_0\zeta
     =\frac12q_0\zeta .
\]
The perturbation is smooth in the moment variables, hence also in the
Cartesian coordinates of the normal disks along both facets and at the origin.
\end{proof}

\subsection{Long-time existence of the K\"ahler--Ricci flow}
\label{sec:modelfixedcharts}\label{sec:modelflowbounds}

For every $y\in\mathbb R^2$, the positive quadratic part and bounded
remainders make $U_0(x)-y\cdot x$ and $U_-(x)-y\cdot x$ coercive on the
closed quadrant. At $x_j=0$, the term $\frac12x_j\log x_j$ makes the
inward derivative tend to $-\infty$. The unique minimizers
$x_0(y)$ and $x_-(y)$ therefore lie in the interior. The same argument
on each open facet gives the full real range of the surviving logarithmic
coordinate. We use the same complex coordinates
$z_j=e^{y_j+\sqrt{-1}\vartheta_j}$ for both barriers.

Let $U$ be $U_0$ or $U_-$ and $u$ its Legendre dual. At a boundary
point write $U=\frac12\sum_{j\in I}x_j\log x_j+h$ as in
\eqref{eq:primitiveboundary}. Since $y=\DD_x U$,
\[
 |z_j|^2=x_j e^{1+2\partial_{x_j}h}\quad(j\in I),\qquad
 y_i=\partial_{x_i}h\quad(i\notin I).
\]
At the boundary point the Jacobian of this change of variables is
block triangular. The normal block is positive diagonal, and the
tangential block, when present, is positive by the formula for $G_0$
and Lemma~\ref{lem:modelbarriers}. Thus the moments are smooth functions
of the squared normal radii and the remaining logarithmic coordinates.
Since
\[
 u=x\cdot\DD_xU-U=\frac12\sum_{j\in I}x_j+x\cdot\DD_xh-h,
\]
both $u_0$ and $u_-$ extend smoothly across the axes and the origin.
For $j\in I$ the coefficient $\partial_{|z_j|^2}u=x_j/(2|z_j|^2)$
has a positive limit. Together with tangential positivity this gives
smooth K\"ahler metrics on $\mathbb C^2$.

\begin{lemma}\label{lem:modelcharts}
The background metric $g_0$ and its K\"ahler form $\omega_0$ have the
following properties.
\begin{enumerate}[label=(\arabic*),ref=\arabic*]
\item\label{item:modelcoordinatecharts}
There are translated logarithmic charts on angular covers of the
interior, holomorphic charts along the axes, and Cartesian charts
near the origin. Write $x_0=(x_{1,0},x_{2,0})$ for the background moments.
Outside a fixed neighborhood of the origin, take a chart centered at $(0,s)$ with $s\ge s_0>0$ and keep $s$ fixed. Translate the
surviving angle so that $\vartheta_2=0$ at the center and choose the
local branch $w_2=y_2+\sqrt{-1}\,\vartheta_2$. With
$y_2(0,s)=\partial_{x_2}U_0(0,s)$, the holomorphic coordinates and
their real variables are
\begin{equation}\label{eq:modelaxischart}
 \begin{aligned}
 \xi_1&=e^{-(P^{-1})_{12}s}z_1,
 &\qquad \xi_2&=w_2-y_2(0,s),\\
 q&=|\xi_1|^2=e^{-2(P^{-1})_{12}s}e^{2y_1},
 &\qquad \operatorname{Re}\xi_2&=y_2-y_2(0,s).
 \end{aligned}
\end{equation}
Fixing the surviving angle leaves the variables
$(\xi_1,\operatorname{Re}\xi_2)$. A torus-invariant function depends
only on $(q,\operatorname{Re}\xi_2)$, where $q$ is the squared modulus
of the normal coordinate. Interchanging the indices gives the chart
centered at $(s,0)$.

On smaller domains of fixed size, $g_0$ is uniformly
equivalent to the Euclidean metric. The entries of the metric and its inverse, together with
their derivatives of every fixed order, are uniformly bounded.
In particular, $g_0$ has uniformly bounded curvature.
\item\label{item:modeldistortion}
For $h\in\mathbb R^2$, let $T_h(z_1,z_2)=(e^{h_1}z_1,e^{h_2}z_2)$.
For each $L<\infty$ there is $C_L$ such that
$C_L^{-1}g_0\le T_h^*g_0\le C_Lg_0$ whenever $|h|\le L$.
\item\label{item:modelvectorfield}
The field $X_0=\sum_j\lambda_j\partial_{y_j}$ is complete and satisfies
$|X_0|_{\omega_0}+|\mathcal L_{X_0}\omega_0|_{\omega_0}\le C$.
\item\label{item:modelexhaustion}
The function $\rho_0=x_{1,0}+x_{2,0}$ is a smooth proper exhaustion with bounded
gradient and Hessian with respect to $g_0$.
\end{enumerate}
\end{lemma}
\begin{proof}
To prove~(\ref{item:modelcoordinatecharts}), first suppose both moments exceed
a fixed positive threshold. The formula
\[
 G_0=P^{-1}+\operatorname{diag}\bigl(\Phi_A''(x_1),\Phi_D''(x_2)\bigr)
\]
gives uniform upper and lower metric bounds and bounds on all
derivatives of $G_0$ and $H_0$ in the moment variables. In
$w_j=y_j+\sqrt{-1}\,\vartheta_j$ the Hermitian coefficient matrix of
$g_0$ is $H_0$. Since $\dd x=H_0\,\dd y$ and $H_0\le P$, a translated
logarithmic chart of sufficiently small fixed radius stays where both
moments exceed half the threshold. Repeated differentiation using
$\dd x=H_0\,\dd y$ gives the coefficient bounds in these charts.

Consider next the axis $z_1=0$, with chart center $(0,s)$ and
$s\ge s_0>0$. On $x_{2,0}=s$ the formula for $y_1$ gives
\[
 \frac{|z_1|^2}{x_{1,0}}
 =e^{2(P^{-1})_{11}x_{1,0}+2(P^{-1})_{12}s}\frac{1-e^{-2x_{1,0}/A}}{x_{1,0}}
 \longrightarrow \frac2A e^{2(P^{-1})_{12}s}\qquad (x_{1,0}\downarrow0).
\]
This limit explains the scale of $\xi_1$ in \eqref{eq:modelaxischart}.
Setting $v=x_{2,0}-s$, the Legendre formulas give
\[
 \begin{aligned}
 q&=e^{2(P^{-1})_{11}x_{1,0}+2(P^{-1})_{12}v}(1-e^{-2x_{1,0}/A}),\\
 \operatorname{Re}\xi_2
   &=(P^{-1})_{21}x_{1,0}+(P^{-1})_{22}v
       +\frac12\log\frac{1-e^{-2(s+v)/D}}{1-e^{-2s/D}} .
 \end{aligned}
\]
At $(x_{1,0},v)=(0,0)$ the Jacobian with respect to $(x_{1,0},v)$ is
\[
 \begin{pmatrix}
  2/A & 0\\
  (P^{-1})_{21} & (P^{-1})_{22}+\Phi_D''(s)
 \end{pmatrix}.
\]
Its determinant is at least $2(P^{-1})_{22}/A>0$, and its inverse is uniformly
bounded. The formulas extend to a fixed interval about $x_{1,0}=0$.
For $|v|<s_0/2$, we have $s+v\ge s_0/2$, so all derivatives on this
box are bounded independently of $s$. On a sufficiently small box, the second derivative bound controls
the variation of the Jacobian uniformly in $s$. The inverse function
theorem then gives an inverse on a neighborhood of fixed size in
$(q,\operatorname{Re}\xi_2)$. Differentiating the inverse identities
gives uniform derivative bounds in both directions between
$(q,\operatorname{Re}\xi_2)$ and $(x_{1,0},x_{2,0}-s)$. By the first Legendre
formula above, $q/x_{1,0}$ extends smoothly to $x_{1,0}=0$, is bounded above
and below by positive constants, and has uniformly bounded derivatives.
Taking the reciprocal and composing with the inverse coordinate map
gives
\[
 x_{1,0}=q\,c(q,\operatorname{Re}\xi_2),
\]
where $c$ is uniformly positive and both $c$ and $1/c$ have bounded
derivatives of every fixed order, independently of $s$.

Write $H_0=(H_{ij})$ and $m=(P^{-1})_{22}+\Phi_D''(s+v)\ge (P^{-1})_{22}$. Since
$\Phi_A''(x_{1,0})-1/(2x_{1,0})$ is smooth at zero, so is
$b=(P^{-1})_{11}+\Phi_A''(x_{1,0})-1/(2x_{1,0})-(P^{-1})_{12}^2/m$. Inverting $G_0$ gives
\[
 H_{11}=\frac{2x_{1,0}}{1+2x_{1,0} b},\qquad
 H_{12}=-\frac{(P^{-1})_{12}}m H_{11},\qquad
 H_{22}=\frac1m+\frac{(P^{-1})_{12}^2}{m^2}H_{11}.
\]
Thus $H_{11}/x_{1,0}$ and $H_{12}/x_{1,0}$ extend smoothly and
$H_{11}/x_{1,0}\to2$ at the axis.
Since $\dd w_1=\dd\xi_1/\xi_1$ and $\dd w_2=\dd\xi_2$ off the axis,
the transformed Hermitian coefficients are
\[
 \frac{H_{11}}q,\qquad
 \frac{H_{12}}{\xi_1}=\frac{H_{12}}q\,\overline{\xi_1},
 \qquad H_{22}.
\]
They extend smoothly with uniform derivative bounds. At the center,
\[
 (g^{\mathrm H}_{0,i\bar j})_{\xi=0}
     =\operatorname{diag}\bigl(A,((P^{-1})_{22}+\Phi_D''(s))^{-1}\bigr).
\]
Its eigenvalues have a common positive lower bound for $s\ge s_0$.
The first derivative bound therefore gives uniform positive
definiteness on a smaller fixed chart, and inversion gives all the
bounds for the inverse coefficients. Interchanging the indices treats
the other axis. Taking $s=x_{2,0}$ at a point near $z_1=0$ gives $v=0$,
$q=O(x_{1,0})$ and $\operatorname{Re}\xi_2=(P^{-1})_{21}x_{1,0}$. Thus these
charts cover a collar of fixed moment width along each axis.
The remaining region near the origin lies in a compact set, as follows
from the sublevel bound below, and is covered by finitely many Cartesian
charts. The coordinate formula for curvature involves $g_0^{-1}$ and
derivatives of $g_0$ through order two, all uniformly bounded on these charts.

For~(\ref{item:modeldistortion}) and~(\ref{item:modelvectorfield}), each
$\partial_{y_j}$ is a translation field in the interior charts. In the
normal chart above, $\partial_{y_1}$ generates radial dilation of
$\xi_1$ and $\partial_{y_2}$ generates translation of
$\operatorname{Re}\xi_2$. Their coefficients and first derivatives
are bounded on the fixed charts, also in Cartesian coordinates near
the origin. By (\ref{item:modelcoordinatecharts}), the fields and their
Lie derivatives of $g_0$ are uniformly bounded in $g_0$-norm.
For $Z=\sum_j h_j\partial_{y_j}$ this gives
$-C|h|g_0\le\mathcal L_Zg_0\le C|h|g_0$. Pulling back by $T_{th}$ and
integrating from $t=0$ to $1$ proves (\ref{item:modeldistortion}) with
$C_L=e^{CL}$. For $h=\lambda$ the flow is $z_j(t)=e^{\lambda_jt}z_j(0)$
for all $t\in\mathbb R$. It preserves $J$, so
$\mathcal L_{X_0}\omega_0=(\mathcal L_{X_0}g_0)(J\cdot,\cdot)$.
The field and metric bounds give (\ref{item:modelvectorfield}).

Finally, the moments are smooth on $\mathbb C^2$. In logarithmic
coordinates $\dd x=H_0\,\dd y$ gives $\nabla_{g_0}x_j=\partial_{y_j}$,
and the identity extends across the axes. Hence
\[
 \nabla_{g_0}\rho_0=\partial_{y_1}+\partial_{y_2},\qquad
 \nabla^2_{g_0}\rho_0
   =\frac12\mathcal L_{\partial_{y_1}+\partial_{y_2}}g_0 .
\]
Both tensors are bounded by the preceding estimates. On each closed
sublevel of $\rho_0$ both moments are bounded. The formulas
$|z_j|^2=e^{2(P^{-1}x)_j}(1-e^{-2x_j/P_{jj}})$ then bound
$|z_1|$ and $|z_2|$, so the sublevel is compact in $\mathbb C^2$. This proves
(\ref{item:modelexhaustion}).
\end{proof}

The two Hessians in Lemma~\ref{lem:modelbarriers} are evaluated at
the same moment. At a fixed logarithmic coordinate $y$, the
corresponding moment points generally differ.

\begin{lemma}\label{lem:fixedcomplexcomparison}
In the common complex coordinates the barrier metrics satisfy
$C^{-1}g_0\le g_-\le Cg_0$, including the axes and the origin.
The constant depends only on $P$ and the chosen barrier.
\end{lemma}
\begin{proof}
Fix a point $p$ on the free locus with logarithmic coordinates $y$,
and let $x=x_-(p)$ be its moment for $g_-$. Since $U_-=U_0-K\zeta$,
\[
 y=\DD_xU_-(x)=\DD_xU_0(x)+K\sigma\zeta(x)\boldsymbol{e}.
\]
Set $h=-K\sigma\zeta(x)\boldsymbol{e}$. Then $\DD_xU_0(x)=y+h$, so
the background moment of $T_hp$ is $x$. Once $p$ is chosen, $h$ is
fixed. Thus $T_h$ translates $y$ by a constant and preserves both
$\dd y$ and $\dd\vartheta$.

For either potential, $\dd y=G\,\dd x$ and $H=G^{-1}$, so the
action--angle formula \eqref{eq:actionanglemetric} gives
\[
 g=\dd x^TG\,\dd x+\dd\vartheta^TH\,\dd\vartheta
   =\dd y^TH\,\dd y+\dd\vartheta^TH\,\dd\vartheta .
\]
At $p$, both blocks of $T_h^*g_0$ therefore have coefficient
$H_0(x)$, and both blocks of $g_-$ have coefficient
$H_-(x)=(\DD_x^2U_-(x))^{-1}$. Inverting the inequalities of
Lemma~\ref{lem:modelbarriers} yields
\[
 H_0(x)\le H_-(x)\le\frac43 H_0(x),\qquad
 (T_h^*g_0)_p\le(g_-)_p\le\frac43(T_h^*g_0)_p.
\]
Since $|h|\le L=\sqrt{2}K\sigma$,
Lemma~\ref{lem:modelcharts}(\ref{item:modeldistortion}) gives the
asserted bounds with $C=\frac43 C_L$, uniformly in $p$. Smoothness
extends them to the axes and the origin.
\end{proof}

The Legendre transform reverses
the order of the barriers, giving $0\le u_--u_0\le K$.
In the fixed complex coordinates the potential equation is
\begin{equation}\label{eq:construction-flow}
 \varphi_t=2\log\frac{\det(\omega_0+\sqrt{-1}\,\partial\bar\partial\varphi)}
                            {\det\omega_0}+X_0\varphi+2Q.
\end{equation}
In this equation, $Q$ denotes the fixed function $Q(x_0(y))$ on
the complex manifold. The lower and upper barriers are $0$ and
$\bar\varphi=2(u_--u_0)$, respectively. At $0$ the right-hand side
of \eqref{eq:construction-flow} is $2Q\ge0$. By Lemma~\ref{lem:modelbarriers},
at $\bar\varphi$ it is
$-2\mathcal S(U_-)(x_-(y))\le0$ because the $2(y_1+y_2)$ terms
cancel when we subtract the two determinant identities at the same
logarithmic coordinate $y$. Indeed, $\omega=2\sqrt{-1}\,\partial\bar\partial u$ in logarithmic
coordinates, so $\varphi=2(u-u_0)$.

\begin{lemma}\label{lem:modelshorttime}
The pullback of the complete bounded-curvature short-time K\"ahler--Ricci
flow starting at $g_0$ by the flow $\Phi_t$ of $X_0$ has K\"ahler form
$\omega_0+\sqrt{-1}\,\partial\bar\partial\varphi$, where $\varphi$ is a
bounded smooth solution of \eqref{eq:construction-flow} with $\varphi(0)=0$.
\end{lemma}
\begin{proof}
Since $G_0\ge P^{-1}$, every path has length at least the
$P^{-1}$-length of its moment projection. The moment sum is a
proper exhaustion by Lemma~\ref{lem:modelcharts}(\ref{item:modelexhaustion}), so any path
escaping to infinity has infinite length. The charts of
Lemma~\ref{lem:modelcharts}(\ref{item:modelcoordinatecharts}) give
smoothness across both axes and bounded curvature. Shi's short-time
existence theorem \cite{Shi} gives a real Ricci flow
$\tilde g_t=-2\Ric(\tilde g)$ whose curvature is bounded up
to the initial time. The flow is therefore uniformly comparable
to $g_0$ on a short interval. By Cook--Kotschwar
\cite[Section~4, Corollary~4.1 and the paragraph \emph{Complex structures}]{CookKotschwar},
$\tilde g(t)$ remains K\"ahler with respect to the original complex
structure $J$. Since $\Phi_t$ is $J$-holomorphic, $g(t)=\Phi_t^*\tilde g(t)$
is also K\"ahler with respect to $J$. Let $\omega(t)$ denote its
K\"ahler form.
By Lemma~\ref{lem:modelcharts}(\ref{item:modeldistortion})--(\ref{item:modelvectorfield}),
the holomorphic flow of $X_0$ is
complete and distorts $g_0$ by at most a bounded factor on each
bounded time interval. Thus $g_t=-2\Ric(g)+\mathcal L_{X_0}g$ and
the pulled-back metric is comparable to $g_0$ for short time.
Fix the scalar gauge by setting
\[
 f=2\log(\det\omega(t)/\det\omega_0)+2Q,\qquad
 \varphi(t,x)=\int_0^t f(u,\Phi_{t-u}x)\,\dd u.
\]
The potential is bounded and satisfies $(\partial_t-X_0)\varphi=f$.
The forms $\omega_0+\sqrt{-1}\,\partial\bar\partial\varphi$ and $\omega(t)$ agree
initially. By Definition~\ref{def:matrixseed} and the calculation
$\mathcal S(U_0)=-Q$ preceding Lemma~\ref{lem:modelbarriers},
\[
 \log\det H_0=2(y_1+y_2)-\lambda\cdot x_0+Q-\log\det P^{-1}.
\]
Since $X_0u_0=\lambda\cdot x_0$, applying $2\sqrt{-1}\,\partial\bar\partial$
on the free locus gives
$-2\Ric(\omega_0)+\mathcal L_{X_0}\omega_0=2\sqrt{-1}\,\partial\bar\partial Q$.
Smoothness extends this identity to the axes and the origin. It follows that
the two forms have the same $\partial_t-\mathcal L_{X_0}$ derivative.
Pulling back by $\Phi_{-t}$ identifies the two forms and proves \eqref{eq:construction-flow}.
\end{proof}

The potential bounds control the derivative in the drift direction by
convexity. Together with a bound for $\varphi_t$, this controls the
determinant in the scalar equation.

\begin{proposition}\label{prop:modelglobalflow}
The solution of Lemma~\ref{lem:modelshorttime} exists for all $t\ge0$.
Let $g(t)$ be the metric with K\"ahler form
$\omega(t)=\omega_0+\sqrt{-1}\,\partial\bar\partial\varphi(t)$. Then
\[
 0\le\varphi\le\bar\varphi\le2K,\qquad
 0\le\varphi_t\le2q_0,\qquad C^{-1}g_0\le g(t)\le Cg_0.
\]
On the smaller charts of Lemma~\ref{lem:modelcharts}(\ref{item:modelcoordinatecharts}),
the coefficients of $g(t)$ and the potential $\varphi(t)$ have uniformly
bounded spatial coordinate derivatives of every fixed order for
$t\ge t_0>0$. The same bounds hold after any fixed number of time
derivatives. The constants may depend on $P,\sigma,t_0$ and the orders of
differentiation and are independent of the final time $T$. The diagonal torus acts by
isometries throughout the flow. The monotone limit
$\varphi_\infty=\lim_{t\to\infty}\varphi(t)$ and its Cartesian
derivatives of each fixed order decay exponentially in the background
moment sum $\rho_0=x_{1,0}+x_{2,0}$ on these charts.
\end{proposition}
\begin{proof}
Undoing the holomorphic pullback gives the ordinary complete
bounded-curvature flow from $g_0$ on each compact time interval of
existence. By uniqueness for complete Ricci flows with bounded
curvature, every isometry of the initial metric remains an isometry
along the flow \cite[Theorem~1.1 and Corollary~1.2]{ChenZhu}.
Since the diagonal torus commutes with $\Phi_t$,
the pulled-back metrics are torus-invariant. The transport
formula for $\varphi$ in Lemma~\ref{lem:modelshorttime} gives the
same invariance for the scalar potential.

\emph{Step 1. The $C^0$ estimate.}
Fix $[0,T]$ inside the existence interval. The curvature bound for the
ordinary flow and Lemma~\ref{lem:modelcharts}(\ref{item:modeldistortion})
give metric equivalence to $g_0$ on $[0,T]$ with a constant depending on
$T$. The transport formula in Lemma~\ref{lem:modelshorttime} then bounds
$\varphi$ there. The metrics of the barriers $0$ and $\bar\varphi$ are
$g_0$ and $g_-$, which are comparable by Lemma~\ref{lem:fixedcomplexcomparison}.

For $w=\varphi-\bar\varphi$ or $w=-\varphi$, the barrier inequalities
and the linearization of $2\log\det$ along the segment between the
corresponding forms give
\[
 (\partial_t-X_0-\mathcal A)w\le0,\qquad
 \mathcal A=\int_0^1\Delta_{g_\theta}\,\dd\theta ,
\]
where $g_\theta$ is the metric of the interpolated form. On $[0,T]$,
$g_\theta$ is uniformly equivalent to $g_0$, independently of $\theta$. By
Lemma~\ref{lem:modelcharts}(\ref{item:modelvectorfield})--(\ref{item:modelexhaustion}),
we may choose $C_T>\sup(|\mathcal A\rho_0|+|X_0\rho_0|)$ for both
differences. For $\epsilon>0$, the function $w-\epsilon(\rho_0+C_Tt)$
attains its maximum since $w$ is bounded and $\rho_0$ is proper. Its
parabolic inequality is strict and its initial value is nonpositive.
Letting $\epsilon\downarrow0$ in the maximum principle gives
$0\le\varphi\le\bar\varphi\le2K$.

\emph{Step 2. The volume ratio.}
Set $u=u_0+\varphi/2$. Positivity of $\omega(t)$ gives convexity of
$u$ in $y$, and Step~1 gives $u_0\le u\le u_0+K$. For either sign
and $h>0$, convexity at $y$ and Taylor's formula for $u_0$, using
$\DD_y^2u_0\le P$, give
\[
 \begin{aligned}
 \pm h\,\partial_{y_j}u(y)
 &\le u(y\pm he_j)-u(y)\\
 &\le u_0(y\pm he_j)-u_0(y)+K\\
 &\le \pm h\,\partial_{y_j}u_0(y)+K+\frac12P_{jj}h^2 .
 \end{aligned}
\]
Thus $|\partial_{y_j}(u-u_0)|\le K/h+P_{jj}h/2$. Taking the infimum
over $h>0$ gives $|\partial_{y_j}(u-u_0)|\le\sqrt{2KP_{jj}}$, so
$|X_0\varphi|\le2\sum_j|\lambda_j|\sqrt{2KP_{jj}}$ throughout the
existence interval.

Put $v=\varphi_t$ and $d=\det\omega(t)/\det\omega_0$. On $[0,T]$ the
metric comparison controls $\log d$, so \eqref{eq:construction-flow}
and the estimate for $X_0\varphi$ give $|v|\le C_T$. Since $Q=Q(x_0(y))$ is fixed and
$\Delta_g v=2\tr_{\omega(t)}(\sqrt{-1}\,\partial\bar\partial v)$,
differentiating \eqref{eq:construction-flow} gives
\[
 v_t=\Delta_gv+X_0v,\qquad v(0)=2Q .
\]
We have $0\le2Q\le2q_0$. Apply the maximum principle as in Step~1
to $v-2q_0$ and $-v$, which are bounded on $[0,T]$, now choosing
$C_T>\sup(|\Delta_g\rho_0|+|X_0\rho_0|)$. This yields
$0\le v\le2q_0$, independently of $T$. Returning to
\eqref{eq:construction-flow}, we obtain
\[
 2\log d=v-2Q-X_0\varphi,\qquad
 |\log d|\le q_0+\frac12\|X_0\varphi\|_\infty ,
\]
since $v$ and $2Q$ lie in the same interval $[0,2q_0]$.
Consequently $C^{-1}\le d\le C$ with $C$ independent of time.

\emph{Step 3. Uniform metric comparison.}
Write $S_{\rm tr}=\tr_{\omega(t)}\omega_0$ and
$\mathcal D=\partial_t-\Delta_g-X_0$. For the ordinary flow,
Chau--Lee \cite[Section~2, (2.2)]{ChauLee} recall the trace evolution.
Apply the local Schwarz lemma calculation of Song--Weinkove
\cite[(3.2.24), proof of Theorem~3.2.6]{SongWeinkove} to the identity
map with target $(M,\omega_0)$, taking $\nu=0$ for the unnormalized
flow. See also Song--Tian \cite[Section~4]{SongTian}. By the curvature bound in
Lemma~\ref{lem:modelcharts}(\ref{item:modelcoordinatecharts}), the ordinary
contribution to $\mathcal D\log S_{\rm tr}$ in real Ricci-flow time is
at most $CS_{\rm tr}$. Since $(\partial_t-\mathcal L_{X_0})\omega=-2\Ric(\omega)$,
differentiating the contraction with the fixed form $\omega_0$ gives
the additional term
\[
 -\frac{\tr_{\omega(t)}(\mathcal L_{X_0}\omega_0)}{S_{\rm tr}} .
\]
Lemma~\ref{lem:modelcharts}(\ref{item:modelvectorfield}) bounds its
numerator in absolute value by $CS_{\rm tr}$. Hence
$\mathcal D\log S_{\rm tr}\le CS_{\rm tr}+C$. On the other hand,
$\Delta_g\varphi=2(2-S_{\rm tr})$, so Step~2 gives
\[
 \mathcal D\varphi=2\log d+2Q-4+2S_{\rm tr}\ge2S_{\rm tr}-C .
\]
Fix $N$ large enough that
$\mathcal D(\log S_{\rm tr}-N\varphi)\le-S_{\rm tr}+C$.
On $[0,T]$ subtract $\epsilon(\rho_0+C_Tt)$ as in Step~1.
At a positive-time maximum this inequality gives $S_{\rm tr}\le C$
there. At time zero the test function is at most $\log2$. Since
$0\le\varphi\le2K$, letting $\epsilon\downarrow0$ bounds $S_{\rm tr}$
everywhere by a constant independent of $T$. In complex dimension two,
the two eigenvalues of $\omega(t)$ relative to $\omega_0$ give
$\tr_{\omega_0}\omega(t)=dS_{\rm tr}$. Both traces are therefore
bounded, and
\begin{equation}\label{eq:construction-equivalence}
 C^{-1}g_0\le g(t)\le Cg_0.
\end{equation}

\emph{Step 4. Curvature and continuation.}
The local estimates of Sherman--Weinkove
\cite[Theorem~1.1 and Corollary~1.2]{ShermanWeinkove} apply on the charts
of Lemma~\ref{lem:modelcharts}(\ref{item:modelcoordinatecharts}).
For the corresponding compact estimate, see Song--Weinkove
\cite[Theorem~3.2.13]{SongWeinkove}. Fix $0<\delta<\min\{1,t_0\}$.
On $[t_*,t_*+\delta]$ the metric $h(r)=\Phi_{-r}^*g(t_*+r)$ solves
ordinary Ricci flow. Its fixed pullback $\Phi_\delta^*h(r)$ is uniformly
comparable to $g_0$ by \eqref{eq:construction-equivalence} and
Lemma~\ref{lem:modelcharts}(\ref{item:modeldistortion}), since the
combined pullback time is $\delta-r$. In the time variable $\tau=2r$,
the interior estimates bound curvature and all spatial metric derivatives
on smaller charts at $r=\delta$, where $\Phi_\delta^*h(\delta)=g(t_*+\delta)$.
The bounds are uniform for $t_*+\delta\ge t_0$. The identity
$\Delta_{g_0}\varphi=2(\tr_{\omega_0}\omega(t)-2)$ and the $C^0$
estimate give the spatial bounds for $\varphi$ by interior elliptic
estimates. The metric equation
$\partial_tg=-2\Ric(g)+\mathcal L_{X_0}g$ and \eqref{eq:construction-flow}
express the first time derivatives in terms of spatial derivatives.
Differentiating these equations successively gives the stated bounds
for mixed space and time derivatives, since the coefficients of $X_0$
and the fixed function $Q$ have bounded derivatives on these charts.
For $Q$ this follows from Definition~\ref{def:matrixseed} and the
coordinate formulas of Lemma~\ref{lem:modelcharts}(\ref{item:modelcoordinatecharts}).

If the maximal time $T_{\max}$ were finite, the complete metrics on
$[T_{\max}/2,T_{\max})$ would have a common curvature bound. Shi's
theorem, as in Lemma~\ref{lem:modelshorttime}, gives a uniform lifespan $\eta>0$ from any of these metrics.
Restart at $s$ with $T_{\max}-s<\eta$ and pull back by $\Phi_{t-s}$.
Uniqueness of the ordinary flow identifies the metrics on the overlap
\cite[Theorem~1.1]{ChenZhu}.
The transport formula in Lemma~\ref{lem:modelshorttime}, with initial
value $\varphi(s)$, then continues \eqref{eq:construction-flow} in the
same gauge past $T_{\max}$, a contradiction.

Since $0\le\varphi\le\bar\varphi$ and $\varphi_t\ge0$, the pointwise
limit $\varphi_\infty$ exists. At fixed $y$, the point
$x_-=\DD_yu_-(y)$ maximizes $p\cdot y-U_-(p)$. Using $x_-$ as a
competitor for $u_0(y)$ gives
\[
 0\le u_-(y)-u_0(y)\le U_0(x_-)-U_-(x_-)=K\zeta(x_-).
\]
Choose $m>0$ such that $g_-\ge m g_0$ by
Lemma~\ref{lem:fixedcomplexcomparison}. By
\eqref{eq:toricduality}--\eqref{eq:actionanglemetric},
$\partial_{y_j}x_j=|K_j|^2$ for either metric. Evaluating the
comparison on $K_j$ therefore gives $\partial_{y_j}x_{j,-}\ge m\,\partial_{y_j}x_{j,0}$.
With the other logarithmic coordinate fixed, integrate from
$y_j=-\infty$, where both moments vanish. Thus $x_{j,-}\ge m x_{j,0}$,
and the upper barrier gives
\[
 0\le\varphi_\infty\le\bar\varphi=2(u_--u_0)
             \le 2K e^{-\sigma m\rho_0}.
\]
The last inequality extends to the axes by continuity of $\bar\varphi$ and $\rho_0$.
The derivative estimates for $\varphi_\infty$ follow from the
stationary equation in the proof of Proposition~\ref{prop:model}.
\end{proof}

\subsection{Convergence to a steady soliton and decay at infinity}\label{sec:modelsteadylimit}
Monotonicity and the local derivative bounds give a stationary limit of
the flow. To identify the asymptotic cone, we need estimates in
moment coordinates up to the unbounded facets. Near a collapsing circle,
the smooth variables are Cartesian normal coordinates, and the
moment is quadratic in the normal radius. The estimates for the
inverse Legendre map must therefore be uniform as the normal radius
tends to zero.

\begin{proposition}\label{prop:model}
Let $P$ be any positive definite symmetric matrix with
$4\boldsymbol e^TP^{-1}\boldsymbol e=1$ and set $\lambda=2P^{-1}\boldsymbol e$.
Let $U_0$ be the background potential of Definition~\ref{def:matrixseed}
and let $K,\zeta$ be as in Lemma~\ref{lem:modelbarriers}. There exists
a complete smooth toric gradient K\"ahler steady soliton on $\mathbb C^2$
with the field $X_0$ of Lemma~\ref{lem:modelcharts} and symplectic potential
$U$ satisfying $\mathcal S(U)=0$ and
\begin{equation}\label{eq:construction-decay}
 U_0-K\zeta\le U\le U_0,\qquad
 |\DD_x^2(U-U_0)|\le C e^{-a_*(x_1+x_2)}.
\end{equation}
Here $a_*>0$ depends on $P$. The moment derivatives of $U-U_0$ of every
fixed order decay exponentially up to both facets.
In fixed complex coordinates, the flow of
Proposition~\ref{prop:modelglobalflow} converges locally smoothly
to this metric. For a fixed sufficiently small chart radius $r>0$ and
each integer $k\ge0$, there are $C_k,a_k>0$ such that
\[
 \max_{|\gamma|\le k}\ \sup_{B_r(p)}
 |\partial_{\mathrm{Cart}}^\gamma\varphi_\infty|
 \le C_k e^{-a_k\rho_0(p)},\qquad \rho_0=x_{1,0}+x_{2,0},
\]
independently of the center $p$ in the charts of
Lemma~\ref{lem:modelcharts}(\ref{item:modelcoordinatecharts}).
Here $B_r(p)$ is a Euclidean coordinate ball. These are ordinary real
derivatives in the translated logarithmic coordinates in the interior
and in $(\operatorname{Re}\xi_1,\operatorname{Im}\xi_1,
\operatorname{Re}\xi_2,\operatorname{Im}\xi_2)$ in the chart \eqref{eq:modelaxischart}
at $z_1=0$, with the indices interchanged at $z_2=0$. The metric comparison \eqref{eq:construction-equivalence} passes to the limit.
The soliton potential is $F=\lambda\cdot x$ with $F(0)=0$.
The Gram matrix $H=(\DD_x^2U)^{-1}$ satisfies $H(x)<P$
throughout the closed quadrant.
The asymptotic cone is the quadrant with metric $P^{-1}$ and
aperture given by $\cos\beta=-B/\sqrt{AD}$.
\end{proposition}

We first give the estimate for the inverse Legendre map used in the
proof of Proposition~\ref{prop:model}.

\begin{lemma}\label{lem:normalmomentdecay}
Suppose the flow of Proposition~\ref{prop:modelglobalflow} has a smooth
stationary limit $g_\infty$ invariant under the same diagonal torus
and uniformly equivalent to $g_0$,
with K\"ahler form $\omega_0+\sqrt{-1}\,\partial\bar\partial\varphi_\infty$.
Suppose the limit has a global inverse Legendre map on the moment
quadrant and symplectic potential $U$. Normalize both moment maps to
vanish at the common torus fixed point.

Write $x_0=(x_{1,0},x_{2,0})$ for the background moment and
$\rho_0=x_{1,0}+x_{2,0}$. Assume that on the smaller charts of
Lemma~\ref{lem:modelcharts}(\ref{item:modelcoordinatecharts}), for each
$m\ge0$ there are $C_m,a_m>0$, independent of the chart center, such that
\[
 \max_{|\alpha|\le m}|\partial_{\mathrm{Cart}}^\alpha\varphi_\infty|
       \le C_m e^{-a_m\rho_0}.
\]
Here the derivatives are ordinary real coordinate derivatives. In the
chart \eqref{eq:modelaxischart} at $z_1=0$ the coordinates are
$(\operatorname{Re}\xi_1,\operatorname{Im}\xi_1,
  \operatorname{Re}\xi_2,\operatorname{Im}\xi_2)$.
On a chart centered at $(0,s)$, $\rho_0=s+O(1)$, so the bound is uniform
down to $\xi_1=0$ as $s\to\infty$. Then $\DD_x^2(U-U_0)$ and all
higher moment derivatives decay exponentially in
$x_1+x_2$ over the whole end, including both facets.
\end{lemma}
\begin{proof}
We estimate $\partial^2_{x_1x_1}(U-U_0)$ near the facet $x_1=0$, where
$x_2$ is large and $x_1$ can tend to zero. By torus invariance, write
$\varphi_\infty=b(q,\operatorname{Re}\xi_2)$ in \eqref{eq:modelaxischart}.
Fix $\xi_2$ and restrict to the real diameter $\xi_1=r\in\mathbb R$.
The even function $\chi(r)=b(r^2,\operatorname{Re}\xi_2)$ satisfies
\[
 \chi^{(k)}(r)=
 \partial_{\operatorname{Re}\xi_1}^{\,k}\varphi_\infty(r,\xi_2).
\]
Thus the hypothesis bounds the $r$-derivatives of $\chi$. To obtain
the $q$-derivatives of $b$, use $\chi'(0)=0$ to write, for $r>0$,
\[
 b_q(r^2,\operatorname{Re}\xi_2)
   =\frac{\chi'(r)}{2r}
   =\frac12\int_0^1\chi''(tr)\,\dd t .
\]
Apply $(2r)^{-1}\partial_r$ and use
$\chi'''(tr)=tr\int_0^1\chi^{(4)}(utr)\,\dd u$ by evenness. This gives
\[
 b_{qq}(r^2,\operatorname{Re}\xi_2)
   =\frac14\int_0^1\!\int_0^1 t^2\chi^{(4)}(utr)\,\dd u\,\dd t .
\]
The radial segments lie in the same normal disk, so the integrals
extend continuously to $r=0$ with the same exponential bound in $s$.
Their limits give the one-sided $q$-derivatives there. After $m$
differentiations in $q$, the integrand involves Cartesian derivatives of order $2m$. Tangential
derivatives pass through the integrals. Hence all derivatives of $b$
in $(q,\operatorname{Re}\xi_2)$ of any fixed order are $O(e^{-as})$,
where $a>0$ may depend on the order. At the origin the same division in
each normal disk gives smoothness in both squared radii.

Compare now the limiting moment $x$ and the background moment $x_0$
at the same complex point. Since $u_\infty=u_0+\varphi_\infty/2$ and
the moment maps are normalized at the origin, \eqref{eq:modelaxischart} gives
\[
 x_1-x_{1,0}=\frac12\partial_{y_1}\varphi_\infty=q b_q,
 \qquad
 x_2-x_{2,0}=\frac12\partial_{\operatorname{Re}\xi_2}b .
\]
Indeed, with the chart center fixed, $\partial_{y_1}q=2q$ and
$\partial_{y_2}q=0$. Writing $x_{1,0}=q c$ as in
Lemma~\ref{lem:modelcharts}(\ref{item:modelcoordinatecharts}), we obtain
\[
 x_1=x_{1,0}(1+\epsilon),\qquad \epsilon=b_q/c .
\]
Every derivative of $b_q$ decays exponentially and all derivatives of
$1/c$ are uniformly bounded. By the product rule the same decay holds
for $\epsilon$, also in $x_0$ by the uniform coordinate change.
The two moment identities likewise give $x-x_0=O(e^{-as})$ with its
derivatives and $\DD_{x_0}x=I+O(e^{-as})$. On the end this Jacobian
has uniformly bounded inverse. Differentiating $x(x_0(x))=x$ gives
$\DD_x x_0=(\DD_{x_0}x)^{-1}=I+O(e^{-as})$. Repeated differentiation
gives the same decay for all higher derivatives of $x_0(x)-x$, since
each higher derivative of the forward map decays. On the free locus these local
inverses are restrictions of $x\mapsto\DD_yu_0(\DD_xU(x))$.
Their estimates extend to the facet.

At the same complex point, $\DD U(x)=\DD U_0(x_0(x))$. By
Definition~\ref{def:matrixseed}, the first component of $\DD U_0$ is
$\partial_{x_1}U_0(p)=\frac12\log p_1+R_1(p)$, where
\[
 R_1(p)=(P^{-1}p)_1+\frac12\log\frac{1-e^{-2p_1/A}}{p_1}.
\]
This remainder is smooth across $p_1=0$ with uniformly bounded
positive-order derivatives on the facet collar. Thus at the same
moment value $x$ the logarithmic terms combine to give
\[
 \partial_{x_1}(U-U_0)(x)
   =-\frac12\log\bigl(1+\epsilon(x_0(x))\bigr)
     +R_1(x_0(x))-R_1(x).
\]
Differentiating this smooth identity on the collar, with $e_1=(1,0)^T$,
yields
\[
 \begin{aligned}
 \partial^2_{x_1x_1}(U-U_0)(x)
 &=-\frac{\partial_{x_1}(\epsilon\circ x_0)}{2(1+\epsilon\circ x_0)}
   +\DD R_1(x_0)\cdot(\partial_{x_1}x_0-e_1)\\
 &\qquad +(\DD R_1(x_0)-\DD R_1(x))\cdot e_1 .
 \end{aligned}
\]
The first two terms are $O(e^{-as})$ by the inverse estimates. The
last is bounded by $\sup|\DD^2R_1|\,|x_0-x|$, so the normal Hessian
estimate is uniform as $x_1\downarrow0$. For higher and mixed
derivatives, write $R_1(x_0)-R_1(x)$ as the integral of
$\DD R_1(x+t(x_0-x))\cdot(x_0-x)$ over $0\le t\le1$. After any fixed
number of derivatives, each term still contains $x_0-x$ or one of
its derivatives. The second component $\partial_{x_2}U_0$ has uniformly
bounded positive-order derivatives here since $x_2$ is large, so the
same argument applies directly to that component.

Interchanging the indices treats the second facet. Away from both
facets the logarithmic charts are uniformly smooth. There
$x-x_0=\frac12\DD_y\varphi_\infty$ decays with its derivatives in
$x_0$ because $\dd y=G_0\,\dd x_0$ and $G_0$ has bounded derivatives.
The inverse identity and the mean-value formula for $\DD U_0(x_0)-\DD U_0(x)$
then give the same bounds. In all three regions $x_1+x_2=\rho_0+O(1)$,
which gives the claimed exponential estimates in the limiting moments.
\end{proof}

\begin{proof}[Proof of Proposition~\ref{prop:model}]
\emph{Stationarity.}
By Proposition~\ref{prop:modelglobalflow}, $\varphi(t)$ is nondecreasing
and bounded, so it has a pointwise limit $\varphi_\infty$. For
$v=\partial_t\varphi$ and each fixed $p\in\mathbb C^2$,
\[
 v(t,p)\ge0,\qquad
 \int_0^\infty v(t,p)\,\dd t
     =\varphi_\infty(p)-\varphi(0,p)<\infty .
\]
The equation $v_t=\Delta_{g(t)}v+X_0v$ and the uniform parabolic
estimates of Proposition~\ref{prop:modelglobalflow} on the smaller charts
give $|\partial_t v|\le C$ for $t\ge1$. If $v(t,p)\ge\epsilon$ at
arbitrarily large times, we can choose a sequence of such times for
which the intervals of length $\epsilon/(2(C+1))$ starting at those
times are disjoint. On each interval $v(\cdot,p)\ge\epsilon/2$,
contrary to integrability. Thus $v(t,p)\to0$. The same estimates give
local smooth compactness for both $v(t)$ and $\varphi(t)$. Along every
sequence $t_i\to\infty$, any smooth subsequential limits agree
pointwise with $0$ and $\varphi_\infty$, respectively. It follows that $v(t)\to0$ and
$\varphi(t)\to\varphi_\infty$ in $C^\infty_{\rm loc}$. Passing to
\eqref{eq:construction-flow} gives the stationary equation for
$\varphi_\infty$. Its metric $g_\infty$ is torus-invariant, and
\eqref{eq:construction-equivalence} passes to the limit. Since $g_0$
is complete, so is $g_\infty$.

\emph{The global moment map.}
Put $u_\infty=u_0+\varphi_\infty/2$ and fix $x\in(0,\infty)^2$.
By Legendre duality,
\[
 u_0(y)=\sup_{p\in\mathbb R_{\ge0}^2}\{p\cdot y-U_0(p)\},\qquad
 u_0(y)-x\cdot y\ge(p-x)\cdot y-U_0(p).
\]
The lower bound is an equality precisely at the unique maximizing
moment $p=\DD_yu_0(y)$. Choose $\delta>0$ with
$\overline{B_\delta(x)}\subset(0,\infty)^2$. For $y\ne0$, the choice
$p=x+\delta y/|y|$ gives
\[
 u_0(y)-x\cdot y\ge\delta|y|-\max_{\overline{B_\delta(x)}}U_0.
\]
Since $u_\infty-u_0$ is bounded, $u_\infty(y)-x\cdot y$ is also
coercive. Its Hessian is positive definite by positivity of
$g_\infty$. Its unique minimizer therefore satisfies
$\DD_yu_\infty(y)=x$, so every interior moment is attained.

At the same complex point the limiting and background moments satisfy
$x_j-x_{j,0}=\frac12\partial_{y_j}\varphi_\infty$. The background
moment $x_{j,0}$ vanishes on $z_j=0$, as does the radial dilation
field $\partial_{y_j}$. Thus $x_j=0$ there. With the other logarithmic
coordinate fixed, evaluate \eqref{eq:construction-equivalence} on
$K_j$ and use \eqref{eq:toricduality}--\eqref{eq:actionanglemetric} to write
$|K_j|_{g_\infty}^2=\partial_{y_j}x_j$ and
$|K_j|_{g_0}^2=\partial_{y_j}x_{j,0}$. Integration from
$y_j=-\infty$, where both moments tend to zero, yields
\[
 C^{-1}x_{j,0}\le x_j\le Cx_{j,0}.
\]
By continuity this comparison holds on both axes. The sum $x_1+x_2$
is proper since it bounds $C^{-1}\rho_0$ from below and $\rho_0$ is
proper by Lemma~\ref{lem:modelcharts}(\ref{item:modelexhaustion}). On the free locus both
moments are positive. Together with the
minimization above, positive definiteness of $\DD_y^2u_\infty$ thus gives
a diffeomorphism from $\mathbb R^2_y$ onto the open moment quadrant.
On $z_j=0$, for $i\ne j$ we have $\partial_{y_i}x_i=|K_i|^2>0$
away from the origin. Thus $x_i$ increases strictly from zero at the origin
and tends to infinity by properness.

Near an open facet, smooth torus invariance gives $x_j=|z_j|^2a_j$,
where $a_j$ is smooth in $|z_j|^2$ and the surviving real coordinate.
Positivity of the metric on the complex normal line gives $a_j>0$ at
the axis. This relation and the positive tangential derivative give
smooth inverse coordinates in the moments up to the facet. Hence
$\partial_{x_j}U=y_j=\frac12\log x_j-\frac12\log a_j$ there on the
free locus. Integrating in $x_j$ gives the term
$\frac12x_j\log x_j$ with smooth remainder. At the origin the two relations
$x_j=|z_j|^2a_j$ have positive diagonal Jacobian in the two squared
radii, giving both logarithmic terms in \eqref{eq:primitiveboundary}.

The Legendre transform reverses $u_0\le u_\infty\le u_-$ and gives
$U_0-K\zeta=U_-\le U\le U_0$. At fixed $y$, both Legendre gradients
$\DD U(x)$ and $\DD U_0(x_0)$ equal $y$, and
$X_0\varphi_\infty=2\lambda\cdot(x-x_0)$. At this same complex point,
\[
 \frac{\det\omega_\infty}{\det\omega_0}
       =\frac{\det H(x)}{\det H_0(x_0)}.
\]
Hence
\[
 \mathcal S(U)(x)-\mathcal S(U_0)(x_0)
 =-\log\frac{\det\omega_\infty}{\det\omega_0}
   -\frac12X_0\varphi_\infty
 =Q(x_0)
\]
by the stationary equation \eqref{eq:construction-flow}, where
$\omega_\infty$ is the K\"ahler form of $g_\infty$. Since
$\mathcal S(U_0)(x_0)=-Q(x_0)$, we obtain $\mathcal S(U)=0$. The action--angle formula
\eqref{eq:actionanglemetric} gives $g_\infty(X_0,\cdot)=\dd(\lambda\cdot x)$. Stationarity of the
modified flow implies $2\Ric=\mathcal L_{X_0}g_\infty$, so the soliton
potential normalized at the origin is $F=\lambda\cdot x$.

\emph{Decay up to the facets.}
Set $g_s=(1-s)g_0+s g_\infty$ for $0\le s\le1$, and denote its
K\"ahler form by $\omega_s$.
Since $\partial_s\omega_s=\sqrt{-1}\,\partial\bar\partial\varphi_\infty$,
the real Laplacian convention gives
$2\partial_s\log\det\omega_s=\Delta_{g_s}\varphi_\infty$.
Integrating in $s$ in the stationary form of \eqref{eq:construction-flow}
yields
\[
 \left(\int_0^1\Delta_{g_s}\,\dd s+X_0\right)\varphi_\infty=-2Q .
\]
By \eqref{eq:construction-equivalence} all $g_s$ are uniformly
equivalent to $g_0$. In the fixed-size charts of Lemma~\ref{lem:modelcharts},
the chart estimates for $g_0$ and $X_0$ and the smooth flow estimates
of Proposition~\ref{prop:modelglobalflow} for the limiting metric give
uniform ellipticity and uniform bounds on the coefficients and their
derivatives of every fixed order.

In background moments,
\[
 Q=-\log\!\left(1-\theta e^{-2x_{1,0}/A-2x_{2,0}/D}\right).
\]
The argument of the logarithm is bounded below by $1-\theta>0$.
The positive-order Cartesian derivatives of the background moments
are uniformly bounded by the coordinate formulas of
Lemma~\ref{lem:modelcharts}(\ref{item:modelcoordinatecharts}).
The chain rule therefore bounds $Q$ and each of its derivatives by a
constant times $e^{-2x_{1,0}/A-2x_{2,0}/D}$. Choose $r$ so that the
coordinate balls $B_{2r}(p)$ lie in the fixed-size charts. The
first derivative bound on $\rho_0$ gives $\rho_0=\rho_0(p)+O(1)$ on
these balls, uniformly in $p$. The estimate for one further derivative
of $Q$ gives the corresponding H\"older bound there.

Fix $0<\alpha<1$. For each $k\ge0$ the interior Schauder estimate gives
\[
 \|\varphi_\infty\|_{C^{k+2,\alpha}(B_r(p))}
 \le C_{k,r}\left(
 \|\varphi_\infty\|_{C^0(B_{2r}(p))}
 +\|Q\|_{C^{k,\alpha}(B_{2r}(p))}\right).
\]
The upper barrier from Proposition~\ref{prop:modelglobalflow} bounds
the first norm by $C e^{-\sigma m\rho_0(p)}$, where $g_-\ge m g_0$.
The second is bounded by
$C_k e^{-\min\{2/A,2/D\}\rho_0(p)}$. This proves the asserted
Cartesian derivative estimate, including on balls containing an axis,
where \eqref{eq:modelaxischart} gives ordinary interior coordinates.
Lemma~\ref{lem:normalmomentdecay} now gives the moment Hessian estimate
in \eqref{eq:construction-decay} and the higher derivative estimates
up to both facets. For the first derivatives, apply Taylor's formula
to $U-U_0$ on the unit segment from $x$ to $x+e_j$ and use the two
bounds in \eqref{eq:construction-decay}.

\emph{The Gram matrix and the asymptotic cone.}
On the free locus $H=(\DD_x^2U)^{-1}$ is the Gram matrix
of $K_1,K_2$. Its entries $g_\infty(K_i,K_j)$ are smooth on $\mathbb C^2$
and descend to continuous functions on the closed quadrant.
For $v\in\mathbb R^2$ let $f=v\cdot x$.
On the free locus $\nabla f=\sum_jv_j\partial_{y_j}$. In the
coordinates $(y,\vartheta)$ the equation $\mathcal S(U)=0$ gives the
weighted volume density
\[
 e^F\det H=(\det P)e^{2(y_1+y_2)}.
\]
Taking the weighted divergence of $\nabla f$ as in
Definition~\ref{def:driftlaplacian} gives $\Delta_F f=2(v_1+v_2)$,
which extends across the axes by smoothness. Since this is constant
and $\Ric=\nabla^2F$, the weighted Bochner formula gives
\[
 \Delta_F(v^THv)=\Delta_F|\nabla f|^2=2|\nabla^2 f|^2\ge0.
\]
By \eqref{eq:construction-decay},
\[
 \DD_x^2U=P^{-1}+\operatorname{diag}(\Phi_A'',\Phi_D'')
              +O(e^{-a_*\rho})\ge P^{-1}-Ce^{-a_*\rho}I.
\]
Inverting for large $\rho$ gives $H\le P+Ce^{-a_*\rho}I$, also on
the facets by continuity. Applying the maximum principle to $v^THv$
on the compact sublevels $\{\rho\le r\}$ in $\mathbb C^2$ and letting
$r\to\infty$ gives $v^THv\le v^TPv$ for every $v$. If equality
held at any point for a fixed $v\ne0$, the strong maximum principle
on $\mathbb C^2$ would force the smooth function $v^THv$ to be
constant. Both rotation fields vanish at the origin, so $v^TH(0)v=0$,
whereas $v^TPv>0$. Thus $P-H(x)$ is positive definite at every
point of the closed quadrant.

Since $f$ is constant on each orbit, integrating
$|\nabla f|\le\sqrt{v^TPv}$ between representatives and taking the
infimum gives $|v\cdot(x-y)|\le\sqrt{v^TPv}\,d_B(x,y)$. Taking
$v=P^{-1}(x-y)$ yields $d_B(x,y)\ge|x-y|_{P^{-1}}$, even for points
on the facets. For the upper bound, smoothness of $U-U_0$ up to the
boundary allows us to increase $C$ so that the Hessian error estimate
in \eqref{eq:construction-decay} holds on the whole quadrant.
Along a straight moment segment, each $x_j$
is monotone. The $j$th facet term therefore adds at most
$\int_0^\infty\sqrt{\Phi_{P_{jj}}''(r)}\,\dd r$ to its flat length.
This integral is finite because $\Phi_T''(r)\sim1/(2r)$ at zero and
decays exponentially at infinity. The error in the Hessian contributes
at most $C\sum_j\int_0^\infty e^{-a_*r/2}\,\dd r$, since
$x_1+x_2\ge x_j$. This gives $d_B(x,y)\le |x-y|_{P^{-1}}+C$,
including facet endpoints by continuity. Since $H<P$ and both angles have period
$2\pi$, the orbit diameters are uniformly bounded.
Thus the surjective map $p\mapsto x(p)/r$ from $(\mathbb C^2,r^{-2}g_\infty)$
to the quadrant with metric $P^{-1}$ has distortion at most $C/r$.
The full asymptotic cone is this quadrant, with $\cos\beta=-B/\sqrt{AD}$.
\end{proof}

The potential bounds in \eqref{eq:construction-decay} give the end normalization of
Definition~\ref{def:endnormalization} for the stationary limit.

\begin{lemma}\label{lem:modelnormalization}
Let $U_1,U_2$ be smooth on the open quadrant, with $\DD_x^2U_i>0$
and $\mathcal S(U_i)=0$ for the same $P$. Assume the boundary expansion \eqref{eq:primitiveboundary} at every finite boundary point.
Thus near $x_1=0$, $x_2>0$, each potential has the form
\[
 U_i=\frac12 x_1\log x_1+h_i,
\]
where the remainders $h_i$ are smooth up to the facet and their
traces $h_i(0,x_2)$ are allowed to differ. The same condition holds with the
indices interchanged at the other open facet. At the origin,
$U_i-\frac12(x_1\log x_1+x_2\log x_2)$ extends smoothly.

Suppose also that each $U_i$ is normalized at infinity as in
Definition~\ref{def:endnormalization}, so that $U_i-U_0\to0$ along every
sequence in the closed quadrant with $x_1+x_2\to\infty$. Then $U_1=U_2$.
\end{lemma}
\begin{proof}
Fix either potential and write $U=\frac12x_1\log x_1+h$ near the
first open facet, and set $h_{ij}=\partial^2_{x_i x_j}h$.
Expanding the determinant and holding $x_2>0$ fixed gives
\[
 x_1\det\DD_x^2U=\frac12h_{22}+x_1(h_{11}h_{22}-h_{12}^2)
 \longrightarrow\frac12h_{22}(0,x_2)
 \qquad (x_1\downarrow0).
\]
On the other hand, $2\partial_{x_1}U=\log x_1+1+2\partial_{x_1}h$.
The steady equation in Definition~\ref{def:matrixseed} therefore gives
\[
 x_1\det\DD_x^2U
 =\det(P^{-1})\exp\!\bigl(\lambda\cdot x-1
                 -2\partial_{x_1}h-2\partial_{x_2}h\bigr).
\]
Since $h$ is smooth up to the facet and $P^{-1}>0$, the right-hand
side has a strictly positive limit. Hence the boundary trace satisfies
$\partial^2_{x_2 x_2}U(0,x_2)=h_{22}(0,x_2)>0$. Interchanging the
indices gives $\partial^2_{x_1 x_1}U(x_1,0)>0$ on the other open facet.

Put $W=U_2-U_1$ and $U_t=(1-t)U_1+tU_2$. Subtracting the steady
equations and integrating the derivative of $\log\det\DD_x^2U_t$ in
$t$ gives
\[
 \mathcal L_AW=0,\qquad A=\int_0^1(\DD_x^2U_t)^{-1}\,\dd t .
\]
By Lemma~\ref{lem:comparisoncaplift}, $W$ and $A$ extend smoothly to
the closed quadrant, $Ae_j=0$ on $x_j=0$, and $A(0)=0$. For
$\epsilon>0$ put $u=W+\epsilon\rho$, where $\rho=x_1+x_2$. Then
$\mathcal L_Au=4\epsilon>0$ by continuity up to the boundary. On the
triangle $\Omega_r=\{x_1,x_2\ge0,\ \rho\le r\}$ an interior maximum
is impossible. At a maximum on $x_1=0$ with $0<x_2<r$, we would have
$u_1\le0$, $u_2=0$ and $u_{22}\le0$, whence
\[
 \mathcal L_Au=A_{22}u_{22}+2u_1\le0.
\]
The same argument applies on the other open facet. At the origin both
inward derivatives would be nonpositive and $A(0)=0$, again a
contradiction. Thus the maximum lies on $\rho=r$. Letting
$\epsilon\downarrow0$ and applying the same argument to $-W$ gives
\[
 \sup_{\{\rho\le r\}}|W|\le\sup_{\{\rho=r\}}|W|
 \longrightarrow0\qquad(r\to\infty)
\]
by the common end normalization. Hence $W=0$.
\end{proof}

\begin{definition}[Sector model]
\label{def:matrixmodel}
Let $U_P$ be the potential given by Proposition~\ref{prop:model}.
By Lemma~\ref{lem:modelnormalization}, it is unique among solutions
with the boundary expansion \eqref{eq:primitiveboundary}
and the end normalization of Definition~\ref{def:endnormalization}.
The sector model $g_P$ is the associated toric metric on $\mathbb C^2$
with the two coordinate rotations of period $2\pi$. Write $H_P=(\DD_x^2U_P)^{-1}$.
\end{definition}

If $B=0$, then $q_0=K=0$ in Lemma~\ref{lem:modelbarriers}, so the
barriers in \eqref{eq:construction-decay} coincide. Thus $U_P=U_0$
and $g_P$ is the product of two Hamilton cigars of scales $A,D$
by \eqref{eq:cigarproduct}.

Suppose $B>0$ and consider the axis $\Sigma=\{z_1=0\}$. The isometry
$(z_1,z_2)\mapsto(-z_1,z_2)$ fixes $\Sigma$ pointwise and acts by
opposite signs on the two coordinate directions. Hence $g_{1\bar2}$
and its tangential derivatives vanish along $\Sigma$. Put
$h(z_2)=g_{1\bar1}(0,z_2)$ for the metric $g_P$. At the center of
the chart \eqref{eq:modelaxischart} with $s=x_{2,0}$ we have
$\partial_{z_1}=e^{-(P^{-1})_{12}s}\partial_{\xi_1}$.
Lemma~\ref{lem:modelcharts}(\ref{item:modelcoordinatecharts}) and
\eqref{eq:construction-equivalence} for the stationary limit give
\[
 \log h=-2(P^{-1})_{12}x_{2,0}+O(1)
       =\frac{2B}{AD-B^2}x_{2,0}+O(1)\longrightarrow+\infty
\]
as $|z_2|\to\infty$, since $\rho_0=x_{2,0}$ is proper on $\Sigma$.
Along this axis the curvature convention following \eqref{eq:bisectional-curvature} gives
\[
 R_{1\bar1 2\bar2}
 =-\partial_2\partial_{\bar2}h+h^{-1}|\partial_2h|^2
 =-h\,\partial_2\partial_{\bar2}\log h .
\]
If the tangent--normal bisectional curvature were everywhere
nonnegative on $\Sigma$, then $\log h$ would be superharmonic on
$\mathbb C$. It tends to $+\infty$ and hence attains its minimum,
contrary to the strong minimum principle. Interchanging the indices
gives a negative value on the other axis as well. Since
$\Scal(0)=1$ by Lemma~\ref{lem:modelcomparison} below, the holomorphic
bisectional curvature is positive for some pair of complex lines at the
origin and hence takes both signs.

\subsection{Positive sectional curvature and the tip weights}\label{sec:modelcurvature}
For $B<0$ we prove nonnegative holomorphic bisectional curvature
for the background metric and use its preservation under
K\"ahler--Ricci flow. The positive weights and the acute asymptotic cone
then exclude the splitting cases of Lemma~\ref{lem:curvaturesplitting}.

\begin{lemma}\label{lem:seedcurvature}
If $B<0$, the background metric $g_0$ has nonnegative holomorphic bisectional curvature.
\end{lemma}
\begin{proof}
On the open torus orbit write $\zeta_a=y_a+\sqrt{-1}\,\vartheta_a$,
$G=\DD_x^2U_0$, and $H=G^{-1}=\DD_y^2u_0$. In the convention of Subsection~\ref{sec:bryantcoordinates}, the
complex-bilinear extension of $g_0$ has components $g_{a\bar b}=g_0(\partial_{\zeta_a},
\partial_{\bar\zeta_b})=H_{ab}/2$. On torus-invariant coefficients both
$\partial_{\zeta_c}$ and $\partial_{\bar\zeta_c}$ act as
$\frac12\partial_{y_c}$. Using the symmetry of the third derivatives of
$u_0$ and $\dd y=G\,\dd x$, we obtain
\[
 \Gamma^p_{ca}
 =\sum_q g^{p\bar q}\partial_{\zeta_c}g_{a\bar q}
 =\frac12\sum_qG_{pq}\partial_{y_c}H_{aq}
 =\frac12\sum_qG_{pq}\partial_{y_q}H_{ac}
 =\frac12\partial_{x_p}H_{ac}.
\]
Since $\partial_{y_d}=\sum_qH_{qd}\partial_{x_q}$, the curvature formula
$R_{a\bar b c\bar d}=-\sum_p g_{p\bar b}
\partial_{\bar\zeta_d}\Gamma^p_{ca}$ becomes
\[
 8R_{a\bar b c\bar d}
 =-\sum_{p,q}H_{pb}H_{qd}\,\partial^2_{x_p x_q}H_{ac}.
\]
Let $\mathcal R_{i\bar j k\bar\ell}=R(E_i,\overline{E_j},E_k,\overline{E_\ell})$
in the frame $E_i=\sum_aG_{ai}\partial_{\zeta_a}$. Summing first over
$b,d$ gives $\sum_bH_{pb}G_{bj}=\delta_{pj}$ and
$\sum_d H_{qd}G_{d\ell}=\delta_{q\ell}$. The two remaining contractions
therefore give
\[
 8\mathcal R_{i\bar j k\bar\ell}
 =-(G H_{,j\ell}G)_{ik}
 =(G_{,j\ell}-G_{,j}HG_{,\ell}-G_{,\ell}HG_{,j})_{ik}.
\]
Here commas denote moment derivatives. The second equality follows
by differentiating $H_{,j}=-HG_{,j}H$ in $x_\ell$.

Now $G=P^{-1}+\operatorname{diag}(h_1(x_1),h_2(x_2))$, where
$h_i=\Phi_{P_{ii}}''$. The matrix $G_{,j}$ has the single entry $h_j'$
in position $(j,j)$, and $G_{,j\ell}$ vanishes unless $j=\ell$.
Writing $t_i=h_i'$ and $w_i=h_i''$, we obtain
\begin{equation}\label{eq:construction-curvature}
 8\mathcal R_{i\bar j k\bar\ell}
 =\mathbf1_{i=j=k=\ell}w_i
 -\delta_{ij}\delta_{k\ell}t_it_kH_{ik}
 -\delta_{i\ell}\delta_{jk}t_it_jH_{ij}.
\end{equation}
For $Z=\sum_i Z_iE_i$ and $W=\sum_i W_iE_i$, the four mixed terms in
the contraction of \eqref{eq:construction-curvature} have the common
coefficient $-H_{12}h_1'h_2'$. Writing $u=Z_1W_2$ and $v=Z_2W_1$,
their sum after factoring out this coefficient is
$|u|^2+|v|^2+u\bar v+v\bar u=|u+v|^2$. Hence
\[
 \begin{aligned}
 8R(Z,\bar Z,W,\bar W)
 &=\sum_{i=1}^2\bigl(h_i''-2H_{ii}(h_i')^2\bigr)|Z_iW_i|^2\\
 &\quad-H_{12}h_1'h_2'|Z_1W_2+Z_2W_1|^2.
 \end{aligned}
\]

Since $G_{12}=-B/\det P>0$, we have $H_{12}=-G_{12}/\det G<0$.
Fix $i$, put $T=P_{ii}$ and $\tau=e^{-2x_i/T}$, and take $j\ne i$.
As $h_j>0$, the two-by-two inverse formula gives
\[
 \frac1{H_{ii}}
 =G_{ii}-\frac{G_{ij}^2}{G_{jj}}
 \ge h_i+(P^{-1})_{ii}-\frac{((P^{-1})_{ij})^2}{(P^{-1})_{jj}}
 =h_i+\frac1T.
\]
Since $h_i=\tau/(T(1-\tau))$, this yields $H_{ii}\le T(1-\tau)$.
Differentiating in $x_i$ gives
\[
 h_i'=-\frac{2\tau}{T^2(1-\tau)^2}<0,\qquad
 h_i''=\frac{4\tau(1+\tau)}{T^3(1-\tau)^3}.
\]
Consequently,
\[
 h_i''-2H_{ii}(h_i')^2
 \ge h_i''-2T(1-\tau)(h_i')^2
 =\frac{4\tau}{T^3(1-\tau)^2}>0 .
\]
Also $-H_{12}h_1'h_2'>0$. The contraction is thus nonnegative for
all $Z,W$ on the open orbit. Smoothness of $g_0$ extends the
bisectional curvature inequality to both axes and the tip.
\end{proof}

\begin{lemma}\label{lem:modelstrictcurvature}
If $B<0$, the stationary metric $g_P$ of Proposition~\ref{prop:model} has positive sectional curvature.
\end{lemma}
\begin{proof}
On each interval $[0,T]$, the ordinary K\"ahler--Ricci flow
$h(t)=\Phi_{-t}^*g(t)$ from $g_0$ is complete with bounded curvature
by Lemma~\ref{lem:modelshorttime} and Proposition~\ref{prop:modelglobalflow}.
The initial metric has nonnegative holomorphic bisectional curvature by
Lemma~\ref{lem:seedcurvature}. In the K\"ahler--Ricci time variable
$\tau=2t$, the curvature bound on this interval implies
$|\Rm(h(\tau/2))|\le a_T/\tau$ for $0<\tau\le 2T$ and some $a_T>0$.
The preservation theorem of Lee--Tam \cite{LeeTam} therefore gives
nonnegative holomorphic bisectional curvature throughout the interval.
The holomorphic pullback by $\Phi_t$ preserves this inequality, and
local smooth convergence in Proposition~\ref{prop:model} gives the
same inequality for $g_P$.

Proposition~\ref{prop:basiccurvature} now gives $\Rm(g_P)\ge0$ for the
complete steady soliton. At the tip, $\Ric^\sharp(o)=(\nabla X_0)_o$
has positive eigenvalues $\lambda_1,\lambda_2$, which excludes a flat
factor on the universal cover. Lemma~\ref{lem:curvaturesplitting}
then leaves only the product of two cigars in the splitting case.
Its asymptotic cone has aperture $\pi/2$ by Appendix~\ref{sec:cigar}.
The acute sector obtained in Proposition~\ref{prop:model} excludes this
product, so the irreducible alternative gives $\Sec(g_P)>0$.
\end{proof}

\ifdim\dimexpr\pagegoal-\pagetotal\relax<18\baselineskip\newpage\fi
\begin{lemma}\label{lem:modelcomparison}
For every $P$ as in Theorem~\ref{thm:sectorexistence}, the Ricci
eigenvalues of $g_P$ at the origin are the entries of
$\lambda=2P^{-1}\boldsymbol{e}$ and $\Scal+|X_0|^2=1$.
In the basis $(K_1,K_2)$ we have $H_P(x)<P$ on the closed quadrant.
On every closed interior moment cone, $\DD_x^2U_P$ converges
exponentially to $P^{-1}$ in $\rho=x_1+x_2$. If $B<0$, then $g_P$
satisfies the hypotheses of Theorem~\ref{thm:sectorcomparison}
with this matrix.
\end{lemma}
\begin{proof}
At the origin $o=0$, $\Ric^\sharp(o)=(\nabla X_0)_o$ has complex eigenvalues
$\lambda_1,\lambda_2$, since $X_0$ generates the dilations
$z_j\mapsto e^{\lambda_jt}z_j$. Each eigenvalue occurs twice over
$\mathbb R$. As $X_0(o)=0$, the soliton identity \eqref{eq:basicsteadynormalization} gives
$\Scal+|X_0|^2=\Scal(o)=2(\lambda_1+\lambda_2)=1$.

Proposition~\ref{prop:model} gives $H_P<P$. On a closed interior
moment cone, $x_j\ge\epsilon\rho$ for $j=1,2$. Since
$\Phi_T''(r)=O(e^{-2r/T})$ as $r\to\infty$, the formula for
$\DD_x^2U_0$ and \eqref{eq:construction-decay} give the asserted
exponential convergence. If $B<0$, both weights are positive, so
$F$ is comparable to $\rho$ and the origin is the unique tip.
Lemma~\ref{lem:modelstrictcurvature} gives $\Ric>0$. Together with
$P\lambda=2\boldsymbol{e}$ and \eqref{eq:tipnormalization}, these
are the hypotheses of Theorem~\ref{thm:sectorcomparison}.
\end{proof}

\begin{proof}[Proof of Theorem~\ref{thm:sectorexistence}]
For every normalized $P$, Proposition~\ref{prop:model} constructs the
complete soliton on $\mathbb C^2$ and identifies its potential and
full asymptotic cone. The angles in the construction preceding
Lemma~\ref{lem:modelcharts} have period $2\pi$. The estimates \eqref{eq:construction-decay}
give the end normalization, and Lemma~\ref{lem:modelnormalization}
gives uniqueness with the stated boundary and end conditions.
Lemma~\ref{lem:modelcomparison} gives the weights, the scalar
normalization, the strict bound $H_P<P$ and the interior Hessian convergence.
Since $\Scal(0)=1$, Lemma~\ref{prop:solitonidentities} gives $\Scal>0$ everywhere.

For $B<0$, positive sectional curvature follows from
Lemma~\ref{lem:modelstrictcurvature}. The cases $B=0$ and $B>0$
were proved just after Definition~\ref{def:matrixmodel}.

Finally, given the positive weights and acute aperture in the last
assertion, Lemma~\ref{lem:matrixcalibration} gives a unique $P>0$
with this aperture, $P\lambda=2\boldsymbol{e}$ and $B<0$. Since
$4\boldsymbol{e}^TP^{-1}\boldsymbol{e}=2(\lambda_1+\lambda_2)=1$,
the construction applies and gives the required positively curved soliton.
\end{proof}

\appendix
\titleformat{\section}{\normalfont\Large\bfseries}{Appendix \thesection.}{.75em}{}
\clearpage
\section{\texorpdfstring{}{Appendix \thesection. }Explicit steady solitons}
\label{sec:explicitrays}
Hamilton's cigar is the curved factor in the rank-one quotients.
Products of two cigars give the right-angle case of Theorem~\ref{thm:classification}.
The cigar potential supplies both one-variable terms in
Definition~\ref{def:matrixseed}. For the ray examples of Cao and
Apostolov--Cifarelli, we compute the tip weights and the length of a
fixed torus Killing field used in Proposition~\ref{prop:rayrepresentatives}.
We use $c=1$ throughout and set $F(o)=0$ whenever a tip exists.
For a normalized product, the constants $\Scal+|\nabla F|^2$ of its factors sum to one.

\subsection{Hamilton's cigar and its products}\label{sec:cigar}
At scale $\sigma>0$, the metric and potential of Hamilton's cigar
\cite{HamiltonCigar} are
\[
 g_\sigma=\frac{\sigma|\dd w|^2}{1+|w|^2},\qquad
 F_\sigma=\log(1+|w|^2).
\]
Writing $w=re^{\sqrt{-1}\vartheta}$, we have
$\dd F_\sigma=2r\,\dd r/(1+r^2)$ and $J(r\partial_r)=\partial_\vartheta$. Thus
\[
 X_0=\frac2\sigma r\partial_r,\qquad
 Y_0=\frac2\sigma\partial_\vartheta .
\]
For $g_\sigma=e^{2h}|\dd w|^2$, we have $h'=-r/(1+r^2)$.
The Gaussian curvature is $-e^{-2h}(rh')'/r=2/(\sigma(1+r^2))$.
Since $\mathcal L_{r\partial_r}g_\sigma=2g_\sigma/(1+r^2)$, we obtain
\[
 \Ric=\frac{2}{\sigma(1+r^2)}g_\sigma
     =\frac12\mathcal L_{X_0}g_\sigma=\nabla^2F_\sigma .
\]
Consequently the tip weight is $\lambda=2/\sigma$ and
\[
 \Scal=\frac4{\sigma(1+r^2)},\qquad
 |\nabla F_\sigma|^2=\frac{4r^2}{\sigma(1+r^2)},\qquad
 \Scal+|\nabla F_\sigma|^2=\frac4\sigma .
\]
Thus a single normalized cigar has $\sigma=4$. For the product of a cigar
of scale $\sigma$ with the flat complex line equipped with a real linear
potential $\ell$, the normalization becomes
$4/\sigma+|\dd\ell|^2=1$.
Every holomorphic isometry of the cigar fixes the unique curvature maximum $0$.
Its differential there is a rotation. Since rotations are isometries
and an isometry is determined by its value and differential at one
point, these are all the holomorphic isometries.

Integrating the radial length element gives the distance from the tip
$\rho=\sqrt{\sigma}\operatorname{arcsinh}r$. Substitution gives
\[
 g_\sigma=\dd\rho^2+\sigma\tanh^2(\rho/\sqrt{\sigma})\,\dd\vartheta^2 .
\]
Thus the cigar is complete and asymptotic to a cylinder of radius
$\sqrt{\sigma}$. Since $\rho$ is $1$-Lipschitz and one can join two
points by a radial segment and a circular arc,
\[
 0\le d_{g_\sigma}(p,q)-|\rho(p)-\rho(q)|\le\pi\sqrt{\sigma}.
\]
The asymptotic cone is therefore a ray.

\emph{The symplectic potential.}
For $K=\partial_\vartheta$, we have
$-\iota_K\omega=\sigma r\,\dd r/(1+r^2)$. Hence
\[
 x=\frac{\sigma}{2}\log(1+r^2),\qquad F_\sigma=\lambda x,\qquad
 g_\sigma=\frac{\dd x^2}{H_\sigma(x)}+H_\sigma(x)\,\dd\vartheta^2,
\]
where $H_\sigma(x)=|K|^2=\sigma(1-e^{-2x/\sigma})$.
In particular $H_\sigma(0)=0$, $H_\sigma'(0)=2$ and $H_\sigma\le\sigma$.
By the Legendre relation \eqref{eq:toricduality},
\[
 U_\sigma'(x)=\log r=\frac{x}{\sigma}+\frac12\log(1-e^{-2x/\sigma}).
\]
Choose the additive constant so that $U_\sigma(x)-x^2/(2\sigma)\to0$
as $x\to\infty$. Integration gives
\begin{equation}\label{eq:cigarpotential}
 U_\sigma(x)=\frac{x^2}{2\sigma}+\Phi_\sigma(x),\qquad
 \Phi_\sigma(x)=-\frac12\int_x^\infty\log(1-e^{-2r/\sigma})\,\dd r .
\end{equation}
This is the correction in Definition~\ref{def:matrixseed}.
Since $(1-e^{-2x/\sigma})/x$ is smooth and positive at zero,
$U_\sigma-\frac12x\log x$ is smooth there. At infinity,
$U_\sigma''=H_\sigma^{-1}=\sigma^{-1}+O(e^{-2x/\sigma})$.

\emph{Products of two cigars.}
Let $A\ge D>0$ be the scales of the two cigars, normalized by
$4/A+4/D=1$. Adding the potentials in \eqref{eq:cigarpotential} gives
\[
 U(x_1,x_2)=\frac{x_1^2}{2A}+\frac{x_2^2}{2D}+\Phi_A(x_1)+\Phi_D(x_2).
\]
The inverse Hessian and its limit as both moments tend to infinity are
\begin{equation}\label{eq:cigarproduct}
 H=\begin{pmatrix}
 A(1-e^{-2x_1/A})&0\\
 0&D(1-e^{-2x_2/D})
 \end{pmatrix}
 \le P=\begin{pmatrix}A&0\\0&D\end{pmatrix}.
\end{equation}
Here $F=\lambda_1x_1+\lambda_2x_2$, with $\lambda_1=2/A$, $\lambda_2=2/D$ and $\varrho=A/D$.
Adding the scalar curvatures gives
\[
 \Scal=\frac4A e^{-2x_1/A}+\frac4D e^{-2x_2/D},\qquad
 c=\Scal(o)=\frac4A+\frac4D=1 .
\]
The curvature tensor splits as the sum of those of the two factors.
Thus $\Ric>0$, $\Sec\ge0$ and mixed sectional curvatures vanish.
By the distance estimate above, the two radial coordinates give the
Euclidean quadrant as the asymptotic cone, with aperture $\pi/2$.

The potential $F$ is proper
and has its unique minimum at the pair of tips. We have $P\lambda=(2,2)^T$, and on $x_j\ge\epsilon F$
for $j=1,2$ the one-variable estimates give
$|\DD_x^2 U-P^{-1}|\le C e^{-2\epsilon F/\max\{A,D\}}$ for large $F$.
Thus the normalized product satisfies the hypotheses of
Theorem~\ref{thm:sectorcomparison}. For equal weights,
$A=D=8$ and $P=8I$.

\subsection{Cao's rotationally symmetric soliton}\label{sec:caoray}
Cao constructs a smooth complete $U(2)$-invariant steady soliton
on $\mathbb C^2$ with positive sectional curvature
\cite[Theorem~1.1 and Section~2]{Cao}. The origin is
the tip. By $U(2)$-invariance, $\Ric^\sharp(o)$ is a scalar multiple
of the identity. The trace identity \eqref{eq:weightssum} gives
$2(\lambda_1+\lambda_2)=\Scal(o)=1$, so
$\lambda_1=\lambda_2=1/4$.

\emph{The potential and the moments.}
With the Hermitian coefficient convention of Subsection~\ref{sec:bryantcoordinates}, put
\[
 \tau=\log(|z_1|^2+|z_2|^2),\qquad
 \phi^{\mathrm R}=\phi(\tau),\qquad \rho=\frac{\phi'(\tau)}2 .
\]
Here primes denote derivatives in $\tau$. Since
$\partial_{y_j}\tau=2e^{-\tau}|z_j|^2$ for $y_j=\log|z_j|$,
the potential $\Phi=\phi/4$ gives
\[
 x_j=\partial_{y_j}\Phi
     =\frac{\phi'}2\frac{|z_j|^2}{|z_1|^2+|z_2|^2},
 \qquad \rho=x_1+x_2,\qquad F=\frac{\rho}{4}.
\]
The invariance of $X_0$ under scalar rotations gives
$Z(e^{\sqrt{-1}t}z)=e^{\sqrt{-1}t}Z(z)$ for its holomorphic
coefficient vector $Z$. Comparing homogeneous terms at the origin shows
that its Taylor series is linear. Since $\DD X_0(o)=\Ric^\sharp(o)=I/4$,
we have $Y_0=(K_1+K_2)/4$. The formula for $F$ follows from
the Hamiltonian identity $\iota_{Y_0}\omega=-\dd F$ in \eqref{eq:phasehamiltonian}.
In the chart of Lemma~\ref{lem:basicquotientevolution},
$|z_1|=e^{t/4}$ and $w=z_2/z_1$, whence
$\tau=t/2+\log(1+|w|^2)$.

\emph{The radial equation.}
Differentiating $\phi(\tau)$ twice gives
\[
 g^{\mathrm H}_{i\bar j}
 =\partial^2_{z_i \bar z_j}\phi
 =e^{-\tau}\phi'\delta_{ij}
      +e^{-2\tau}(\phi''-\phi')\bar z_i z_j .
\]
A unitary rotation takes $z$ to $(e^{\tau/2},0)$, where
\[
 g^{\mathrm H}=e^{-\tau}
 \begin{pmatrix}\phi''&0\\0&\phi'\end{pmatrix}.
\]
Consequently $\det g^{\mathrm H}=e^{-2\tau}\phi'\phi''
=4e^{-2\tau}\rho\rho'$. The volume identity
\eqref{eq:basicweightedvolume} holds in these coordinates since
$\log\det g^{\mathrm H}+F$ is pluriharmonic by the soliton equation
and constant by rotational symmetry and the mean value property. Thus
\[
 4\rho\rho'e^{\rho/4}=Ce^{2\tau},\qquad C>0.
\]
In the equation preceding (2.9) in \cite[p.~5]{Cao}, the radial
potential $u$ is our $\phi$. Since $\rho=\phi'/2$, the constants in
that equation are $\alpha=1/8$ and $\beta=C$ in our normalization.
Translating $\tau$ by a constant, equivalently dilating $z$, changes $C$.

Since $\rho\to0$ at the tip as $\tau\to-\infty$, integration gives
\[
 J(\rho):=\int_0^\rho r e^{r/4}\,\dd r
   =4(\rho-4)e^{\rho/4}+16=\frac C8 e^{2\tau},
 \qquad
 \rho'=\frac{2J(\rho)}{\rho e^{\rho/4}} .
\]
Thus $\rho\to\infty$ and $\rho'\to8$ as $\tau\to\infty$.
Along a radial line $\partial_\tau z=z/2$, so
$g_{\tau\tau}=\phi''/4=\rho'/2$ and
\[
 g_{\rho\rho}=\frac1{2\rho'}
             =\frac{\rho e^{\rho/4}}{4J(\rho)}
             \longrightarrow\frac1{16}.
\]

\emph{The level metrics.}
Write $z=e^{\tau/2}u$ with $u\in\mathbb S^3$. The tangent space of
the unit round sphere is the orthogonal sum of the real line spanned
by $\sqrt{-1}\,u$ and its two-dimensional orthogonal complement in
$T_u\mathbb S^3$. The line generates simultaneous rotation of the two
coordinates. Its complement is the complex orthogonal complement
of $u$ in $\mathbb C^2$. For a tangent vector $V$ at $u$ the
corresponding vector at $z$ is $e^{\tau/2}V$, of squared length
\[
 \phi'|V|^2+(\phi''-\phi')\left|\sum_j\bar u_j V_j\right|^2 .
\]
The eigenvalues relative to the unit round metric are therefore
$\phi'',\phi',\phi'$, or $2\rho',2\rho,2\rho$.
For $K_1-K_2$ the vector $V=\sqrt{-1}\,(u_1,-u_2)$ has unit round
length and $\sum_j\bar u_jV_j=\sqrt{-1}\,(|u_1|^2-|u_2|^2)$.
Hence on the locus $|z_1|=|z_2|$ we have
\begin{equation}\label{eq:caorayfield}
 |K_1-K_2|^2=2\rho\qquad (|z_1|=|z_2|).
\end{equation}

\subsection{The Apostolov--Cifarelli solitons}\label{sec:acray}
We use the positive-weight family of Apostolov--Cifarelli \cite[Section~6.1]{AC},
with parameter $a>0$, and denote its metric and form before normalization
by $\widetilde g_a$ and $\widetilde\omega_a$. For references to
formulas in \cite{AC} we use the numbering of \href{https://arxiv.org/abs/2305.15626v3}{arXiv:2305.15626v3}.

\emph{Orthotoric coordinates.}
In the local coordinates of \cite{AC}, write $(v,t)=(\xi_1,\xi_2)$,
where $0<v<1<t$, and denote the angles by $(\theta_1,\theta_2)$. Set
\[
 \mathcal F_a(u)=(1-e^{-2a})u-1+e^{-2au}.
\]
In these coordinates \cite[(6.1)]{AC} gives
\[
 \begin{aligned}
 \widetilde g_a
   ={}&\frac{t-v}{-\mathcal F_a(v)}\,\dd v^2
      +\frac{t-v}{\mathcal F_a(t)}\,\dd t^2\\
    &+\frac{-\mathcal F_a(v)}{t-v}
                    (\dd\theta_1+t\,\dd\theta_2)^2
      +\frac{\mathcal F_a(t)}{t-v}
                    (\dd\theta_1+v\,\dd\theta_2)^2,\\
 \widetilde\omega_a
   ={}&\dd v\wedge(\dd\theta_1+t\,\dd\theta_2)
        +\dd t\wedge(\dd\theta_1+v\,\dd\theta_2)\\
   ={}&\dd(v+t)\wedge\dd\theta_1+\dd(vt)\wedge\dd\theta_2 .
 \end{aligned}
\]
Thus $v+t$ and $vt$ are the moments of $\partial_{\theta_1}$ and
$\partial_{\theta_2}$, respectively. They determine $v$ and $t$ as
the roots of $u^2-(v+t)u+vt=0$.

The vector fields $\partial_{\theta_1},\partial_{\theta_2}$ form a
basis of the torus Lie algebra. Their flows need not have period
$2\pi$. The primitive generators are determined by smoothness at the
collapsing circles and are given below.

We have $\mathcal F_a(0)=\mathcal F_a(1)=0$ and
$\mathcal F_a''(u)=4a^2e^{-2au}>0$. Strict convexity gives
$\mathcal F_a'(0)<0<\mathcal F_a'(1)$, so the two zeros are simple,
$\mathcal F_a(v)<0$ for $0<v<1$ and $\mathcal F_a(t)>0$ for $t>1$.
With the period lattice specified below, the metric extends smoothly
to a complete steady soliton on $\mathbb C^2$ with positive sectional
curvature \cite[Corollary~1.3, Section~6.1 and Proposition~A.8]{AC}.

\emph{The period lattice.}
By \cite[Section~6.1]{AC}, the circle generators in increasing
order of tip weight are
\[
 K_1=\frac2{\mathcal F_a'(1)}(\partial_{\theta_1}-\partial_{\theta_2}),\qquad
 K_2=-\frac2{\mathcal F_a'(0)}\,\partial_{\theta_2}.
\]
At the tip $(v,t)=(0,1)$, the functions $vt$ and $v+t-vt$ take
the values $0$ and $1$. Thus $\iota_{K_j}\widetilde\omega_a=-\dd\widetilde x_j$
and $\widetilde x_j(o)=0$ give
\[
 \widetilde x_1=\frac{2(v+t-vt-1)}{\mathcal F_a'(1)}
               =\frac{2(1-v)(t-1)}{\mathcal F_a'(1)},\qquad
 \widetilde x_2=-\frac{2vt}{\mathcal F_a'(0)} .
\]
The image of $(v,t)\mapsto(\widetilde x_1,\widetilde x_2)$ is the open quadrant.
Indeed, prescribing
$vt>0$ and $(1-v)(t-1)>0$ determines the sum and product of the roots.
The monic quadratic above is positive at zero and negative at one,
so its roots satisfy $0<v<1<t$.

\emph{Normalization and weights.}
The Killing field denoted by $X$ in \cite[(6.2)]{AC} is our
$\widetilde Y_0$. Thus
\[
 \widetilde Y_0=2a\partial_{\theta_1}
       =a\bigl(\mathcal F_a'(1)K_1-\mathcal F_a'(0)K_2\bigr).
\]
Since $\iota_{\widetilde Y_0}\widetilde\omega_a=-2a\,\dd(v+t)$,
\eqref{eq:phasehamiltonian} and $F(o)=0$ give $F=2a(v+t-1)$.
The two coefficients in the basis $(K_1,K_2)$ are the
tip weights, since the circles act by the
standard rotations at the origin. Differentiating $\mathcal F_a$ gives
\[
 \widetilde\lambda_1=a\bigl(1-(1+2a)e^{-2a}\bigr),\qquad
 \widetilde\lambda_2=a(2a-1+e^{-2a}).
\]
Each eigenvalue occurs twice in the real trace. Thus
\[
 C_a:=\widetilde{\Scal}(o)=2(\widetilde\lambda_1+\widetilde\lambda_2)
                       =4a^2(1-e^{-2a}).
\]
Rescaling to $g_a=C_a\widetilde g_a$ multiplies the K\"ahler form
and the moments by $C_a$, so $x_j=C_a\widetilde x_j$. The Ricci
tensor is unchanged, so raising an index divides the weights by $C_a$.
Using $2/(1-e^{-2a})=1+\coth a$, we obtain
\begin{equation}\label{eq:acrayweights}
 \lambda_1(a)=\frac14\left(1-\coth a+\frac1a\right),\qquad
 \lambda_2(a)=\frac14\left(1+\coth a-\frac1a\right).
\end{equation}
In particular $F=\lambda_1 x_1+\lambda_2 x_2$ at this scale as well.

For $a>0$ we have $\sinh a>a$, and hence
\[
 \frac{\dd}{\dd a}\left(\coth a-\frac1a\right)
     =\frac1{a^2}-\frac1{\sinh^2a}>0 .
\]
Since $\coth a=1/a+a/3+O(a^3)$ at zero and $\coth a\to1$ at infinity,
$\coth a-1/a$ increases from zero to one. By \eqref{eq:acrayweights}
the ratio $\varrho(a)=\lambda_2(a)/\lambda_1(a)$ is therefore a strictly
increasing bijection from $(0,\infty)$ onto $(1,\infty)$, as in
\cite[Remark~6.1]{AC}.

\emph{An unbounded Killing field.}
For $v=v_0\in(0,1)$, the angular part of $g_a$ and $\mathcal F_a(t)=O(t)$ give
\[
 |\partial_{\theta_2}|_{g_a}^2
   =C_a\frac{-t^2\mathcal F_a(v_0)+v_0^2\mathcal F_a(t)}{t-v_0},
 \qquad
 \lim_{t\to\infty}\frac{|\partial_{\theta_2}|_{g_a}^2}{t}
       =-C_a\mathcal F_a(v_0)>0 .
\]
Since $K_2=-2\partial_{\theta_2}/\mathcal F_a'(0)$, it follows that
\begin{equation}\label{eq:acrayfield}
 \lim_{t\to\infty}\frac{|K_2|_{g_a}^2}{t}
       =-\frac{4C_a\mathcal F_a(v_0)}{\mathcal F_a'(0)^2}>0 .
\end{equation}

\clearpage
\phantomsection

\section*{Index of notation}
\addcontentsline{toc}{section}{Index of notation}
\begingroup\small
\setlength{\columnsep}{1.8em}
\setlength{\multicolsep}{0.5\baselineskip}
\begin{multicols}{2}
\raggedright
\setlength{\parskip}{2.4pt}
\notationentry{$F$, soliton potential, \pageref{def:steadysurface}; $F=\lambda\cdot x$ in moment coordinates}{eq:momentpotential}
\notationentry{$o,\Scal,\lambda_1,\lambda_2$, tip, scalar curvature and tip weights}{def:tipdata}
\notationentry{$\varrho=\lambda_2/\lambda_1\ge1$, ratio of the ordered positive tip weights}{def:tipweightratio}
\notationentry{$\boldsymbol{e}=(1,1)^T$, diagonal vector in moment coordinates}{not:diagonalvector}
\notationentry{$\beta$, aperture of the asymptotic cone, \pageref{thm:classification}; $\beta(P)$, angle in the metric $P^{-1}$}{def:primitivefacetcoords}
\notationentry{$c=\Scal+|\nabla F|^2$, soliton constant}{eq:basicsteadynormalization}
\notationentry{$X_0,Y_0$, gradient of $F$ and its $J$-rotation; $\Phi_t,\Theta_t$, their flows}{def:canonicalflows}
\notationentry{$\Delta_F$, drift Laplacian}{def:driftlaplacian}
\notationentry{$\sola=|\nabla F|^2$, squared gradient norm}{eq:basicradiallower}
\notationentry{$\Sigma_s=\{F=s\}$, level set; $V=X_0/\sola$, field with $VF=1$}{prop:basiclevels}
\notationentry{$g^{\mathrm H}_{j\bar k}$, Hermitian metric coefficients}{sec:bryantcoordinates}
\notationentry{$\phi^{\mathrm R}$, canonical real K\"ahler potential, \pageref{def:canonicalpotential}; $\Phi=\phi^{\mathrm R}/4$}{sec:globalmoments}
\notationentry{$\Lambda_T$, integral lattice of $T^2$, with primitive generators $K_j=\partial_{\vartheta_j}$}{thm:automatictoricity}
\notationentry{$B_s\cong B=\mathbb P(p,q)$, circle quotient of $\Sigma_s$; $g_s,\mathcal H_s$, reduced metric and horizontal distribution}{def:quotientmetric}
\notationentry{$\dd_B$, exterior differential on the circle quotient at fixed $s$}{lem:pressureestimates}
\notationentry{$\hat g_s=\sola g_s$, weighted quotient metric; $\mathfrak p,k_{\rm ref}$, inverse conformal factor and reference metric}{def:quotientpressure}
\notationentry{$\mathfrak p_\infty$, limiting inverse conformal factor, \pageref{thm:rationalquotient}; $\Omega_\infty=\{\mathfrak p_\infty>0\}$}{sec:nonzerosymmetry}
\notationentry{$r,b$, radial and horizontal Ricci curvatures; $H(s,w)$, partial Legendre transform}{lem:basicquotientevolution}
\notationentry{$\mathcal B=Y\phi^{\mathrm R}$, derivative of $\phi^{\mathrm R}$ along $Y$}{def:potentialdefect}
\notationentry{$\mu,x,y$, moment map, moment coordinates and logarithmic coordinates}{lem:globalmomentquadrant}
\notationentry{$B=M/T^2\cong Q$, orbit space and closed moment quadrant; $d_B$, quotient distance}{eq:actionanglemetric}
\notationentry{$U,G,H$, symplectic potential, its Hessian and the Gram matrix of $K_1,K_2$}{eq:toricduality}
\notationentry{$w=e^{\xi+\sqrt{-1}\theta}$, transverse coordinate; $\xi=y_2-\varrho y_1$, $\theta=\vartheta_2-\varrho\vartheta_1$}{eq:transverseweight}
\notationentry{$h(s,w),\mathcal H(s,\xi)$, reduced metric densities; $f=\log(\sola\mathcal H)$}{def:auxiliaryradialsurface}
\notationentry{$I_s,\widetilde U(s,x_1)$, moment interval and potential in level coordinates; $\merq$, meridian coefficient, $\sheld=Vx_1=\partial_s x_1|_\xi$}{def:meridiandata}
\notationentry{$\bar{\mathcal H}(s)=\sup_\xi\mathcal H(s,\xi)$, maximum radial density on the level}{def:auxiliaryradialsurface}
\notationentry{$P,P^{-1}$, limiting circle Gram matrix and limiting moment metric; $H_*$, limiting radial density in the bounded case}{lem:finiteauxiliary}
\notationentry{$D_d,\mathcal L_A,B_r$, truncated quadrant, comparison operator and quadratic barrier}{lem:outerboundarycomparison}
\notationentry{$A(s)=\merq(s,2s)$, diagonal coefficient; $m(s,x_1)=\min\{x_1,\varrho x_2\}$, coordinate distance to the nearer endpoint}{def:rayprofiles}
\notationentry{$v=x_1/s$, $\rho=-\log s$, rescaled moment and logarithmic level; $f(\rho,v)=\merq(s,sv)/s$}{def:rayprofiles}
\notationentry{$\rho,J(\rho)$, Cao's radial moment and its associated integral}{sec:caoray}
\notationentry{$f_*,\mu,D_{f_*}$, stationary meridian profile, profile parameter and angular operator}{def:rayprofiles}
\notationentry{$\omega(v)=e^{-\mu v}$, weight for $D_{f_*}$, and $E(\tau)$, weighted energy}{lem:angularheat}
\notationentry{$P=\bigl(\begin{smallmatrix}A&B\\B&D\end{smallmatrix}\bigr)$, normalized matrix, $\lambda=2P^{-1}\boldsymbol{e}$, $\rho=x_1+x_2$}{sec:construction}
\notationentry{$\Phi_T,U_0$, one-variable and background symplectic potentials; $\mathcal S$, steady operator}{def:matrixseed}
\notationentry{$G_0,H_0$, background Hessian and its inverse; $\theta=B^2/(AD)$, $\eta=\tau_1\tau_2$, $Q=-\log(1-\theta\eta)$, background error}{def:matrixseed}
\notationentry{$g_0,\omega_0$, background metric and its K\"ahler form}{sec:modelbarriers}
\notationentry{$x_0(y)$, background moment; $\rho_0=x_{1,0}+x_{2,0}$, background exhaustion}{lem:modelcharts}
\notationentry{$\zeta=e^{-\sigma\rho}$, $U_-=U_0-K\zeta$ and $g_-$, barrier potential and metric, \pageref{lem:modelbarriers}; $u_-,u_0$, Legendre duals}{lem:fixedcomplexcomparison}
\notationentry{$\varphi(t)$, flow potential, \pageref{eq:construction-flow}; $\varphi_\infty$, stationary limit}{prop:model}
\notationentry{$U_P,g_P,H_P$, normalized sector potential, metric and Gram matrix}{def:matrixmodel}
\notationentry{$g_\sigma,F_\sigma,U_\sigma$, cigar metric, soliton potential and symplectic potential}{sec:cigar}
\notationentry{$a,\mathcal F_a,C_a$, Apostolov--Cifarelli parameter, profile and scale factor}{sec:acray}
\end{multicols}
\endgroup

\clearpage
\phantomsection
\begingroup\linespread{.96}
\endgroup

\bigskip
\noindent Wenjia Zhang, School of Mathematical Sciences, University of Science and Technology of China, No.\ 96 Jinzhai Road, Hefei, Anhui Province, 230026, China; E-mail: \href{mailto:wj12345678@mail.ustc.edu.cn}{wj12345678@mail.ustc.edu.cn}.

\end{document}